\documentclass[leqno,10pt]{article} 
\usepackage{amsmath, amssymb}
\usepackage{amsthm} 
\usepackage{amssymb}
\usepackage{mathrsfs}
\usepackage{esint}
\usepackage{amssymb, url, color, graphicx, amscd, mathrsfs}
\usepackage[colorlinks=true, bookmarks=true, pdfstartview=FitH, pagebackref=true, linktocpage=true, linkcolor = magenta, citecolor = blue]{hyperref}
\usepackage{graphicx}
\usepackage{times}
\usepackage{mathtools} 

\theoremstyle{plain} 
\newtheorem{theorem}{\indent\sc Theorem}[section]
\newtheorem{lemma}[theorem]{\indent\sc Lemma}
\newtheorem{corollary}[theorem]{\indent\sc Corollary}
\newtheorem{proposition}[theorem]{\indent\sc Proposition}

\theoremstyle{definition} 

\newtheorem{remark}[theorem]{\indent\sc Remark}

\numberwithin{equation}{section}
\DeclareMathOperator{\Ric}{Ric}

\makeatletter
\def\address#1#2{\begingroup
\noindent\parbox[t]{7.8cm}{%
\small{\scshape\ignorespaces#1}\par\vskip1ex
\noindent\small{\itshape E-mail address}%
\/: #2\par\vskip4ex}\hfill%
\endgroup}%
\makeatother
\title{{Sharp universal estimates and critical perturbations for semilinear elliptic equations on Riemannian manifolds}} 
\author{
\textsc{Ha Tuan Dung} 
}
\date{} 
\begin{document}

\maketitle

	\begin{abstract}
	Let $(M^n,g)$ be a complete Riemannian manifold. If $u>0$ solves $-\Delta_g u=f(u)$, then $$ -\Delta_g\log u=|\nabla\log u|^2+\frac{f(u)}{u}. $$ The two terms on the right may well have opposite signs. Our aim is to bound the sum of their absolute values without any a priori bound on $u$. We find that for $f\in\mathcal{C}^1((0,\infty))$ it suffices to assume that $s^{-\alpha}f(s)$ is nonincreasing for some $1<\alpha<p_S(n)$, with $p_S(n)$ the Sobolev critical exponent. More precisely, if $K\geq0$ and $\Ric_g\geq-Kg$ on $B_{2R}(x_0)$, then $$ \sup_{B_R(x_0)} \left[|\nabla\log u|^2+\frac{|f(u)|}{u}\right] \leq C(n,\alpha)\left(K+\frac{1}{R^2}\right) $$ for any positive solution there. The range of $\alpha$ is best possible even in $\mathbb R^n$. Besides a local Harnack inequality, this gives an affirmative answer to Lu's conjecture \cite{Lu2025} on the constancy of positive entire solutions when $M$ is connected and $\Ric_g\geq0$. Of particular interest is the behavior of the best constant $C_{\mathrm{opt}}(n,\alpha)$ near the endpoints. We find that $ \lim_{\alpha\downarrow1} (\alpha-1)^2C_{\mathrm{opt}}(n,\alpha)=8$ in every dimension. In dimension three, $C_{\mathrm{opt}}(3,\alpha)$ grows like $\frac{1}{(5-\alpha)^2}$ as $\alpha\uparrow5$. Knowing this rate allows us to treat critical perturbations for which no fixed $\alpha<5$ satisfies the monotonicity condition. For instance, if $f(s)=s^5+as^p$, with $a>0$ and $1<p<5$, universal interior bounds hold at every scale precisely when $p>3$. We determine their sharp dependence on $a$, $R$ and $K$. We also obtain a sharp bound for the logarithmic perturbation $f(s)=\frac{s^5}{\log(1+s^2)}$.
	\end{abstract}
		\tableofcontents
	
	\section{Introduction}\label{S1}
	
	\subsection{Background}\label{ss1}
	
	\quad\,\,  Without boundary data, what can we say about a positive solution inside a ball? Even for a positive harmonic function $u$, the geometry of the ball alone places no upper bound on the value at the center. Multiplying the function by a positive constant can make this value arbitrarily large without changing the norm of its logarithmic gradient $|\nabla\log u|=\frac{|\nabla u|}{u}$. On a complete Riemannian manifold, the Cheng-Yau estimate \cite{CY} bounds this norm on $B_R(x_0)$ for every positive harmonic function on $B_{2R}(x_0)$. The bound depends only on the dimension, the radius and a lower bound for the Ricci curvature. The Lane-Emden equation $-\Delta u=u^p$ in $\mathbb R^n$ links the size of the solution to the spatial scale. When $p>1$, the rescaling $u_\lambda(x)=\lambda^{\frac{2}{p-1}}u(\lambda x)$, $\lambda>0$, preserves the equation. Both $|\nabla\log u|^2$ and $u^{p-1}$ scale by a factor of $\lambda^2$. For which $p>1$ does every positive solution on $B_{2R}(x_0)$ satisfy the following estimate?
	\begin{equation}\label{r1.1}
		\sup_{B_R(x_0)}
		\left(|\nabla\log u|^2+u^{p-1}\right)
		\leq \frac{C(n,p)}{R^2}.
	\end{equation}
	A positive entire solution would rule out \eqref{r1.1}. Throughout this paper, an \emph{entire solution} is a classical $\mathcal{C}^2$ solution on the whole manifold. We impose no boundedness or decay condition at infinity. If \eqref{r1.1} held for such a solution, we could fix the center $x_0$ and let $R\longrightarrow\infty$. This would force $u(x_0)^{p-1}=0$, contrary to positivity. For the Lane-Emden equation in $\mathbb R^n$, the threshold for positive entire solutions is the Sobolev critical exponent $$p_S(n)= \begin{cases} \displaystyle\frac{n+2}{n-2}, & n\geq3,\\[4pt] \infty, & n=1,2. \end{cases}$$ In dimensions $n\geq3$, Gidas and Spruck \cite{GS2} ruled out positive entire solutions for $1<p<p_S(n)$. The same conclusion holds in dimensions one and two for every finite $p>1$ \cite[Theorem A]{Soup23}. For $n\geq3$, positive radial entire solutions exist for all $p\geq p_S(n)$ \cite[paragraph following Theorem A]{Soup23}. At the critical exponent, \eqref{r1.1} fails even on a fixed ball. Consider the Aubin-Talenti profiles \cite{Aub, Tal} $$U_\lambda(x)= \left(\frac{\lambda}{1+\lambda^2|x|^2}\right)^{\frac{n-2}{2}}, \quad \lambda>0.$$ Applying the radial Laplacian to each profile gives \begin{equation}\label{q1.0} -\Delta U_\lambda=n(n-2)U_\lambda^{p_S(n)} \end{equation} in $\mathbb R^n$. Hence, $V_\lambda=[n(n-2)]^{\frac{n-2}{4}}U_\lambda$ solves $-\Delta V_\lambda=V_\lambda^{p_S(n)}.$ For $\lambda>\frac{1}{R}$, $$\sup_{B_R(0)}V_\lambda^{p_S(n)-1}=n(n-2)\lambda^2, \quad \sup_{B_R(0)}|\nabla\log V_\lambda|^2 =\frac{(n-2)^2}{4}\lambda^2.$$ The first maximum occurs at the origin and the second on the sphere $|x|=\frac{1}{\lambda}$. Both tend to infinity as $\lambda\longrightarrow\infty$. At criticality, a gradient estimate is still possible if we allow the bound to depend on the size of the solution. For example, Catino, Monticelli and Roncoroni \cite[Proposition 1.7]{Ca2} proved a sharp gradient estimate for positive entire solutions of the critical $p$-Laplace equation in $\mathbb R^n$. Their bound involves $\sup_{B_{2R}(x_0)}u$. When $n\geq3$, setting $p=2$ in their notation recovers the critical Lane-Emden equation. In the subcritical range $1<p<p_S(n)$, Pol\'a\v{c}ik, Quittner and Souplet \cite[Theorem 2.3]{PQS} used doubling and rescaling to bound $u$ and $|\nabla u|$ pointwise in terms of the distance to the boundary of a proper domain in $\mathbb R^n$. On balls, their result controls the term $u^{p-1}$ in \eqref{r1.1}. Lu \cite[Theorem 1.2]{Lu2} proved the full estimate \eqref{r1.1} and its analogue on complete Riemannian manifolds under a global Ricci lower bound. Thus, for $p>1$, estimate \eqref{r1.1} holds on all Euclidean balls if and only if $-\Delta u=u^p$ has no positive entire solution in $\mathbb R^n$. 
	
	Subtracting a higher power introduces a positive equilibrium. Fix $1<p<p_S(n)$ and consider positive solutions of \begin{equation}\label{r1.3} -\Delta u=u^p-u^q \,\,\text{in}\,\,B_{2R}(0)\subset\mathbb R^n, \quad q>p. \end{equation} The constant solution $u\equiv1$ rules out a bound of order $R^{-2}$ for either $u^{p-1}$ or $u^{q-1}$ on arbitrarily large balls. Their difference vanishes at equilibrium and may change sign along a solution. The bound $(u^{p-1}-u^{q-1})_+\leq1$, where $t_+=\max\{t,0\}$, neither decays as $R\longrightarrow\infty$ nor controls $u^{q-1}-u^{p-1}$ on $\{u>1\}$. Rescaling the ball changes the coefficient of the higher power. The function $v(x)=R^{\frac{2}{p-1}}u(Rx)$ satisfies $$-\Delta v=v^p-R^{-\frac{2(q-p)}{p-1}}v^q \,\,\text{in}\,\,B_2(0).$$ Can we still bound both $|\nabla\log u|^2$ and $|u^{p-1}-u^{q-1}|$ on $B_R(0)$ by $\frac{C(n,p)}{R^2}$ with the same constant for all $R>0$ and $q>p$? Both quantities arise in the equation for $\log u$. For a positive harmonic function, the Cheng-Yau argument starts from the identity $-\Delta\log u=|\nabla\log u|^2$. For a positive solution of \eqref{r1.3}, this identity becomes $$-\Delta\log u=|\nabla\log u|^2+\left(u^{p-1}-u^{q-1}\right).$$ We seek separate bounds for the two terms on the right. On a Riemannian manifold, the Ricci curvature enters through the term $\Ric_g(\nabla\log u,\nabla\log u)$ in the Bochner formula for $\log u$. Let $(M^n,g)$ be a smooth, complete Riemannian manifold without boundary, with $n\geq1$. We consider positive $\mathcal{C}^2$ solutions of \begin{equation}\label{eq:1.4} \Delta_g u+f(u)=0 \end{equation} on an open set $\Omega\subseteq M$, where $f\in\mathcal{C}^1((0,\infty))$ and $\Delta_g=\operatorname{div}_g\nabla$. Let $B_R(x_0)$ denote the open geodesic ball of radius $R$ centered at $x_0$. We abbreviate this to $B_R$ when the center is clear. In terms of $\log u$, equation \eqref{eq:1.4} becomes $$-\Delta_g\log u=|\nabla\log u|^2+\frac{f(u)}{u}.$$ We call $\frac{f(u)}{u}$ the \emph{reaction quotient}. When $f(s)=s^p$, the quotient equals $u^{p-1}$ and both terms on the right are nonnegative. Where $f(u)<0$, the terms may cancel, so a bound on their sum need not control either one. The two model equations suggest a common condition that persists under rescaling. When $f(s)=s^p$, the function $s^{-p}f(s)$ is constant. When $f(s)=s^p-as^q$ with $a>0$ and $q>p$, it equals $1-as^{q-p}$ and decreases strictly. For $\alpha\in\mathbb R$, let $\mathcal F_\alpha$ consist of all $f\in\mathcal{C}^1((0,\infty))$ such that $s^{-\alpha}f(s)$ is nonincreasing on $(0,\infty)$. Equivalently, \begin{equation}\label{q1.4} sf'(s)\leq\alpha f(s)\quad(s>0). \end{equation} If $f\in\mathcal F_\alpha$, then $s\mapsto A f(Bs)$ belongs to $\mathcal F_\alpha$ for all $A,B>0$. For the pure power, \eqref{q1.4} means $p\leq\alpha$. In the case $f(s)=s^p-as^q$, the identity $sf'(s)-\alpha f(s)=(p-\alpha)s^p+a(\alpha-q)s^q$ shows that \eqref{q1.4} holds exactly when $p\leq\alpha\leq q$. We may therefore choose $\alpha=p$ independently of $a$ and $q$. At a positive zero $s_0$ of $f$, condition \eqref{q1.4} reduces to $f'(s_0)\leq0$. This last observation explains why the signs in \eqref{r1.3} matter. Reversing them and setting $q=2p-1$ leads to the normalized Gagliardo-Nirenberg equation $$-\Delta u=u^{2p-1}-u^p.$$ Here $f(1)=0$ and $f'(1)=p-1>0$, so \eqref{q1.4} fails for every $\alpha\in\mathbb R$. When $n\geq2$, $p>1$ and $2p-1<p_S(n)$, Catino, Monticelli and Roncoroni \cite[(1.8)-(1.9)]{CMR2026} describe explicit nonconstant positive entire solutions of this equation in $\mathbb R^n$.
	
	For \eqref{r1.3}, the choice $\alpha=p$ partly answers the question of uniformity in $q$. Set $$p_0(1)=\infty,\quad p_0(t)=\frac{t+3}{t-1}\quad(t>1).$$ For $n\geq2$ and $1<p<p_0(n)$, Wang and Zhang \cite[Theorem 1.2, p. 3]{WZ} proved a local logarithmic gradient estimate for \eqref{r1.3} with constant $c(n,r,s)$, where $(r,s)=(p,q)$. Their argument in Case 1 of the proof of Lemma 2.1 \cite[(2.7), pp. 7-9]{WZ} allows us to choose $\widetilde\alpha$ and $\widetilde\rho$ in terms of $n$ and $p$ alone whenever $q\geq p$. To see this, write $v$ for the solution and set $H=|\nabla\log v|^2$, $A=v^{p-1}-v^{q-1}$ and $$ d_p=\frac{n+1}{n-1}-p,\quad c_a=\frac{2(2a-1)}{2(a-1)(n-1)+n}\quad(a\geq1). $$ The term $2(q-p)v^{q-1}H$ in the Bochner formula is nonnegative. Completing the square yields $$ \frac{2}{n-1}H^2+2d_p HA+c_a A^2\geq\left(\frac{2}{n-1}-\frac{d_p^2}{c_a}\right)H^2. $$ Since $|d_p|<\frac{2}{n-1}$ and $c_a\longrightarrow\frac{2}{n-1}$ as $a\longrightarrow\infty$, we can choose $\widetilde\alpha=a(n,p)$ large enough to make $\widetilde\rho=\frac{2}{n-1}-\frac{d_p^2}{c_a}$ positive. The iteration in Sections 3.1 and 3.2 of their paper, with (3.15) for $n=2$, then gives a bound uniform in $q$. Under a global Ricci lower bound, Lu \cite[Theorem 1.3]{Lu2025} proved a logarithmic gradient estimate with a constant depending only on $n$ and $\alpha$ for all $f\in\mathcal F_\alpha$ with $1<\alpha<p_0(n)$. In Euclidean space, Lu's estimate with $\alpha=p$ reads $\sup_{B_R(0)}|\nabla\log u|^2 \leq\frac{C(n,p)}{R^2}$ for every $q>p$. The comparison argument in Subsection \ref{ss2.2} then bounds $\frac{|f(u)|}{u}$. When $p_0(n)\leq p<p_S(n)$, no exponent in the admissible interval $p\leq\alpha\leq q$ meets Lu's restriction $\alpha<p_0(n)$. A gradient bound of this form has a direct consequence for entire solutions. Assume $\Ric_g\geq0$ and suppose a positive entire solution of \eqref{eq:1.4} satisfies $ \sup_{B_R(x_0)}|\nabla\log u|^2\leq\frac{C}{R^2} $ for every $x_0\in M$ and all $R>0$, with $C$ independent of $R$. In fact, one fixed center $x_0$ per connected component suffices. For any $y$ in that component and every $R>d_g(x_0,y)$, we have $|\nabla\log u(y)|^2\leq \frac{C}{R^2}$. Letting $R\longrightarrow\infty$ gives $\nabla\log u(y)=0$. On a connected manifold, $u$ must be constant. The possible constants are precisely the positive zeros of $f$. Lu \cite{LuRemarks} used an a priori estimate to study the Liouville property for a class of subcritical semilinear elliptic equations on complete Riemannian manifolds with nonnegative Ricci curvature.
	
	Lu's conjecture asks which structural exponents force every positive entire solution to be constant. Fix $n\geq1$ and let $M$ range over complete, connected Riemannian $n$-manifolds without boundary and with nonnegative Ricci curvature. An exponent $\alpha\in\mathbb R$ belongs to $\Lambda_n$ if and only if, for every such $M$ and every $f\in\mathcal F_\alpha$, all positive entire solutions of \eqref{eq:1.4} are constant. Lu \cite[Theorem 1.5]{Lu2025} proved that $(1,p_0(n))\subseteq\Lambda_n$. Immediately after that theorem, he conjectured that $$\Lambda_n=(1,p_S(n)).$$ Two Euclidean examples show that $\Lambda_n\subseteq(1,p_S(n))$. If $\alpha\leq1$, then $f(s)=-s$ satisfies $sf'(s)\leq\alpha f(s)$ and $u(x)=e^{x_1}$ is a nonconstant positive entire solution. If $n\geq3$ and $\alpha\geq p_S(n)$, then $f(s)=n(n-2)s^{p_S(n)}$ belongs to $\mathcal F_\alpha$ and \eqref{q1.0} identifies $U_1$ as a nonconstant positive entire solution. On a compact connected manifold without boundary, every positive entire solution is constant for any $\alpha\in\mathbb R$. Let $m$ be the minimum of $u$. At a minimum point, \eqref{eq:1.4} implies that $f(m)\leq0$. Since $s^{-\alpha}f(s)$ is nonincreasing, $f(u)\leq0$ throughout $M$. Hence, $\Delta_g u\geq0$, and the maximum principle forces $u$ to be constant. In dimension one, Lu's inclusion and the example for $\alpha\leq1$ settle the conjecture. For $n\geq2$, it remains to prove constancy on complete noncompact manifolds with nonnegative Ricci curvature when $p_0(n)\leq\alpha<p_S(n)$. A Liouville theorem may cover a wider range of exponents than a local logarithmic gradient estimate. In dimension two, Lu's local estimate covers $1<\alpha<5$, whereas $p_S(2)=\infty$. For $n\geq3$, the Liouville theorem of Chen, Huang and Ruan \cite[Theorem 1.6 and Remark 1.7]{CHR} covers $1<\alpha<p_1(n)$, where $$p_1(n)=\frac{n+1+\sqrt{(n-1)(n+7)}}{2(n-2)}, \quad p_0(n)<p_1(n)<p_S(n).$$ See \cite[Theorem 1.2 and Corollary 1.3]{CHR} for their local gradient estimate and Harnack inequality. If the nonlinearity has no zero on $(0,\infty)$, as in the two Euclidean examples above, the equation has no positive constant solution. For such nonlinearities, the constancy condition in the definition of $\Lambda_n$ is equivalent to the nonexistence of positive entire solutions. Related results hold on smooth metric measure spaces. In joint work with Thu and Tuyen \cite{DTT}, the author proved Cheng-Yau-type gradient estimates for positive solutions of $-\Delta_\phi u=f(u)$ under a lower bound on the $m$-Bakry-\'Emery Ricci curvature. When this curvature is nonnegative, the estimates lead to nonexistence criteria based on the same structural inequality $sf'(s)\leq\alpha f(s)$. The admissible range of $\alpha$ depends on the sign of $f$. For the Dirichlet problem with compact boundary, the author \cite{Dung2026} derived related Liouville-type and nonexistence results from local gradient estimates that also involve the weighted mean curvature of the boundary.
	
	In dimension three, a reduction to nonnegative nonlinearities suffices for the Liouville theorem throughout the subcritical range. Let $M$ be a complete, connected, noncompact three-dimensional Riemannian manifold without boundary and with $\Ric_g\geq0$. Fix $1<\alpha<5$. He, Sun and Wang \cite[Theorem 2.9\,(II), with $p=2$]{HSWsub} proved that every positive entire solution of \eqref{eq:1.4} is constant if $f\in\mathcal F_\alpha$ is nonnegative and extends continuously to zero. To remove these two assumptions, we use the fact that the equation depends only on the values of $f$ on $u(M)$. The argument in Appendix \ref{A1} is independent of Theorem \ref{tr1.1}. Suppose a nonconstant positive entire solution existed for some $f\in\mathcal F_\alpha$. We could then construct a function $\widetilde f\in\mathcal F_\alpha$ that agrees with $f$ on $u(M)$, is positive on $(0,\infty)$ and extends continuously to zero. The same $u$ would solve \eqref{eq:1.4} with $\widetilde f$ in place of $f$, contradicting the theorem of He, Sun and Wang. This argument requires balls of arbitrarily large radius. On a fixed ball, $f$ may change sign along a positive solution. To see this, return to \eqref{r1.3}, fix $1<p<p_S(n)$ and $q>p$, and consider the initial value problem $$w''+w^p-w^q=0,\quad w(0)=1,\quad w'(0)=\varepsilon>0.$$ By continuous dependence on the initial data near the equilibrium $w\equiv1$, the solution exists and remains positive on $[-2,2]$ whenever $0<\varepsilon<\varepsilon_0(p,q)$. Then, $u(x)=w(x_1)$ solves \eqref{r1.3} on $B_2(0)$. Since $w'(0)>0$, the difference $u^p-u^q$ takes both signs in every neighborhood of the origin. No nonnegative function can agree with $s^p-s^q$ throughout the range of this solution. At a point where $f(u)=0$, the quotient $\frac{uf'(u)}{f(u)}$ is undefined, but \eqref{q1.4} still applies. In this example, $f'(1)=p-q<0$. What local estimates hold when $f$ changes sign along the solution? On $\mathrm{RCD}^*(-K,N)$ spaces with $K\geq0$ and $1\leq N<\infty$, Lu \cite[Theorem 1.3]{LuRCD} proved a local logarithmic gradient estimate for positive weak solutions under the monotonicity condition \eqref{q1.4}. For $f\in\mathcal{C}^2((0,\infty))\cap\mathcal F_\alpha$ with $1<\alpha<p_0(N)$, the estimate controls $|\nabla\log u|$ regardless of the sign of $f$. Here we understand positive weak solutions on a domain $\Omega$ in the sense of \cite[Definition 2.8]{LuRCD}. In particular, $u\in W^{1,2}_{\mathrm{loc}}(\Omega)\cap L^\infty_{\mathrm{loc}}(\Omega)$ and $u$ stays bounded away from zero on each compact subset of $\Omega$. The estimate stated in \cite[Theorem 1.3]{LuRCD} contains no explicit term involving $\frac{|f(u)|}{u}.$ For positive nonlinearities under additional structural assumptions, Lu \cite[Theorems 1.2 and 1.6]{LuRCD} established simultaneous bounds for $|\nabla\log u|^2$ and $\frac{f(u)}{u}$ on the same spaces. For the Lane-Emden equation, the analogue of \eqref{r1.1} holds throughout the subcritical range \cite[Theorem 1.1]{LuRCD}. In \cite[Remark 1.7]{LuRCD}, Lu asked whether these estimates extend to every finite sum of subcritical powers with positive coefficients. On smooth Riemannian manifolds of dimension $n\geq2$, Sun \cite[Theorem 1.2]{Sun2026} established both bounds for positive $\mathcal{C}^3$ solutions when $f$ is a finite convex combination of powers with exponents in a compact subinterval of $(1,p_S(n))$. Sun \cite[Proposition 2.10]{Sun2026} extended these bounds to nonlinearities of the form $$f(s)=\int_{[p_-,p_+]}s^t\,d\nu(t), \quad 1<p_-\leq p_+<p_S(n),$$ where $\nu$ is a nonzero finite positive measure. For fixed $p_-$ and $p_+$, the estimate is uniform in $\nu$. Taking $\nu=\sum_{i=1}^m a_i\delta_{p_i}$ shows that the coefficients $a_i>0$ need not sum to one if all $p_i$ lie in $[p_-,p_+]$. Condition \eqref{q1.4} also allows exponents at or below one. For $f(s)=\sum_{i=1}^m a_i s^{p_i}$ with $a_i>0$ and $\max_i p_i<p_S(n)$, choose $\max\{1,\max_i p_i\}<\alpha<p_S(n)$. Then, $$sf'(s)-\alpha f(s)=\sum_{i=1}^m a_i(p_i-\alpha)s^{p_i}\leq0,$$ so $f\in\mathcal F_\alpha$. Theorem \ref{tr1.1} thus answers Lu's question for classical solutions on smooth Riemannian manifolds, even when some $p_i\leq1$. For a broader class of positive nonlinearities, Sun, Wang and Zhang \cite[Theorem 7.1, with $p=2$ and $q_0=\alpha$]{SWZ2026} state a local logarithmic gradient estimate under a global Ricci lower bound. For $n\geq2$ and $1<\alpha<p_S(n)$, they assume that $f\in\mathcal{C}^1((0,\infty))$ is positive on $(0,\infty)$ and that $s^{-\alpha}f(s)$ is nonincreasing on an interval containing the essential range of $u$ on $B_{17r}$. Their estimate controls $|\nabla\log u|$ on $B_r$. The authors state Theorem 7.1 without proof in version 1 of \cite[p. 7 and Section 7]{SWZ2026}. To compare the two estimates, retain the global Ricci lower bound and let $u$ be a positive classical solution of \eqref{eq:1.4} on $B_{2R}(x_0)$ with $f\in\mathcal F_\alpha$ positive on $(0,\infty)$. Fix $x\in B_R(x_0)$ and set $r=\frac{R'}{17}$ with $0<R'<R$. By completeness, $\overline{B_{R'}(x)}$ is compact. Since this closed ball lies in $B_{2R}(x_0)$, the values of $u$ there lie in a compact subinterval of $(0,\infty)$. Applying their estimate at $x$ and letting $R'\uparrow R$ would bound the logarithmic gradient on $B_R(x_0)$. Repeating the argument on $B_{\frac{3R}{2}}(x_0)$ with $r=\frac{R}{68}$ and applying \eqref{e2.17} on smaller balls would also bound $\frac{f(u)}{u}$ on $B_R(x_0)$. Our proof of Theorem \ref{tr1.1} does not use this statement.
	
	We seek an interior estimate for \eqref{eq:1.4} on a geodesic ball without prescribing boundary values. Fix $1<\alpha<p_S(n)$ and assume $\Ric_g\geq-Kg$ on $B_{2R}(x_0)$, with $K\geq0$. For every $f\in\mathcal F_\alpha$ and every positive $\mathcal{C}^2$ solution on this ball, can we bound both $|\nabla\log u|^2$ and $\frac{|f(u)|}{u}$ on $B_R(x_0)$ by $C(n,\alpha)(K+R^{-2})$, even when $f$ changes sign along the solution? 
	\subsection{Main results}\label{ss2}
	\quad\,\,Under the monotonicity assumption of Lu \cite[Theorem 1.3]{Lu2025}, we extend the range
	of $\alpha$ to $(1,p_S(n))$. The estimate controls both quantities uniformly over $\mathcal F_\alpha$, even
	when $f$ changes sign. We use an interior iteration in every dimension.
	For $n\geq3$, we combine it with a weighted energy estimate in conformal variables.
	\begin{theorem}\label{tr1.1}
		Let $(M^n,g)$ be a complete Riemannian manifold of dimension $n\geq1$ without boundary.
		Fix $x_0\in M$, $R>0$, $K\geq0$ and $1<\alpha<p_S(n)$. Assume that $\Ric_g\geq-Kg$ on $B_{2R}(x_0)$ and that $f\in\mathcal{F}_\alpha$.
		Then, every positive $\mathcal{C}^2$ solution of \eqref{eq:1.4} on $B_{2R}(x_0)$ satisfies
		\begin{equation}\label{e1.7}
			\sup_{B_R(x_0)} \left[|\nabla\log u|^2+\frac{|f(u)|}{u}\right] \leq C(n,\alpha)\left(K+\frac{1}{R^2}\right).
		\end{equation}
		The constant depends only on $n$ and $\alpha$.
		Even on $\mathbb{R}^n$, the exponent range is sharp for estimates uniform over $\mathcal{F}_\alpha$.
	\end{theorem}
	
	We require the Ricci lower bound only on $B_{2R}(x_0)$. No a priori bound on $u$ or lower bound on the volume of the ball is needed. The nonlinearity
	may be singular at zero, as in $f(s)=s^{-1}$. For $f\equiv0$ we recover the local Cheng-Yau estimate.
	For $f(s)=s^p$ with $1<p<p_S(n)$ the bound has the form predicted by scaling.
	\begin{remark}\label{re1.2}
		For $f\in\mathcal{C}^1((0,\infty))$, we need only assume that $G(s)=s^{-\alpha}f(s)$ is nonincreasing on $I=u(B_{2R}(x_0))$.
		The estimate is immediate if $u$ is constant.
		Otherwise, $I$ is a nondegenerate interval, and $G'\leq0$ at each finite
		positive endpoint by continuity of $G'$. Extend $G$ beyond each such
		endpoint along its tangent line. The resulting function $\widetilde G\in\mathcal{C}^1((0,\infty))$
		is nonincreasing. Hence, $\widetilde f(s)=s^\alpha\widetilde G(s)$ belongs to $\mathcal{F}_\alpha$ and $\widetilde f(u)=f(u)$ on $B_{2R}(x_0)$.
		Applying Theorem \ref{tr1.1} to $\widetilde f$ proves \eqref{e1.7} with the same constant. Thus, we may choose $\alpha\in(1,p_S(n))$ after fixing the ball and the solution. The constant depends on the range $I$ only through this choice of $\alpha$.
	\end{remark}
	\begin{remark}\label{re1.3}
		In Theorem \ref{tr1.1}, condition \eqref{q1.4} does not require every power in the nonlinearity to be subcritical.
		Fix $1<p<p_S(n)$ and consider $$f_q(s)=s^p-s^q,\quad q>p.$$ Since $s^{-p}f_q(s)=1-s^{q-p}$ decreases strictly on $(0,\infty)$, we have $f_q\in\mathcal{F}_p$ for every $q>p$.
		The exponent $q$ in the absorption term $-s^q$ can be arbitrarily large.
		Under the geometric assumptions of Theorem \ref{tr1.1}, every positive $\mathcal{C}^2$ solution
		of $-\Delta_g u=u^p-u^q$ on $B_{2R}(x_0)$ satisfies
		$$ \sup_{B_R(x_0)} \left(|\nabla\log u|^2+|u^{p-1}-u^{q-1}|\right) \leq C(n,p)\left(K+\frac{1}{R^2}\right), $$
		with a constant independent of $q$. At points where $u>1$, we have $u^{q-p}-1\leq\frac{|f_q(u)|}{u}$. Consequently,
		$$\sup_{B_R(x_0)}u\leq\left[1+C(n,p)\left(K+\frac{1}{R^2}\right)\right]^{\frac{1}{q-p}}.$$
		The limiting bound $1$ is sharp because $u\equiv1$ solves the equation for every $q>p$.
		For fixed $n,p,K,R$, the right-hand side exceeds $1$ by $O(k^{-1})$, where $k=q-p$.
		The comparison argument at the end of Subsection \ref{ss2.2} sharpens this bound to
		$$\sup_{B_R(x_0)}(u-1)_+\leq\frac{C}{k}\exp\left(-\frac{R\sqrt{k}}{8}\right)$$
		for all sufficiently large $k$, with $C$ independent of $k$.
	\end{remark}
	\begin{remark}
		The last estimate in Remark \ref{re1.3} controls only the excess $(u-1)_+$.
		A family of solutions $u_q$ need not converge uniformly to $1$ as $q\longrightarrow\infty$.
		To see this, choose $a\in(0,1)$ with $2a^{p-1}<1$. The solution of
		$$w_q''=w_q^q-w_q^p,\quad w_q(0)=a,\quad w_q'(0)=0$$
		is even. As long as $0<w_q<1$, concavity gives $w_q\leq a$ and hence $-a^p\leq w_q''\leq0$.
		Integrating twice, we find
		$$a-\frac{1}{2}a^pt^2\leq w_q(t)\leq a.$$
		Since $a-2a^p>0$, the solution stays positive and extends to $[-2,2]$.
		Then, $u_q(x)=w_q(x_1)$ solves \eqref{r1.3} on $B_2(0)$ and satisfies $\inf_{B_2(0)}|u_q-1|\geq1-a$ for every $q>p$.
	\end{remark}
	
	Integrating the bound for $|\nabla\log u|$ along minimizing geodesics from $x_0$
	yields a local Harnack inequality. For entire solutions under a global
	Ricci lower bound, we let $R\longrightarrow\infty$ in \eqref{e1.7}.
	
	\begin{corollary}\label{co1.5}
		Under the hypotheses of Theorem \ref{tr1.1},
		$$
		\sup _{B_R(x_0)} u \leq e^{C(n,\alpha)\left(1+\sqrt{K}R\right)} \inf _{B_R(x_0)} u.
		$$
		If $u$ solves \eqref{eq:1.4} on $M$ and $\Ric_g\geq-Kg$ holds globally, then on $M,$
		$$|\nabla\log u|^2+\frac{|f(u)|}{u}
		\leq C(n,\alpha)K.$$
	\end{corollary}
	When $K=0$, the global estimate forces $\nabla\log u$ and $f(u)$ to vanish on $M$.
	If the manifold is connected, $u$ must be constant.
	This conclusion and the two Euclidean examples in Subsection \ref{ss1}
	settle Lu's Liouville conjecture, stated immediately after Theorem 1.5 in \cite{Lu2025}.
	For $n\geq2$, constancy in Euclidean space follows from Wang, Hong and Li \cite[Theorem 1.2]{WHL08},
	even when $f$ changes sign. Taking $\nu=\frac{4}{\alpha-1}>n-2$ in their condition \textup{(F)} reduces it to \eqref{q1.4}.
	
	\begin{corollary}\label{co1.6}
		Let $(M^n,g)$ be a complete, connected Riemannian manifold without boundary,
		with $n\geq1$ and $\Ric_g\geq0$. If $1<\alpha<p_S(n)$ and $f\in\mathcal{F}_\alpha$, every positive entire solution of \eqref{eq:1.4}
		has the form $u\equiv c>0$ with $f(c)=0$. If $f$ has no positive zero, no positive entire
		solution exists. For every $n\geq1$,
		$$\Lambda_n=(1,p_S(n)).$$
	\end{corollary}
	
	Lu \cite[question following (4.14), p. 9]{LuAC} also asked which pairs $(s,t)$ force every positive entire solution of $$-\Delta_g u=au^s-bu^t,\quad a,b>0,$$ to be constant. For $s<t$ and $t>1$, Lu \cite[Theorem 4.6, p. 8]{LuAC} proved that all such solutions
	are constant when $s<p_0(n)$. Under the same geometric assumptions, Corollary \ref{co1.6}
	extends this conclusion to $p_0(n)\leq s<p_S(n)$ for $n\geq2$. Choose
	$$
	\max\{1,s\}<\alpha<\min\{t,p_S(n)\}.
	$$
	Then, $f(z)=az^s-bz^t$ satisfies
	$
	zf'(z)-\alpha f(z)<0,\, z>0.
	$
	For $f_q(s)=s^p-s^q$, the logarithmic gradient estimate is uniform in $q$
	because we can fix $\alpha=p$.
	Let $C_{\mathrm{opt}}(n,\alpha)$ denote the least constant in \eqref{e1.7} that works for all data
	satisfying the hypotheses of Theorem \ref{tr1.1}. For the Lane-Emden equation
	in dimensions $n\geq3$, Lu \cite[Remarks 1.3 and 4.1]{Lu2} discusses polynomial growth bounds as $\alpha\uparrow p_S(n)$.
	For the full class $\mathcal F_\alpha$, we derive a polynomial upper bound for $C_{\mathrm{opt}}(n,\alpha)$
	independently, using \eqref{eq1.8} in dimension three and Proposition \ref{re4.1} for $n\geq4$.
	The next theorem describes how the optimal constant
	for $\mathcal F_\alpha$ grows as $\alpha\downarrow1$ in every dimension and as $\alpha\uparrow5$ in dimension three.
	We write $A\asymp B$ if each quantity is bounded by a constant multiple
	of the other. Subscripts indicate the dependence of the constants.
	
	\begin{theorem}\label{th1.7}
		For every $n\geq1$,
		\begin{equation}\label{eq1.7}
			\lim_{\alpha\downarrow1}(\alpha-1)^2 C_{\mathrm{opt}}(n,\alpha)=8.
		\end{equation}
		In dimension three,
		\begin{equation}\label{eq1.8}
			C_{\mathrm{opt}}(3,\alpha)\asymp
			\frac{1}{(\alpha-1)^2}+\frac{1}{(5-\alpha)^2}
			\quad(1<\alpha<5).
		\end{equation}
		The growth rate as $\alpha\uparrow5$ is sharp even for $f(s)=s^\alpha$ on Euclidean balls.
	\end{theorem}
	For the critical equation $-\Delta_g u=u^5$, Catino and Monticelli \cite[Theorem 1.4]{CM} proved the following
	rigidity result. If a complete\textcolor{black}{, connected,} noncompact three-dimensional Riemannian
	manifold with nonnegative Ricci curvature admits a positive entire solution,
	then the manifold is isometric to $\mathbb R^3$. Every such solution is an Aubin-Talenti
	profile. What changes if we add a positive lower-order term?
	In dimension three, consider a positive nonlinearity $f$ for which $\frac{sf'(s)}{f(s)}$
	approaches the critical exponent $5$ as $s\longrightarrow\infty$. For example, take $f(s)=s^5+as^p$ with $a>0$
	and $1<p<5$. In this case, \begin{center}
		$ 5-\dfrac{sf'(s)}{f(s)}\longrightarrow0$ as $s\longrightarrow\infty. $
	\end{center}
	Thus, no fixed $\alpha<5$ satisfies \eqref{q1.4} on $(0,\infty)$.
	By Remark \ref{re1.2}, we need only choose $\alpha$ so that \eqref{q1.4} holds on the range of $u$
	on a smaller ball. Estimate \eqref{eq1.8} describes how the optimal constant
	grows as $\alpha$ approaches $5$.
	
	\begin{theorem}\label{th1.8}
		Let $(M^3,g)$ be a complete Riemannian manifold without boundary.
		Fix $x_0\in M$, $R>0$ and $K\geq0$. Assume that $\Ric_g\geq-Kg$ on $B_{2R}(x_0)$ and set $\Lambda=K+\frac{1}{R^2}$. Let
		$$f(s)=s^5+as^p-s^5G(s),\quad a>0,\quad 3<p<5,$$
		where $G\in\mathcal{C}^1((0,\infty))$ is nonnegative and nondecreasing. Then, every positive $\mathcal{C}^2$
		solution of \eqref{eq:1.4} on $B_{2R}(x_0)$ satisfies
		\begin{equation}\label{eq1.9}
			\sup_{B_R(x_0)}\left[|\nabla\log u|^2+\frac{|f(u)|}{u}\right]
			\leq C(p)\left(\Lambda+a^{-\frac{4}{p-3}}\Lambda^{\frac{2}{p-3}}\right).
		\end{equation}
		The constant is independent of $a$ and $G$.
		For a uniform estimate near the critical exponent, fix $3<p_*<5$ and set $Y_p=\frac{\Lambda}{(5-p)^2}$.
		For $p_*\leq p<5$,
		$$
		\sup_{B_R(x_0)}\left[|\nabla\log u|^2+\frac{|f(u)|}{u}\right]
		\leq C(p_*)\left[Y_p+\left(\frac{Y_p}{a^2}\right)^{\frac{2}{p-3}}\right].
		$$
		Let $C_{\mathrm{mix}}(p)$ be the least constant in \eqref{eq1.9} over all the above data
		with $p$ fixed. Then, $C_{\mathrm{mix}}(p)\asymp\frac{1}{(5-p)^2}$ as $p\uparrow5.$
	\end{theorem}
	With $G(s)=bs^{Q-5}$, the estimate applies to $f(s)=s^5+as^p-bs^Q$ uniformly in $b\geq0$ and $Q\geq5$.
	If $\Ric_g\geq0$ on $M$ and $M$ is connected, letting $R\longrightarrow\infty$ forces every positive entire
	solution to be constant. Under these assumptions, no positive entire solution exists if $G\equiv0$.
	To see why the growth rate of $C_{\mathrm{mix}}(p)$ is sharp over the whole class,
	take $G\equiv1$. The rescaled function $v=a^{\frac{1}{p-1}}u$ satisfies $-\Delta_g v=v^p$ and
	$$|\nabla\log u|^2+au^{p-1}=|\nabla\log v|^2+v^{p-1}.$$
	Set $K=0$ and $R=1$ and let $a\longrightarrow\infty$ in \eqref{eq1.9}.
	The lower bound for $C_{\mathrm{mix}}(p)$ as $p\uparrow5$ then follows
	from Theorem \ref{th1.7}. Fix $3<p<5$ and a positive solution $v$ of $-\Delta v=v^p$ on $B_1(0)\subset\mathbb R^3$.
	For each $a>0$, apply \eqref{eq1.9} to $u_a=a^{-1/(p-1)}v$ with $K=0$ and $R=\frac12$.
	The left-hand side is independent of $a$. Letting $a\longrightarrow\infty$ and evaluating at the origin gives 
	$$C_{\mathrm{mix}}(p)\geq\frac14\,(v(0))^{p-1}.$$
	Now take $v=u_{5-p}$ from Step 7 of the proof of Theorem \ref{th1.7}.
	The lower bound of order $(5-p)^{-2}$ follows from that pure-power example.
	The lower bound in \eqref{eq1.8} for the full class $\mathcal F_p$ alone would not suffice.
	On $\mathbb R^3$, constancy holds for $1<p<5$ by Li and Zhang \cite[Theorem 1.3]{LZ03} since
	$$
	\bigl(s^{-5}f(s)\bigr)'=a(p-5)s^{p-6}-G'(s)<0.
	$$
	For $f\geq0$, see also Chen and Lin \cite[Theorem 1.3]{CL01} and the earlier results discussed in \cite[Remark 1.1]{LZ03}.
	When $G\equiv0$ and $1<p<5$, no positive entire solution exists on a complete,
	connected, noncompact three-manifold without boundary and with $\Ric_g\geq0$.
	To apply the theorem of Wei \cite[Theorem 1.4]{Wei26}, observe that
	any such solution would satisfy
	$$
	-\Delta_g u=Vu^5,\quad V=1+au^{p-5}>0,\quad \Delta_g V>0,
	$$
	whereas Wei's theorem forces $V$ to be constant. For $3<p<5$ and $\Ric_g\geq0$, we can also deduce constancy from
	He, Sun and Wang \cite[Theorem 2.8(ii)]{HSWsub} provided that
	$$B_G=\sup_{s>0}s^{5-p}\bigl[1-G(s)\bigr]_+<\infty.$$
	The bounds $f(s)\leq(a+B_G)s^p$ and $5f(s)-sf'(s)\geq(5-p)as^p$ imply that
	$$sf'(s)\leq\alpha f(s),\quad \alpha=5-\frac{(5-p)a}{a+B_G}<5.$$
	The function $f$ also extends continuously to zero. If $G\leq1$, then $f(s)\geq as^p$.
	Otherwise, the monotonicity of $G$ ensures that $f(s)\leq-cs^5$ for all sufficiently
	large $s$ and some $c>0$. These bounds verify \cite[(2.4)]{HSWsub} with $p_0=3$.
	The operator exponent in that theorem is $2$.
	
	The restriction $p>3$ in \eqref{eq1.9} concerns a local estimate that holds at every scale.
	To test whether $p>3$ is necessary and whether the dependence on $a$ and $R$
	in \eqref{eq1.9} is sharp, take $G\equiv0$ and consider balls in $\mathbb R^3$. For $a,R>0$ and $1<p<5$, define
	$$
	\mathcal{M}_p(a,R)=\sup_u\,\sup_{B_R(0)}
	\left(|\nabla\log u|^2+u^4+au^{p-1}\right),
	$$
	where $u$ ranges over all positive $\mathcal{C}^2$ solutions of\begin{center}
		$-\Delta u=u^5+au^p$\, on \, $B_{2R}(0)\subset\mathbb R^3$.
	\end{center}
	We impose no boundary condition. To track the dependence on $K$, let $\mathbb X_K$
	denote the complete s imply that connected three-dimensional space form of
	sectional curvature $-\frac{K}{2}$. Then, $\mathbb X_0=\mathbb R^3$ and $\Ric_g=-Kg$ on $\mathbb X_K$. For $o\in\mathbb X_K$, set
	$$
	\mathcal W=|\nabla\log u|^2+\frac{|f(u)|}{u},\quad
	\mathcal M_f(K,R)=\sup_u\,\sup_{B_R(o)}\mathcal W,
	$$
	where $u$ ranges over all positive $\mathcal{C}^2$ solutions of $-\Delta_g u=f(u)$ on $B_{2R}(o)\subset\mathbb X_K$,
	again with no boundary condition. The outer supremum in $\mathcal M_f(K,R)$
	takes values in $[0,+\infty]$, with the convention $\sup\varnothing=0$.
	Under the additional hypotheses $f>0$ and \eqref{r1.14} of Theorem \ref{th1.10},
	Step 3 of the proof constructs a solution in this class.
	For $f(s)=s^5+as^p$, write $\mathcal M_p(a,K,R)=\mathcal M_f(K,R)$. In particular, $\mathcal M_p(a,0,R)=\mathcal M_p(a,R)$.
	
	\begin{theorem}\label{th1.9}
		For $3<p<5$ and all $a,R>0$,
		\begin{equation}\label{eq1.10}
			\mathcal{M}_p(a,R)\asymp_p\frac{1}{R^2}+(aR)^{-\frac{4}{p-3}}.
		\end{equation}
	More generally, for $3<p_*\leq p<5$, $K\geq0$ and $a,R>0$,
			\begin{equation}\label{eq1.11}
				\mathcal M_p(a,K,R)\asymp_{p_*}
				Y_p+\left(\frac{Y_p}{a^2}\right)^{\frac{2}{p-3}},
				\quad Y_p=\frac{K+R^{-2}}{(5-p)^2}.
			\end{equation}
			The lower bound holds at the center of a suitable positive radial solution.
			In the Euclidean case,
			$$\mathcal M_p(a,R)\asymp_{p_*}\frac{1}{(5-p)^2R^2}
			+\bigl[(5-p)aR\bigr]^{-\frac{4}{p-3}}.$$
		If $1<p<3$, then $\mathcal{M}_p(a,R)=\infty$ for every $a,R>0$. At $p=3$, the supremum is infinite
		whenever $aR$ is sufficiently small.
	\end{theorem}
	
	Brezis and Nirenberg \cite[Corollary 2.3, Example 2.3 and Theorem 2.4, pp. 470-472]{BN} identified the same cubic threshold for the
	homogeneous Dirichlet problem on smooth, bounded, strictly star-shaped
	domains in $\mathbb R^3$. They proved that $-\Delta u=u^5+au^p$ has a positive solution for every $a>0$
	when $3<p<5$. For $1<p\leq3$, no such solution exists for sufficiently small $a>0$.
	For fixed $2<p<5$, Atkinson and Peletier \cite[Theorem A(c)]{AP89} proved that $a[u(0)]^{p-3}$ tends to a positive
	constant as $u(0)\longrightarrow\infty$ along the radial solution branch in the unit ball.
	Rescaling the radial solutions in \cite[Proposition 2 and Theorem A(a)-(c)]{AP89} recovers both cases in which the
	supremum in Theorem \ref{th1.9} is infinite. It also recovers the lower bound
	in \eqref{eq1.10} for $3<p<5$ when $aR^{\frac{5-p}{2}}$ is sufficiently small.
	For $3<p<5$, let $u_a$ be a least-energy solution of the Dirichlet problem
	on a smooth, bounded, star-shaped domain in $\mathbb R^3$. Gao and Ma \cite{GM} proved
	that $a\|u_a\|_\infty^{p-3}$ converges to a positive constant along a subsequence as $a\downarrow0$.
	For arbitrary positive Dirichlet solutions on a fixed smooth bounded
	domain in $\mathbb R^3$ and fixed $3<p<5$, the results of Gao and Ma \cite[Theorem 1.1\,(2)\,(a),\,(e),\,(f)]{GMmulti} imply that
	$a\|u_a\|_\infty^{p-3}=O(1)$ as $a\downarrow0.$
	Suppose this product diverges to infinity along a sequence.
	Pass to a subsequence and apply parts (a) and (f) with $q=p+1$ and $\varepsilon=a$.
	The resulting bound at each peak is $a\,u_a(x_{j,a})^{p-3}\leq C$. Part (e) bounds the solution from above
	by a finite sum of bubbles, so $\|u_a\|_\infty\leq C\max_j u_a(x_{j,a})$. These two bounds contradict the
	assumed divergence.
	For $a>0$ and $1<p<5$, Li and Zhang \cite[Theorem 1.6 and Remark 1.7]{LZ03} proved that every positive solution
	of $-\Delta u=u^5+au^p$ in $B_{3R}\subset\mathbb R^3$ with $\sup_{B_R}u\geq1$ satisfies
	$$
	\left(\sup_{B_R}u\right)\left(\inf_{B_{2R}}u\right)\leq\frac{C(a,p)}{R}.
	$$ For fixed $3<p<5$, the supremum-infimum estimate of Bahoura \cite{Bah08}
	applied to $v(x)=\sqrt R\,u(Rx)$ gives
	$$\left(\sup_{B_R}u\right)\left(\inf_{B_{2R}}u\right)\leq\frac{C(p)}{R}$$
	when $aR^{\frac{5-p}{2}}$ is sufficiently small. The upper bound in \eqref{eq1.10} holds for every
	positive local solution, regardless of its boundary values or symmetry.
	Radial solutions suffice for the matching lower bound. 
	On $\mathbb H^3=\mathbb X_2$, Carri\~{a}o, Lehrer, Miyagaki and Vicente \cite[Theorem 1.1(ii)-(iii)]{CLMV19} proved that the same equation has a nontrivial $H^1$ solution for every $a>0$ if $3<p<5$ and for all sufficiently large $a$ if $1<p\leq3$. Estimate \eqref{eq1.11} bounds both terms of $\mathcal W$ for all positive local solutions without prescribing boundary values. The comparison constants depend only on $p_*$ and are uniform in $K\geq0$, $a,R>0$ and $p_*\leq p<5$.
	
	\begin{remark}
		To justify the rescaling argument, consider the radial branch in \cite{AP89}.
		Fix $1<p<5$. For each $c>0$, we seek a parameter $\lambda(c)>0$ and a positive radial
		Dirichlet solution $v_c$ on $B_1(0)$ such that
		$$
		v_c(0)=c,\quad -\Delta v_c=v_c^5+\lambda(c)v_c^p.
		$$
		Consider the regular solution of
		$$
		-y_\lambda''-\frac{2}{r}y_\lambda'=(y_\lambda)_+^5+\lambda(y_\lambda)_+^p,\quad
		y_\lambda(0)=c,\quad y_\lambda'(0)=0,\quad \lambda\geq0.
		$$
		Taking positive parts allows the solution to continue past its first zero, if one exists.
		Near the origin, a contraction argument for the integral equation
		with kernel $s\left(1-\frac{s}{r}\right)$ proves local existence and continuous dependence on $\lambda$.
		For $r>0$, integration gives
		$$0<-y_\lambda'(r)\leq\frac{r}{3}\left(c^5+\lambda c^p\right).$$
		The solution therefore extends to every finite interval, and $\lambda\longmapsto y_\lambda(1)$ is continuous.
		At $\lambda=0$,
		$$y_0(r)=c\left(1+\frac{c^4r^2}{3}\right)^{-\frac{1}{2}}>0.$$
		For $\lambda>0$, set $t=\sqrt{\lambda c^{p-1}}\,r$ and $y_\lambda(r)=cw_\lambda(t)$. The rescaled equation is
		$$
		-w_\lambda''-\frac{2}{t}w_\lambda'=(w_\lambda)_+^p+\frac{c^{5-p}}{\lambda}(w_\lambda)_+^5,\quad
		w_\lambda(0)=1,\quad w_\lambda'(0)=0.
		$$
		As $\lambda\longrightarrow\infty$, the coefficient of the fifth power tends to zero.
		By continuous dependence, the rescaled solutions converge on compact intervals
		to the solution $w$ with right-hand side $w_+^p$ and the same initial data. Since $1<p<5$, the Liouville
		theorem of Gidas and Spruck \cite{GS2} rules out a positive entire solution of $-\Delta w=w^p$
		in $\mathbb R^3$. Hence, $w$ has a finite first zero. Integrating the equation up
		to that zero shows that $w'<0$ there. Choose $t_0$ just beyond it.
		For large $\lambda$, both $w_\lambda(t_0)<0$ and $t_0<\sqrt{\lambda c^{p-1}}$ hold. Monotonicity then forces $y_\lambda(1)<0$.
		By continuity, some $\lambda(c)>0$ satisfies $y_{\lambda(c)}(1)=0$. The solution decreases strictly,
		so it stays positive on $[0,1)$. Take $v_c(x)=y_{\lambda(c)}(|x|)$. We need no uniqueness assumption on $\lambda(c)$. Indeed, \cite[Theorem A]{AP89} applies to a solution pair with prescribed central value $c$.
		Here $N=3$ and the exponent denoted by $q$ there is our $p$.
		For each $c$ we may therefore select any such pair. Parts (a), (b) and (c) apply respectively
		to $1<p<2$, $p=2$ and $2<p<5$.
		Set
		$
		\rho_c=\left(\frac{\lambda(c)}{a}\right)^{\frac{2}{5-p}}.
		$
		The rescaled function $\rho_c^{-\frac{1}{2}}v_c\left(\frac{x}{\rho_c}\right)$ is admissible whenever $\rho_c\geq 2R$.
		Evaluating at the center, we obtain $$\mathcal M_p(a,R)\geq\frac{c^4}{\rho_c^2}.$$
		For $1<p<3$, the asymptotics in \cite[Theorem A]{AP89}  imply that$$
		\rho_c\longrightarrow\infty,\quad\frac{c^4}{\rho_c^2}\longrightarrow\infty$$ as $c\longrightarrow\infty.$
		At $p=3$, the same argument applies if $2aR<\lim_{c\longrightarrow\infty}\lambda(c).$
		For $3<p<5$, we have $\lambda(c)\asymp_p c^{3-p}$ for large central values. Choose
		$
		c=A_p\left(aR^{\frac{5-p}{2}}\right)^{-\frac{1}{p-3}}
		$
		with $A_p>0$ sufficiently small. Then, $$2R\leq\rho_c\leq C(p)R$$ whenever $aR^{\frac{5-p}{2}}$ is sufficiently small.
		Section \ref{s4.3} proves the Euclidean lower bounds and the unboundedness assertions of Theorem \ref{th1.9} directly, without using the Dirichlet branch.
	\end{remark}
	
	Consider the gap between $5$ and $\frac{sf'(s)}{f(s)}$ where $f(s)>0$.
	We now let the lower bound on this gap depend on $\frac{f(s)}{s}$.
	We use $f_+(s)=\max\{f(s),0\}$ to state the condition even when $f$ changes sign. As before, $\Lambda=K+\frac{1}{R^2}$.
	
	\begin{theorem}\label{th1.10}
		Let $(M^3,g)$ be a complete Riemannian manifold without boundary.
		Fix $x_0\in M$, $R>0$ and $K\geq0$, and assume $\Ric_g\geq-Kg$ on $B_{2R}(x_0)$. Let $\omega:[0,\infty)\longrightarrow(0,2]$ be continuous
		and nonincreasing. Suppose that $t^\nu\omega(t)$ is nondecreasing on $(0,\infty)$
		for some $0\leq\nu<\frac{1}{2}$. Set
		$$\Phi(t)=t(\omega(t))^2\quad(t\geq0).$$
		If $f\in\mathcal{C}^1((0,\infty))$ satisfies
		\begin{equation}\label{r1.12}
			5f(s)-sf'(s)\geq f_+(s)\omega\left(\frac{f_+(s)}{s}\right)\quad(s>0),
		\end{equation}
		then every positive $\mathcal{C}^2$ solution of \eqref{eq:1.4} on $B_{2R}(x_0)$ satisfies
		\begin{equation}\label{r1.13}
			\sup_{B_R(x_0)}\mathcal W\leq C(\nu)\Phi^{-1}(\Lambda).
		\end{equation}
		Assume further that $f>0$ and that, for some $L\geq1$,
		\begin{equation}\label{r1.14}
			\omega\left(\frac{f(s)}{s}\right)\leq 5-\frac{sf'(s)}{f(s)}
			\leq\min\left\{2,L\omega\left(\frac{f(s)}{s}\right)\right\}\quad(s>0).
		\end{equation}
		Then, for every $K\geq0$ and $R>0$,
		\begin{equation}\label{r1.15}
			\mathcal M_f(K,R)\asymp_{\nu,L}\Phi^{-1}(\Lambda).
		\end{equation}
		A suitable positive radial solution realizes the lower bound at the center.
		For every such $\omega$, there exists a positive $f\in\mathcal{C}^1((0,\infty))$ that satisfies \eqref{r1.14}
		with $L=1$.
	\end{theorem}
	
	The upper bound \eqref{r1.13} allows $f$ to change sign. For every positive $f$ satisfying \eqref{r1.14}, the matching lower bound in \eqref{r1.15} holds on $\mathbb X_K$.
	The example with $L=1$ shows that \eqref{r1.13} has optimal order over the class
	defined by \eqref{r1.12}. Choosing $\omega(t)=\frac{\sigma}{1+\left(\frac{t}{A}\right)^\theta}$ recovers Theorem \ref{thm:gap} with the parameter
	restrictions stated there. With a different choice of $\omega$, the theorem applies to the following logarithmic perturbation.
	
	\begin{corollary}\label{c1.11}
		Under the geometric assumptions of Theorem \ref{th1.10}, every positive $\mathcal{C}^2$ solution of
		$$-\Delta_g u=\frac{u^5}{\log(1+u^2)}\,\,\text{on }\,\,B_{2R}(x_0)$$
		satisfies
		$$\sup_{B_R(x_0)}\left[|\nabla\log u|^2+\frac{u^4}{\log(1+u^2)}\right]
		\leq C\Lambda\log^2(e+\Lambda).$$
		For $f(s)=\frac{s^5}{\log(1+s^2)}$,
		$\mathcal M_f(K,R)\asymp\Lambda\log^2(e+\Lambda).$
	\end{corollary}
	
	For the related nonlinearity $g_\alpha(s)=\frac{s^5}{\log^\alpha(e+s)}$, Pardo and Sanju\'an \cite[Theorem 1.2]{PS20} studied
	positive radial Dirichlet solutions on a fixed Euclidean ball as $\alpha\downarrow0$.
	In dimension three, fix $0<\alpha\leq2$ and let $\rho(d)$ denote the first zero of the
	radial solution with central value $d$. By \cite[(2.7)-(2.8) and Lemma 3.4]{PS20}, for all sufficiently large $d$,
	$$\frac{d^2}{\log^{1+\frac{\alpha}{2}}(e+d)}\leq\frac{C(\alpha)}{\rho(d)},\quad
	\frac{g_\alpha(d)}{d}\leq\frac{C(\alpha)}{\rho(d)^2}\log^2\left(e+\frac{1}{\rho(d)}\right).$$
	To derive the second inequality, square the first and use $d\leq\frac{1}{\rho(d)}$ for
	large $d$ to compare the logarithms. In Corollary \ref{c1.11} the nonlinearity
	is fixed and behaves like $s^3$ near zero, whereas $g_\alpha(s)\sim s^5$ there.
	The upper bound controls both terms of $\mathcal W$ for every positive local
	solution at every radius. For a suitable radial solution on $\mathbb X_K$, their sum at the center has the same order.
	
	For related universal estimates on Euclidean domains, see Souplet \cite[Section 3]{Soup23}
	and Quittner and Souplet \cite{QS25}. For the logarithmic perturbation above,
	$\frac{f(\lambda s)}{f(\lambda)}\longrightarrow s^5$ as $\lambda\longrightarrow\infty$ for every $s>0$. The limiting equation $-\Delta v=v^5$ in $\mathbb R^3$ admits the bounded
	positive entire solution $V_1$ defined after \eqref{q1.0}. The Liouville hypothesis
	at infinity therefore fails. The estimate in \cite{QS25} that uses the behavior
	of the nonlinearity near zero requires an a priori upper bound on
	the solution.
	
	\textbf{Outline and ideas of the proofs.} The two restrictions on $\alpha$
	in Theorem \ref{tr1.1} enter at different stages of the proof. Write $h=\frac{f(u)}{u}$ and $h_\pm=(\pm h)_+$.
	If $f(a)<0$, then by \eqref{q1.4},
	$$-f(s)\geq -f(a)\left(\frac{s}{a}\right)^\alpha$$ for $s\geq a.$
	Since $\alpha>1$, the Keller-Osserman comparison argument
	\cite{Keller,Osserman}, which we adapt to geodesic balls in
	Subsection \ref{ss2.2}, bounds $h_-$.
	The Bochner estimate for $|\nabla\log u|^2$ still involves $h_+$. Our bound for $h_+$
	depends on the oscillation of $\log u$. To estimate this oscillation by
	integrating along geodesics, we would already need a gradient bound.
	For $n\geq3$, we first derive a local $L^p$ bound for $h_+$ with $p>\frac{n}{2}$.
	We combine two divergence identities for $v=u^{-\frac{2}{n-2}}$ and $\log u$ to estimate
	the weighted energy. Since $p_S(n)-\alpha>0$, the term $h_+|\nabla\log u|^2$ has a positive coefficient. We prove both identities directly in Lemma \ref{lem2.11}.
	Remark \ref{rem:HSW-parameters} explains how they also follow from the two-parameter formula of
	He, Sun and Wang \cite[Lemma 3.6, (3.8)]{HSWsub}.
	Both identities follow from the two-parameter formula of He, Sun
	and Wang \cite[Lemma 3.6, (3.8)]{HSWsub}, as explained in Remark \ref{rem:HSW-parameters}. The weight is constant in
	dimension three. In higher dimensions, we remove it using a reverse
	H\"older inequality and a comparison with local infima.
	Specifically, \eqref{e2.17} converts the weight in \eqref{eq3.20} into an extra power $\frac{\gamma}{\alpha-1}$
	of $h_+$ in Corollary \ref{c3.4}, where $\gamma=\frac{2(n-3)}{n-2}$. After rescaling as in Section \ref{S3},
	the integral estimate reads
	$$\frac{1}{\operatorname{vol}_g(B_1)} \int_{B_1}h_+^p\,d\operatorname{vol}_g\leq C(n,\alpha), \quad p=2+\frac{2(n-3)}{(n-2)(\alpha-1)}>\frac{n}{2}.$$
	To pass to a pointwise estimate, set $S(t)=\sup_{\overline{B_t}}|\nabla\log u|^2$. At a point $y$ where $h(y)>0$,
	we use $S(t)$ to choose a ball centered at $y$ small enough that
	$\frac{u}{u(y)}$ stays between two fixed positive constants. The growth estimate and the mean-value inequality for the weakly subharmonic function $\left[\left(\frac{u(y)}{u}\right)^{\alpha-1}-1\right]_+$ provide a lower bound for the fraction of the ball on which $u<u(y)$. On this set, \eqref{q1.4} and the lower
	bound on $\frac{u}{u(y)}$  imply that$h\geq c(n,\alpha)h(y)$. For $\frac{1}{2}\leq s<t\leq1$, we combine these bounds with the integral estimate to obtain
	$$\sup_{B_{\frac{s+t}{2}}}h_+ \leq C\left[\frac{1}{(t-s)^2}+(1+S(t))^\theta\right], \quad \theta=\frac{n+2}{2(p+1)}<1.$$
	The extra factor $h_+(y)$ in the volume estimate \eqref{o3.14}
	accounts for $p+1$ in the denominator of $\theta$ in \eqref{eq:3.27}. Since $p>\frac{n}{2}$, we have $\theta<1$. Young's inequality in
	the Bochner estimate yields
	$$S(s)\leq\frac{1}{8}S(t)+\frac{C}{(t-s)^2}.$$
	In dimensions one and two, logarithmic cutoffs lead to the same
	inequality. In every dimension, we iterate this inequality to bound $|\nabla\log u|$
	and then compare the solution with its local infima to bound $h_+$.
	
	Section \ref{s2} collects the analytic and geometric preliminaries,
	estimates the reaction quotient locally and derives the conformal
	divergence identities. In Section \ref{S3} we prove Theorem \ref{tr1.1} and its
	corollaries. Section \ref{S4} contains the proofs of Theorems \ref{th1.7}-\ref{th1.10} and Corollary \ref{c1.11}.
	We use the sharp dependence on $\alpha$ in \eqref{eq1.8} to derive a local
	estimate under a variable lower bound on $5f(s)-sf'(s)$. In Appendix \ref{A1} we deduce the
	three-dimensional Liouville theorem from the preliminary estimates
	in Section \ref{s2} and the result of He, Sun and Wang \cite[Theorem 2.9\,(II)]{HSWsub}. This argument
	is independent of Theorem \ref{tr1.1}.
	\section{Preliminary estimates and conformal formulation}\label{s2}
	
	\quad\,\,The local estimates in this section will be used in the proof of Theorem \ref{tr1.1} and in Section \ref{S4}. For $n\geq3$, we also derive the conformal divergence identities needed for the weighted energy estimate \eqref{r3.1}. Throughout this section, $(M^n,g)$ is a smooth complete Riemannian manifold without boundary, with $n\geq1$. We use the convention $\Delta_g=\operatorname{div}_g\nabla$ and write $d\mu=d\operatorname{vol}_g$. Unless otherwise specified, all gradients, inner products and tensor norms are taken with respect to $g$. For $x\in M$ and $r>0$, we denote by $B_r(x)$ the geodesic ball of radius $r$ centered at $x$ and write $B_r=B_r(x)$ when the center is clear. Distance comparisons are understood within the connected component of $M$ containing the center. For a geodesic ball $B$ and $z\in L^1(B,d\mu)$, we set $$ \fint_B z\,d\mu =\frac{1}{\operatorname{vol}_g(B)}\int_B z\,d\mu. $$ Recall that, for $\alpha\in\mathbb{R}$, the class $\mathcal{F}_\alpha$ consists of all functions $f\in\mathcal{C}^1((0,\infty))$ for which $s\mapsto s^{-\alpha}f(s)$ is nonincreasing on $(0,\infty)$. Equivalently, $f$ satisfies the structural condition \eqref{q1.4}.
	\subsection{Local analytic inequalities}\label{ss2.1}
	
	\quad\,\,We collect the local estimates and comparison principles used below, specifying where each curvature bound is needed. The estimates are normalized by volume and require no uniform lower bound on ball volumes. Let $f\in\mathcal{C}^1((0,\infty))$ and let $u$ be a positive $\mathcal{C}^2$ solution of \eqref{eq:1.4} on an open set $\Omega\subset M$. Set 
	\begin{equation}\label{q2.1}
		w=\log u,\quad X=\nabla w,\quad q=|X|^2,\quad
		h=\frac{f(u)}{u},\quad h_\pm=(\pm h)_+.
	\end{equation}
	Here $h$ is a function on $\Omega$, with
	$h=h_+-h_-$ and $|h|=h_++h_-$. 
	Since $X=\frac{\nabla u}{u}$ and
	$\Delta_g u=-f(u)$, the chain rule gives
	\begin{equation}\label{q2.2}
		\Delta_g w =\frac{\Delta_g u}{u} -\frac{|\nabla u|^2}{u^2} =-q-h,\quad \nabla h =\frac{uf'(u)-f(u)}{u^2}\nabla u =[f'(u)-h]X. 
	\end{equation}
	If, in addition, $f\in\mathcal{F}_\alpha$, then
	evaluating \eqref{q1.4} at $s=u$ and dividing
	by $u>0$ yields
	$f'(u)\leq\alpha h.$
	On every compact subset of $\Omega$, the values of $u$
	lie in a compact subinterval of $(0,\infty)$.
	Since $u\in\mathcal{C}^2(\Omega)$ and $f\in\mathcal{C}^1((0,\infty))$,
	$f(u),h,q\in\mathcal{C}^1(\Omega)$.
	In particular, $f(u)\in W^{1,p}_{\mathrm{loc}}(\Omega)$ for every $1<p<\infty$. By interior elliptic regularity \cite{GT} applied to $-\Delta_g u=f(u)$ in smooth local coordinates, $u\in W^{3,p}_{\mathrm{loc}}(\Omega)$ for every $1<p<\infty$. Combining this Sobolev regularity with the positivity and $\mathcal{C}^2$ regularity of $u$, we conclude that
	$$w\in W^{3,p}_{\mathrm{loc}}(\Omega),\quad q\in\mathcal{C}^1(\Omega) \cap W^{2,p}_{\mathrm{loc}}(\Omega)\quad (1<p<\infty).$$
	Throughout the paper, third derivatives of $u$ and $w$ are understood in the weak sense. The corresponding differential identities hold almost everywhere and in the sense of distributions. Let $z\in W^{1,2}_{\mathrm{loc}}(\Omega)$ and $F\in L^1_{\mathrm{loc}}(\Omega)$. We write $-\Delta_g z\leq F$ weakly in $\Omega$ if
	$$\int_\Omega\langle\nabla z,\nabla\varphi\rangle\,d\mu
	\leq\int_\Omega F\varphi\,d\mu$$
	for every nonnegative $\varphi\in\mathcal{C}_c^\infty(\Omega)$. We use the analogous convention for the reverse inequality and for equality. Here $F$ may depend on $z$ and $\nabla z$.
	
	The following local estimates are standard consequences of Laplacian comparison and Calabi's support construction \cite[Lemma 3.4 and Theorem 3.6]{Wei}. See also \cite[Corollary 2.11]{MMU} for the distributional Laplacian of the distance function when $n\geq2$ and \cite[proof of Theorem 1.2, pp. 159-160]{LY} for the radial cutoff estimates.
	\begin{lemma}
		\label{lem2.1}
		Let $x\in M$, $R>0$ and $K\geq0$. Suppose that $\Ric_g\geq-Kg$ on $B_R(x)$ and set $r=d_g(x,\cdot)$. 
		\begin{itemize}
			\item[\rm(i)] The distance function satisfies
			\begin{equation}\label{q2.3}
				\Delta_g r \leq C(n)\left(\frac{1}{r}+\sqrt{K}\right), \quad \Delta_g(r^2) \leq C(n)\left(1+\sqrt{K} r\right).
			\end{equation}
			The first inequality holds on $B_R(x)\setminus\{x\}$ and the
			second on all of $B_R(x)$, both in the barrier and
			distributional senses.
			\item[\rm(ii)] Let $0<t\leq \frac{R}{2}$ and suppose that $Kt^2\leq C_0$
			for some $C_0\geq0$.
			Fix a smooth nonincreasing function
			$\psi:[0,\infty)\longrightarrow[0,1]$ such that
			$$
			\psi(s)=
			\begin{cases}
				1, & 0\leq s\leq1,\\
				0, & s\geq2.
			\end{cases}
			$$ Set 
			$\vartheta=\psi^2, \zeta=\vartheta \left(\frac{r}{t}\right).$
			Then, $\zeta=1$ on $B_t(x)$ and $\zeta=0$ outside $B_{2t}(x)$.
			Moreover, for some $C=C(n,C_0,\psi)$,
			\begin{equation}\label{q2.4}
				\frac{|\nabla \zeta|^2}{\zeta} \leq \frac{C}{t^2}, \quad \Delta_g \zeta \geq-\frac{C}{t^2}.
			\end{equation}
			The first estimate holds almost everywhere on $\{\zeta>0\}$
			and the second holds distributionally on $B_{2t}(x)$.
			At each cut point $y$ of $x$ with $\zeta(y)>0$, the cutoff $\zeta$
			admits a smooth lower support $\zeta_y$. This support satisfies both
			estimates in \eqref{q2.4} at $y$ with the same constant.
		\end{itemize}	
	\end{lemma}
	We next record the Bishop-Gromov
	volume comparison theorem \cite[Theorem 4.1]{Wei}.
	\begin{lemma} \label{le2.1}
		Let $x\in M$.
		Let $0<a\leq b$ and $K,C_0\geq0$. Suppose that $\Ric_g\geq-Kg$ on $B_b(x)$ and $Kb^2\leq C_0$. Then, \begin{equation}\label{e2.5} \frac{\operatorname{vol}_g(B_b(x))}{\operatorname{vol}_g(B_a(x))} \leq C(n,C_0)\left(\frac{b}{a}\right)^n. \end{equation} If $K=0$, the constant can be taken to be one.
	\end{lemma}
	
	Only the indicated local Ricci bounds are needed in Lemmas \ref{lem2.1} and \ref{le2.1}. Indeed, each minimizing segment from the center to a point of the ball lies in that ball. We compare the radial Jacobians up to the cut time and integrate in polar coordinates, extending the Jacobians by zero beyond the cut time. For a cut point $y\neq x$, let $x_\varepsilon$ lie at distance $\varepsilon<\frac{1}{2}d_g(x,y)$ from $x$ along such a segment. The remaining segment stays in the same ball, so comparison applies to Calabi's smooth upper support $\varepsilon+d_g(x_\varepsilon,\cdot)$ at $y$. Since $\vartheta$ is nonincreasing, the function $\vartheta\left(\frac{\varepsilon+d_g(x_\varepsilon,\cdot)}{t}\right)$ is a smooth lower support at $y$ for the cutoff $\zeta$ in \eqref{q2.4}.
	
	On a circle of length $L$, let $x^*$ be the point antipodal to $x$. Differentiation with respect to arc length gives
	$$\Delta_g r=2\delta_x-2\delta_{x^*},\quad
	\Delta_g(r^2)=2-2L\delta_{x^*}$$
	in distributions. On the line, the terms supported at the antipode are absent. In both cases, the term $2\delta_x$ in $\Delta_g r$ explains why the first inequality in \eqref{q2.3} excludes $x$.
	
	We collect the local analytic inequalities used throughout the paper. These are consequences of the Sobolev and Harnack-Moser inequalities of Saloff-Coste \cite{SC,SCbook}. We state them in volume-normalized form and specify the curvature bounds required in each case.
	
	\begin{lemma}\label{lem2.3}
		Let $x\in M$, $t>0$ and $K,C_0\geq0$ satisfy $Kt^2\leq C_0$. Write $B_s=B_s(x)$, let $z\geq0$ belong to $W^{1,2}_{\mathrm{loc}}$ on the ball where the differential inequality is assumed and use the weak formulations given above. 
		\begin{enumerate}
			\item[\rm{(i)}]
			If $\Ric_g\geq-Kg$ on $B_{4t}$, then every
			$\xi\in W^{1,2}_0(B_{2t})$ satisfies
			\begin{equation}\label{e2.6}
				\left(\fint_{B_{2t}}|\xi|^{2\chi}\,d\mu
				\right)^{\frac{1}{\chi}}
				\leq Ct^2\fint_{B_{2t}}
				\left(|\nabla\xi|^2+t^{-2}|\xi|^2\right)d\mu,
			\end{equation}
			where $\chi=\frac{n}{n-2}$ if $n\geq3$.
			If $n\leq2$, any fixed $\chi\in(1,\infty)$
			is admissible.
			
			\item[\rm{(ii)}]
			Suppose that $\Ric_g\geq-Kg$ on $B_{4t}$
			and $\Delta_g z\leq Hz$ weakly there, where $H\geq0$
			and $Ht^2\leq C_0$. Then,
			\begin{equation}\label{e2.7}
				\left(\fint_{B_t}z^p\,d\mu\right)^{\frac{1}{p}}
				\leq C\operatorname*{ess\,inf}_{B_t}z
				\quad (0<p\leq1),
			\end{equation}
			with the same constant for all such $p$.
			
			\item[\rm{(iii)}]
			Suppose that $\Ric_g\geq-Kg$ on $B_{2t}$ and $\Delta_g z+\langle\mathbf{b},\nabla z\rangle \geq-c_0z$ weakly on $B_{2t},$ where $\mathbf{b}$ is a bounded measurable vector field, $c_0\geq0$ is a constant, and $t\|\mathbf{b}\|_{L^\infty(B_{2t})}+t^2c_0\leq C_0.$ 
			Then,
			\begin{equation}\label{e2.8}
				\operatorname*{ess\,sup}_{B_{\frac{t}{2}}}z
				\leq C\fint_{B_t}z\,d\mu.
			\end{equation}
			
			\item[\rm{(iv)}]
			Suppose that $\Ric_g\geq-Kg$ on $B_t$, $z\in L^1(B_t,d\mu)$
			and $\Delta_g z\geq0$ weakly on $B_t$. Then,
			$$\operatorname*{ess\,sup}_{B_{\frac{t}{2}}}z
			\leq C\fint_{B_t}z\,d\mu.$$
		\end{enumerate}
		The constants depend only on $n$ and $C_0$, with additional dependence on $\chi$ in \rm{(i)} when $n\leq2$. 
	\end{lemma}
	\begin{proof}[Proof of Lemma \ref{lem2.3}]
		\rm{(i)}
		Choose $N=n$ for $n\geq3$ and $N=\frac{2\chi}{\chi-1}$ for $n\leq2$. In either case, $\chi=\frac{N}{N-2}$. Since $\Ric_g\geq-Kg$ on $B_{4t}$ and $2t\sqrt{K}\leq2\sqrt{C_0}$, the local Sobolev inequality in \cite[Theorem 3.1]{SC} implies that 
		$$\left(\int_{B_{2t}}|\xi|^{2\chi}\,d\mu \right)^{\frac{1}{\chi}} \leq Ct^2 [\operatorname{vol}_g(B_{2t})]^{-\frac{2}{N}} \int_{B_{2t}} \left(|\nabla\xi|^2+t^{-2}|\xi|^2\right)d\mu$$ 
		for every $\xi\in\mathcal{C}_c^\infty(B_{2t})$. Dividing by $[\operatorname{vol}_g(B_{2t})]^{\frac{1}{\chi}}$ and using $\frac{1}{\chi}+\frac{2}{N}=1$ leads to \eqref{e2.6} for smooth compactly supported functions. For $\xi\in W^{1,2}_0(B_{2t})$, choose a sequence $\{\xi_j\}\subset\mathcal{C}_c^\infty(B_{2t})$ such that $\xi_j\longrightarrow\xi$ in $W^{1,2}(B_{2t}).$ Passing to a subsequence, we may assume that $\xi_j\longrightarrow\xi$ almost everywhere in $B_{2t}$. Apply \eqref{e2.6} to $\xi_j$ and pass to the limit, using Fatou's lemma on the left-hand side and strong convergence on the right-hand side. 
		
		\medskip\noindent
		\rm{(ii)}\enspace
		{\color{black}In this part, we use the parabolic weak Harnack inequality
			for nonnegative weak supersolutions. In \rm{(iii)}, we use the parabolic
			mean-value inequality for nonnegative weak subsolutions. We apply these}
		estimates of Saloff-Coste \cite[Sections 4-5, pp. 424-426]{SC}
		for operators of the form 
		$\mathcal{L}z
		=-\Delta_g z-\langle\mathbf{b},\nabla z\rangle+cz.$
		If $z$ is a weak subsolution or supersolution of $\mathcal{L}z=0$,
		then its time-independent extension $Z(y,\tau)=z(y)$ is a weak
		subsolution or supersolution, respectively, of
		$\partial_\tau Z+\mathcal{L}Z=0$.
		To see this, let $\varphi$ be a nonnegative smooth test
		function compactly supported in the corresponding
		space-time cylinder. The parabolic weak formulation follows
		by testing the elliptic inequality with $\varphi(\cdot,\tau)$
		and integrating in $\tau$, since
		$$\int Z(y,\tau)\partial_\tau\varphi(y,\tau)\,d\tau =z(y)\int\partial_\tau\varphi(y,\tau)\,d\tau=0.$$ 
		In both applications we use exponent one. For spatial radius $r$ we use the Ricci bound on $B_{2r}$ and control
		$r^2\bigl(K+\|\mathbf{b}\|_{L^\infty(B_{2r})}^2+|c|\bigr)$, with $\mathbf{b}$ bounded and measurable.
		For either sign of the constant $c$, we may apply the parabolic estimate to $e^{c\tau}Z$, which satisfies the corresponding inequality without a zeroth-order term. On $0<\tau<r^2$, both the exponential and its reciprocal are bounded by $e^{|c|r^2}$. Taking $\mathbf{b}=0$ and $c=H$, we see that
		$$\partial_\tau Z-\Delta_g Z+HZ\geq0$$
		weakly. 
		Apply the parabolic weak Harnack inequality
		\cite[Theorem 5.2]{SC} with exponent one and spatial
		radius $2t$, choosing 
		$(\delta,\eta,\varepsilon)
		=\left(\frac{1}{2},\frac{1}{4},\frac{1}{8}\right).$
		The corresponding smaller cylinders have spatial base
		$B_t$ and time intervals 
		$$I_-=(2t^2,3t^2),\quad
		I_+=\left(\frac{7t^2}{2},4t^2\right).$$
		Since $(K+H)(2t)^2\leq8C_0$, the constant depends only
		on $n$ and $C_0$. As $Z$ is independent of time and
		$|I_-|=t^2$, we obtain
		$$t^2\int_{B_t}z\,d\mu
		=\int_{I_-}\int_{B_t}Z\,d\mu\,d\tau\leq C(2t)^2\operatorname{vol}_g(B_{2t})
		\operatorname*{ess\,inf}_{B_t\times I_+}Z=C(2t)^2\operatorname{vol}_g(B_{2t})
		\operatorname*{ess\,inf}_{B_t}z.$$
		Dividing by $t^2\operatorname{vol}_g(B_t)$ and applying
		\eqref{e2.5}, one finds that
		\[
		\fint_{B_t}z\,d\mu
		\leq C\operatorname*{ess\,inf}_{B_t}z.
		\]
		For $0<p<1$, Jensen's inequality yields
		\[
		\left(\fint_{B_t}z^p\,d\mu\right)^{\frac{1}{p}}
		\leq\fint_{B_t}z\,d\mu.
		\]
		This proves \eqref{e2.7} with a constant independent
		of $p\in(0,1]$.
		
		\medskip\noindent
		\rm{(iii)}\enspace
		For $c=-c_0$, we see that $\partial_\tau Z-\Delta_g Z -\langle\mathbf{b},\nabla Z\rangle-c_0Z\leq0$ in the weak sense. The coefficients satisfy $$t^2\left(K+\|\mathbf{b}\|_{L^\infty(B_{2t})}^2+c_0\right) \leq2C_0+C_0^2.$$ For $0<s<1$, set $M(s)=\operatorname*{ess\,sup}_{B_{st}}z$ and $D=\max\{n,3\}+2.$ Fix $\frac{1}{2}\leq s<r\leq1$. Apply the parabolic mean-value inequality of Saloff-Coste \cite[Theorem 5.1]{SC} with exponent one, spatial radius $t$ and $\delta=\frac{1}{2}$, taking $3$ as the auxiliary dimension when $n\leq2$. The Ricci bound is available on $B_{2t}$. Since $Z$ is independent of time, we deduce that
		$$\operatorname*{ess\,sup}_{B_{\frac{t}{2}}}z
		{}\leq\frac{C}{t^2\operatorname{vol}_g(B_t)}
		\int_0^{t^2}\int_{B_t}Z\,d\mu\,d\tau
		= C\fint_{B_t}z\,d\mu.$$
		This proves \rm{(iii)}.
		Taking $s=\frac{1}{2}$ and $r=1$, we have
		$$\operatorname*{ess\,sup}_{B_{\frac{t}{2}}}z
		\leq C\fint_{B_t}z\,d\mu.$$
		This proves \rm{(iii)}.
		
		\medskip\noindent \rm{(iv)}\enspace The average of $z$ over $B_t(x)$ is finite by hypothesis. To retain the curvature hypothesis on $B_t(x)$ alone, fix $y\in\overline{B_{\frac{t}{2}}(x)}$ and set $\rho=\frac{t}{4}$. Since $B_{2\rho}(y)\subseteq B_t(x)$, part \rm{(iii)} with $\mathbf{b}=0$ and $c_0=0$ shows that $$\operatorname*{ess\,sup}_{B_{\frac{\rho}{2}}(y)}z \leq C \fint_{B_\rho(y)}z\,d\mu.$$ Let $m$ be the midpoint of a minimizing geodesic joining $x$ to $y$. Since $d_g(x,m)=d_g(m,y)\leq\rho,$ the triangle inequality implies that $B_\rho(x)\subseteq B_{2\rho}(m)$, $B_\rho(m)\subseteq B_{2\rho}(y).$ These inclusions and the volume comparison \eqref{e2.5} at $x$, $m$ and $y$  show that 
		$$\operatorname{vol}_g(B_t(x)) \leq C\operatorname{vol}_g(B_\rho(y)).$$
		All comparison balls lie in $B_t(x)$.
		It follows that
		$$\fint_{B_\rho(y)}z\,d\mu \leq C\fint_{B_t(x)}z\,d\mu.$$
		Consequently, 
		$$\operatorname*{ess\,sup}_{B_{\frac{\rho}{2}}(y)}z \leq C \fint_{B_t(x)}z\,d\mu,$$ 
		with a constant independent of $y$.
		Choose a finite subcover of $\overline{B_{\frac{t}{2}}(x)}$ by balls
		$B_{\frac{\rho}{2}}(y)$. The largest of the corresponding essential
		suprema satisfies the same bound, proving \rm{(iv)}.
	\end{proof}
	
	We use the weak second derivatives of $q$ and allow distance cutoffs that may fail to be smooth on the cut locus. The next lemma justifies the maximum principle under these regularity assumptions. 
	
	\begin{lemma}\label{lem2.4}
		Let $\Omega\subset M$ be open.
		\begin{itemize}
			\item[\rm(i)] 	Suppose that $z\in\mathcal{C}^0(\Omega)\cap W^{1,2}_{\mathrm{loc}}(\Omega)$ attains a local maximum at $x\in\Omega$ and satisfies $$ \Delta_g z+\langle\mathbf{b},\nabla z\rangle\geq G$$ weakly near $x$, where $\mathbf{b}$ is a locally bounded measurable vector field and $G$ is continuous. Then, $G(x)\leq0$. 
			\item[\rm(ii)] 	Let $\zeta$ be smooth and positive on $\Omega$ and put
			$F=\zeta q$, with $q$ and $X$ as in \eqref{q2.1}. Then,
			\begin{equation}\label{e2.9}
				\begin{aligned}
					\Delta_g F+2\langle X-\nabla\log\zeta,\nabla F\rangle=\zeta\bigl(\Delta_g q+2\langle X,\nabla q\rangle\bigr)+q\left(\Delta_g\zeta+2\langle X,\nabla\zeta\rangle
					-\frac{2|\nabla\zeta|^2}{\zeta}\right)
				\end{aligned}
			\end{equation}
			in the sense of distributions. The identity remains valid if we
			replace $q$ by $z\in W^{1,2}_{\mathrm{loc}}(\Omega)$,
			set $F=\zeta z$ and take $X=0$.
			
			If $\zeta$ is a nonincreasing radial cutoff as in \eqref{q2.4} and $z$ is continuous and nonnegative, a positive local maximum of $\zeta z$ at a cut point is preserved when $\zeta$ is replaced by its smooth lower support at that point. 
		\end{itemize}
	\end{lemma}
	
	\begin{proof}[Proof of Lemma \ref{lem2.4}] 
		(i) Suppose that $G(x)>0$. Write $L=\Delta_g+\langle\mathbf{b},\nabla\cdot\rangle$ and $r_x=d_g(x,\cdot).$
		By continuity of $G$ and local maximality of $z$ at $x$,
		there exist $\delta>0$ and a normal ball
		$B=B_\rho(x)\Subset\Omega$ such that 
		$Lz\geq\delta$ weakly in $B$ and 
		$z\leq z(x)$ on $\overline{B}.$
		In normal coordinates, the metric is uniformly equivalent to the Euclidean metric on all sufficiently small balls centered at $x$. The Euclidean Poincar\'e inequality thus implies that $$\|\xi\|_{L^2(B)} \leq C_x\rho\|\nabla\xi\|_{L^2(B)}$$ for $\xi\in W^{1,2}_0(B),$ where $C_x$ is independent of $\rho$. Since $\mathbf{b}$ is locally bounded, we may choose $\rho$ small enough that $C_x\rho\|\mathbf{b}\|_{L^\infty(B)} \leq\frac{1}{2}.$  The function $r_x^2$ is smooth on a neighborhood of
		$\overline{B}$. Choose $a>0$ sufficiently small that 
		$a\|L(r_x^2)\|_{L^\infty(B)}
		\leq\frac{\delta}{2}$
		and set
		$$v=z-z(x)+a\left(\frac{\rho^2}{2}-r_x^2\right).$$
		Then, we obtain 
		$$Lv=Lz-aL(r_x^2)
		\geq\frac{\delta}{2}$$
		weakly in $B$.	Moreover, 
		$v(x)=\frac{a\rho^2}{2}>0$ and
		$v\leq-\frac{a\rho^2}{2}$
		on $\partial B$.
		By continuity, $\xi=v_+$ has compact support in $B$.
		Furthermore, $\xi\in W^{1,2}_0(B)$ and 
		$\nabla\xi=\mathbf{1}_{\{v>0\}}\nabla v$
		almost everywhere in $B.$ 
		Approximation by nonnegative smooth test functions allows us
		to use $\xi$ as a test function in the weak inequality for $v$.
		With this choice,
		$$\int_B\langle\nabla v,\nabla\xi\rangle\,d\mu
		+\frac{\delta}{2}\int_B\xi\,d\mu
		\leq\int_B\xi\langle\mathbf{b},\nabla v\rangle\,d\mu.$$
		Using the identity for $\nabla\xi$ and applying the
		Cauchy-Schwarz and Poincar\'e inequalities, we find that 
		$$\int_B|\nabla\xi|^2\,d\mu
		+\frac{\delta}{2}\int_B\xi\,d\mu
		\leq\int_B\xi
		\langle\mathbf{b},\nabla\xi\rangle\,d\mu\leq\|\mathbf{b}\|_{L^\infty(B)}
		\|\xi\|_{L^2(B)}
		\|\nabla\xi\|_{L^2(B)}
		\leq\frac{1}{2}\int_B|\nabla\xi|^2\,d\mu.$$
		Consequently, 
		$$\frac{1}{2}\int_B|\nabla\xi|^2\,d\mu
		+\frac{\delta}{2}\int_B\xi\,d\mu\leq0.$$
		Since $\xi\geq0$, it follows that $\xi=0$ almost
		everywhere in $B$. By continuity, $\xi(x)=0$,
		contradicting $\xi(x)>0$. Hence, $G(x)\leq0$.
		
		\medskip\noindent
		\textup{(ii)}\enspace
		Let $\zeta$ be smooth and positive on $\Omega$ and set
		$F=\zeta z$ for $z\in W^{1,2}_{\mathrm{loc}}(\Omega)$. Then, we get
		$$\nabla F =\zeta\nabla z+z\nabla\zeta,\quad \Delta_g F =\zeta\Delta_g z+z\Delta_g\zeta +2\langle\nabla\zeta,\nabla z\rangle.$$ 
		On the other hand,
		$$2\langle\nabla\log\zeta,\nabla F\rangle =\frac{2}{\zeta} \langle\nabla\zeta,\zeta\nabla z+z\nabla\zeta\rangle=2\langle\nabla\zeta,\nabla z\rangle +\frac{2z|\nabla\zeta|^2}{\zeta}.$$
		Subtracting the two identities cancels the mixed terms
		and yields
		$$\Delta_g F-2\langle\nabla\log\zeta,\nabla F\rangle
		=\zeta\Delta_g z
		+z\left(\Delta_g\zeta
		-\frac{2|\nabla\zeta|^2}{\zeta}\right).$$
		Taking $z=q$ and using 
		$2\langle X,\nabla F\rangle
		=2\zeta\langle X,\nabla q\rangle
		+2q\langle X,\nabla\zeta\rangle,$
		we conclude that  
		$$\Delta_g F
		+2\langle X-\nabla\log\zeta,\nabla F\rangle=\zeta\bigl(\Delta_g q
		+2\langle X,\nabla q\rangle\bigr)+q\left(\Delta_g\zeta
		+2\langle X,\nabla\zeta\rangle
		-\frac{2|\nabla\zeta|^2}{\zeta}\right),$$
		which proves \eqref{e2.9}.
		
		Now let $\zeta$ be a radial cutoff as in \eqref{q2.4} and suppose that $\zeta z$ attains a positive local maximum at a cut point $y$, with $z$ continuous and nonnegative. Since $\zeta(y)>0$, we may choose a smooth lower support $\zeta_y$ as in Lemma \ref{lem2.1} \textup{(ii)}. For every $p$ sufficiently close to $y$, we have $\zeta_y(p)z(p) \leq\zeta_y(y)z(y).$  Thus, $\zeta_y z$ also attains a positive local maximum at $y$. Since $\zeta_y$ is positive near $y$, the product identity applies there with $\zeta_y$ in place of $\zeta$, and the estimates in \eqref{q2.4} hold at $y$. We may therefore apply \textup{(i)} whenever the resulting weak differential inequality satisfies its hypotheses. 
	\end{proof}
	\subsection{Estimates for the reaction quotient}\label{ss2.2}
	
	\quad\,\,We derive two local estimates for $h=\frac{f(u)}{u}$. The first gives a universal upper bound for $h_-$. The second shows how a positive value of $h$ at the center of a ball forces the infimum of $u$ on that ball to fall below its central value. Throughout this subsection, we assume that $\alpha>1$ and $f\in\mathcal{F}_\alpha$. By \eqref{q1.4}, we see that $$ \frac{d}{ds}\bigl(s^{-\alpha}f(s)\bigr) =s^{-\alpha-1}\bigl[sf'(s)-\alpha f(s)\bigr]\leq0. $$ For any $a>0$, the monotonicity of $s\mapsto s^{-\alpha}f(s)$ implies that 
	\begin{equation}\label{e2.10}
		\begin{cases}
			\displaystyle f(s)\geq f(a)\left(\frac{s}{a}\right)^\alpha,
			&0<s\leq a,\\[2mm]
			\displaystyle f(s)\leq f(a)\left(\frac{s}{a}\right)^\alpha,
			&s\geq a.
		\end{cases}
	\end{equation}
	Both inequalities hold regardless of the sign of $f(a)$.
	The next lemma bounds $\sup_{B_t(x)}z-z(x)$ from below when $\Delta_g z$ has a positive lower bound on $\{z\geq z(x)\}$. We state it with the normalization $z(x)=1$.

	\begin{lemma}
		\label{lem:growth}
		Let $x\in M$, $t>0$ and $K,C_0\geq0$, with $Kt^2\leq C_0$. Suppose that $\Ric_g\geq-Kg$ on $B_{2t}(x)$. Let $z\in\mathcal{C}^2(B_{2t}(x))$ satisfy $z(x)=1$ and $\Delta_g z\geq a$ on $B_{2t}(x)\cap\{z\geq1\}$ for some constant $a>0$. Then, 
		\begin{equation}\label{e2.11}
			\sup_{B_t(x)}(z-1)_+
			\geq c(n,C_0)at^2,
		\end{equation}
		where $c(n,C_0)>0$ depends only on $n$ and $C_0$.
	\end{lemma}
	
	\begin{proof}[Proof of Lemma \ref{lem:growth}]
		Set $r(y)=d_g(x,y)$. By \eqref{q2.3}, $\Delta_g(r^2) \leq C(n)(1+\sqrt{K}\,r)$ on $B_t(x)$ in the sense of distributions. Since $r\leq t$ on $\overline{B_t(x)}$ and $Kt^2\leq C_0$, it follows that $$\Delta_g(r^2) \leq C(n)(1+\sqrt{K}\,t) \leq C(n)(1+\sqrt{C_0}) =:C_1$$ weakly on $B_t(x)$.
		Set
		$\varepsilon=\frac{1}{2C_1}$ and
		$F=z-1-\varepsilon ar^2.$
		Since $r$ is locally Lipschitz and
		$z\in\mathcal{C}^2(B_{2t}(x))$,
		$$F\in\mathcal{C}^0(B_{2t}(x))
		\cap W^{1,2}_{\mathrm{loc}}(B_{2t}(x)).$$
		Thus, writing $G=\Delta_g z-\frac{a}{2},$ we obtain $\Delta_g F\geq G$ weakly on $B_t(x), G\in\mathcal{C}^0(B_t(x)).$ Since $M$ is complete, $\overline{B_t(x)}$ is compact by the Hopf-Rinow theorem. The continuous function $F$ therefore attains its maximum there at some point $y_*$. 
		Recalling that $z(x)=1$ and $r(x)=0$, we deduce that 
		$$F(y_*)\geq F(x)
		=z(x)-1-\varepsilon a[r(x)]^2=0.$$
		It follows that
		\begin{equation}\label{e2.12}
			z(y_*)\geq 1+\varepsilon a[r(y_*)]^2\ge 1.
		\end{equation}
		We now claim that $y_*\in\partial B_t(x)$. Suppose, to the contrary, that $y_*\in B_t(x)$. Then, $F$ attains a local maximum at $y_*$. Since $\Delta_g F\geq G$ weakly on $B_t(x)$ and $G$ is continuous, Lemma \ref{lem2.4} \textup{(i)}, applied with $\mathbf{b}=0$, implies that $G(y_*)\leq0.$ On the other hand, $$G(y_*) =\Delta_g z(y_*)-\frac{a}{2} \geq a-\frac{a}{2} =\frac{a}{2}>0,$$ a contradiction. Notice that the lower bound for $\Delta_g z$ is used only at the maximum point $y_*$, where \eqref{e2.12} guarantees that $z(y_*)\geq1$. Therefore, $y_*\in\partial B_t(x)$ and $r(y_*)=t$. By \eqref{e2.12},
		$$\bigl[z(y_*)-1\bigr]_+=z(y_*)-1\geq\varepsilon at^2.$$ 
		Finally, let $\sigma:[0,t]\longrightarrow M$ be a unit-speed minimizing geodesic joining $x$ to $y_*$. For $0\leq s<t$, the point $\sigma(s)$ lies in $B_t(x)$ because $d_g(x,\sigma(s))=s$. By continuity of $z$, $$\sup_{B_t(x)}(z-1)_+ \geq\lim_{s\longrightarrow t} \bigl[z(\sigma(s))-1\bigr]_+=\bigl[z(y_*)-1\bigr]_+\geq\varepsilon at^2.$$ This proves \eqref{e2.11} with $c(n,C_0)=\varepsilon =\frac{1}{2C_1}>0.$
	\end{proof}
	When $f(a)<0$, the monotonicity condition \eqref{e2.10} forces $-f$ to grow at least as fast as $s^\alpha$ for $s\geq a$. A Keller-Osserman barrier \cite{Keller,Osserman} then provides a universal bound for the negative part of the reaction quotient. For the Euclidean family of power barriers, see \cite[Remark 3, pp. 1645-1646]{Osserman}. Here we normalize at the center and use weak Laplacian comparison on a geodesic ball. 
	\begin{lemma}\label{lem2.6}
		Let $x_0\in M$, $R>0$ and $K\geq0$.
		Suppose that $\Ric_g\geq-Kg$
		on $B_{2R}(x_0)$.
		If $u$ is a positive $\mathcal{C}^2$ solution of
		\eqref{eq:1.4} on $B_{2R}(x_0)$ with
		$f\in\mathcal{F}_\alpha$ for some $\alpha>1$, then
		\begin{equation}\label{e2.13}
			\sup_{B_R(x_0)}h_-
			\leq C(n,\alpha)
			\left(K+\frac{1}{R^2}\right),
		\end{equation}
		where $C(n,\alpha)>0$ depends only on $n$ and $\alpha$.
	\end{lemma}
	
	\begin{proof}[Proof of Lemma \ref{lem2.6}]
		Fix $x\in B_R(x_0)$ and set $t=\frac{1}{4} \left(K+\frac{1}{R^2}\right)^{-\frac{1}{2}}.$ Note that $Kt^2\leq\frac{1}{16}$. Since $x\in B_R(x_0)$ and $t\leq\frac{R}{4}$, the triangle inequality gives $B_{2t}(x)\subset B_{\frac{3R}{2}}(x_0) \subset B_{2R}(x_0).$ 
		In particular, both the equation and the Ricci lower bound hold on $B_{2t}(x)$. If $f(u(x))\geq0$, then $h_-(x)=0$. We may therefore assume that 
		$f(u(x))<0$ and set
		$$a=u(x), \quad
		H=-\frac{f(a)}{a}=h_-(x)>0, \quad
		z=\frac{u}{a}.$$
		Clearly, $z(x)=1$. For every
		$y\in B_{2t}(x)$ such that $z(y)\geq1$,
		we have $u(y)\geq a$. Since
		$s\mapsto s^{-\alpha}f(s)$ is nonincreasing, 
		$$-f(u(y))\geq-f(a)
		\left(\frac{u(y)}{a}\right)^\alpha=aH [z(y)]^\alpha.$$
		Consequently, by \eqref{eq:1.4},
		\begin{equation}\label{e2.14}
			\Delta_g z =\frac{1}{a}\Delta_g u =-\frac{f(u)}{a} \geq Hz^\alpha
		\end{equation}
		on $B_{2t}(x)\cap\{z\geq1\}.$
		Write $r=d_g(x,\cdot), \rho=r^2, \theta=1-\frac{\rho}{t^2},$ and define  
		$$V=\theta^{-\lambda}=\left(1-\frac{r^2}{t^2}\right)^{-\lambda},\quad\lambda=\frac{2}{\alpha-1}.$$
		The exponent $\lambda$ is chosen so that 
		$\lambda\alpha=\lambda+2,$
		which allows us to control the second-order
		terms in $\Delta_g V$ by $V^\alpha$.
		Since $\alpha>1$, the exponent $\lambda$ is positive. Hence,
		$$V(x)=1, \quad V\geq1\,\,\text{on}\,\,B_t(x), \quad V\longrightarrow\infty\,\,\text{as }\,\,r\longrightarrow t.$$ 
		We now claim that
		\begin{equation}\label{e2.15}
			\Delta_g V
			\leq\frac{C_3(n,\alpha)}{t^2}V^\alpha
		\end{equation}
		weakly on $B_t(x).$	By \eqref{q2.3} and $Kt^2\leq\frac{1}{16}$,
		$$\Delta_g\rho
		\leq C(n)\left(1+\sqrt{K}\,r\right)
		\leq C(n)\left(1+\sqrt{K}\,t\right)
		\leq C_2(n)$$
		in the sense of distributions on $B_t(x)$. Moreover, since $|\nabla r|=1$ almost everywhere, $|\nabla\rho|^2=4r^2\leq4t^2$ almost everywhere on $B_t(x)$.  To account for the possible lack of smoothness of $r$ on the cut locus, we establish \eqref{e2.15} directly in the weak sense. Define
		$$\Phi(s)=\left(1-\frac{s}{t^2}\right)^{-\lambda}, \quad s<t^2,$$ 
		so that $V=\Phi(\rho)$. From this, we get
		\[
		\Phi'(\rho)=\frac{\lambda}{t^2}
		\theta^{-\lambda-1}>0,
		\quad
		\Phi''(\rho)=\frac{\lambda(\lambda+1)}{t^4}
		\theta^{-\lambda-2}>0.
		\]
		
		Let $\varphi\in\mathcal{C}_c^\infty(B_t(x))$
		be nonnegative. Since $\theta$ is bounded away
		from zero on $\operatorname{supp}\varphi$,
		the function $\Phi'(\rho)\varphi$ is nonnegative,
		Lipschitz and compactly supported in $B_t(x)$.
		We can approximate $\Phi'(\rho)\varphi$ in $W^{1,2}$ by
		nonnegative smooth functions supported in a fixed compact
		subset of $B_t(x)$. Testing $\Delta_g\rho\leq C_2(n)$
		against these functions and passing to the limit leads to
		$$-\int_{B_t(x)} \left\langle\nabla\rho, \nabla\bigl(\Phi'(\rho)\varphi\bigr)\right\rangle \,d\mu \leq C_2(n)\int_{B_t(x)} \Phi'(\rho)\varphi\,d\mu.$$ 
		Using the weak inequality above and the product rule
		$\nabla\bigl(\Phi'(\rho)\varphi\bigr)
		=\Phi''(\rho)\varphi\nabla\rho
		+\Phi'(\rho)\nabla\varphi$, we find that
		\begin{align}
			-\int_{B_t(x)}
			\langle\nabla V,\nabla\varphi\rangle\,d\mu&=
			-\int_{B_t(x)}
			\Phi'(\rho)
			\langle\nabla\rho,\nabla\varphi\rangle\,d\mu \nonumber\\
			&\quad=
			-\int_{B_t(x)}
			\left\langle\nabla\rho,
			\nabla\bigl(\Phi'(\rho)\varphi\bigr)
			\right\rangle\,d\mu
			+\int_{B_t(x)}
			\Phi''(\rho)|\nabla\rho|^2\varphi\,d\mu \nonumber\\
			&\quad\leq
			\int_{B_t(x)}
			\left[C_2(n)\Phi'(\rho)
			+\Phi''(\rho)|\nabla\rho|^2\right]
			\varphi\,d\mu.\nonumber
		\end{align}
		Since $|\nabla\rho|^2\leq4t^2$ almost everywhere, we have 
		\begin{align*}
			&C_2(n)\Phi'(\rho)
			+\Phi''(\rho)|\nabla\rho|^2\leq
			\frac{C_2(n)\lambda}{t^2}
			\theta^{-\lambda-1}
			+\frac{4\lambda(\lambda+1)}{t^2}
			\theta^{-\lambda-2}.
		\end{align*}
		Since $0<\theta\leq1$ and
		$\lambda\alpha=\lambda+2$, we obtain
		$\theta^{-\lambda-1}\leq\theta^{-\lambda-2}=\theta^{-\lambda\alpha}=V^\alpha.$ 
		It follows that $$C_2(n)\Phi'(\rho) +\Phi''(\rho)|\nabla\rho|^2 \leq\frac{C_3(n,\alpha)}{t^2}V^\alpha,$$ where $C_3(n,\alpha) =C_2(n)\lambda+4\lambda(\lambda+1).$ Therefore, $$-\int_{B_t(x)} \langle\nabla V,\nabla\varphi\rangle\,d\mu \leq\frac{C_3(n,\alpha)}{t^2} \int_{B_t(x)}V^\alpha\varphi\,d\mu,$$ which proves \eqref{e2.15}. 
		
		The same argument gives a weak chain rule that we will use again. Suppose that $\rho$ is locally Lipschitz and $\Delta_g\rho\leq A_0$ weakly for a constant $A_0$. If $\Psi$ is a nondecreasing $\mathcal{C}^2$ function on an open interval containing the range of $\rho$, then
		\begin{align}\label{l2.16}
			\Delta_g\Psi(\rho)\leq A_0\Psi'(\rho)+\Psi''(\rho)|\nabla\rho|^2
		\end{align}
		in the sense of distributions.	Indeed, $\Psi'(\rho)\varphi$ is an admissible nonnegative test function by the approximation above. No sign condition on $\Psi''$ is needed.
		
		We next compare $z$ with $V$. Set $F=z-V.$ Since $z(x)=V(x)=1$, $F(x)=0$. The closed ball $\overline{B_t(x)}$ lies in $B_{2t}(x)$. It is compact because $M$ is complete. Hence, $$A=\max_{\overline{B_t(x)}}z<\infty.$$ Since $V\longrightarrow\infty$ as $r\uparrow t$, there exists $t_0\in(0,t)$ such that $V>A\geq z$ whenever $t_0\leq r<t.$  Thus, $F<0$ on $B_t(x)\setminus B_{t_0}(x)$. As $F(x)=0$, the maximum of $F$ over $B_t(x)$ is attained at some point $y_*\in B_{t_0}(x)$. In particular,  
		$$F(y_*)=\max_{B_t(x)}F\geq F(x)=0,$$
		so $z(y_*)\geq V(y_*)\geq1.$ By \eqref{e2.15}, we see that 
		$$\Delta_g F =\Delta_g z-\Delta_g V \geq\Delta_g z -\frac{C_3(n,\alpha)}{t^2}V^\alpha$$ weakly on $B_t(x)$. Since $F$ is locally Lipschitz and $G=\Delta_g z -\frac{C_3(n,\alpha)}{t^2}V^\alpha$ is continuous on $B_t(x)$, Lemma \ref{lem2.4}\textup{(i)}, applied with $\mathbf{b}=0$, gives $G(y_*)\leq0.$ Hence, 
		$$
		0 \geq \Delta_g z(y_*)-\frac{C_3(n, \alpha)}{t^2} V(y_*)^\alpha \geq H z(y_*)^\alpha-\frac{C_3(n, \alpha)}{t^2} V(y_*)^\alpha \geq\left[H-\frac{C_3(n, \alpha)}{t^2}\right] V(y_*)^\alpha .
		$$
		Since $V(y_*)^\alpha>0$, we conclude that 
		$H\leq\frac{C_3(n,\alpha)}{t^2}.$ This shows that
		$$h_-(x)
		=H\leq\frac{C_3(n,\alpha)}{t^2}=16C_3(n,\alpha)
		\left(K+\frac{1}{R^2}\right).$$
		Taking the supremum over $x\in B_R(x_0)$
		proves \eqref{e2.13}.
	\end{proof}
	
	\begin{remark}
		The estimate \eqref{e2.13} holds for every
		$\alpha>1$, with no upper restriction on $\alpha$
		and no sign assumption on $f$.
		In particular, suppose that
		$\Ric_g\geq0$ on $M$ and that $u$
		is a positive entire solution of \eqref{eq:1.4}.
		For every $x\in M$ and $R>0$,
		\eqref{e2.13} with $K=0$ reads
		$$
		0\leq h_-(x)\leq\frac{C(n,\alpha)}{R^2}.
		$$
		Letting $R\longrightarrow\infty$ yields
		$h_-\equiv0$ on $M$. Since $u>0$, it follows that 
		$f(s)\geq0$
		for every $s\in u(M).$ 
	\end{remark}
	\begin{remark}
		The preceding proof also makes the dependence of the constant in
		\eqref{e2.13} on $\alpha$ explicit. Since $\lambda=\frac{2}{\alpha-1}$, we get
		$$C_3(n,\alpha) =C_2(n)\lambda+4\lambda(\lambda+1)=\frac{2C_2(n)}{\alpha-1} +\frac{8(\alpha+1)}{(\alpha-1)^2}\leq C(n)\frac{\alpha}{(\alpha-1)^2}.$$ 
		Consequently, \eqref{e2.13} can be sharpened to
		\begin{equation}\label{t3.3}
			\sup_{B_R(x_0)}h_-
			\leq C(n)\frac{\alpha}{(\alpha-1)^2}
			\left(K+\frac{1}{R^2}\right).
		\end{equation}
		In particular, the constant remains bounded as
		$\alpha$ approaches the Sobolev critical exponent
		in dimensions $n\geq3$.
	\end{remark}
	We now turn to the positive part of the reaction quotient.
	When $h(y)>0$, the structural condition on $f$ leads to a positive
	lower bound for $\Delta_g(u^{1-\alpha})$ on the set $\{u\leq u(y)\}$. For a related Euclidean estimate with $f$ positive, nondecreasing and continuous up to zero, see Aghajani and Cowan \cite[Theorem 1(ii), (4) and Remark 2]{AC19}. Under \eqref{q1.4} we require positivity of $f$ only at $u(y)$ and no extension of $f$ to zero.
	
	\begin{lemma}\label{lem2.9}
		Let $y\in M$, $t>0$ and $K,C_0\geq0$, with
		$Kt^2\leq C_0$. Suppose that
		$\Ric_g\geq-Kg$ on $B_{2t}(y)$.
		Let $u$ be a positive $\mathcal{C}^2$ solution of
		\eqref{eq:1.4} on $B_{2t}(y)$ with
		$f\in\mathcal{F}_\alpha$ for some $\alpha>1$.
		Set $b=\alpha-1$ and suppose that $H_0=h(y)>0$.
		Then, 
		\begin{equation}\label{e2.17}
			\sup_{B_t(y)}
			\left(\frac{u(y)}{u}\right)^b
			\geq1+c(n,C_0)bH_0t^2.
		\end{equation}
		Equivalently,
		\begin{equation}\label{e2.18}
			\inf_{B_t(y)}u \leq u(y) \left[1+c(n,C_0)(\alpha-1)h(y)t^2\right] ^{-\frac{1}{\alpha-1}}.
		\end{equation}
		The constant $c(n,C_0)>0$ depends only on $n$
		and $C_0$.
	\end{lemma}
	\begin{proof}[Proof of Lemma \ref{lem2.9}]
		Set $a=u(y)$ and $Z=\left(\frac{a}{u}\right)^b.$ Since $u$ is positive and of class $\mathcal{C}^2$, we have $Z\in\mathcal{C}^2(B_{2t}(y))$. Moreover, $Z(y)=1$ and $\{Z\geq1\}=\{u\leq a\}.$ Since $f\in\mathcal{F}_\alpha$, the function $s\mapsto s^{-\alpha}f(s)$ is nonincreasing.  Thus, wherever $u\leq a$,
		$$
		h=\frac{f(u)}{u} \geq \frac{f(a)}{a^\alpha} u^{\alpha-1}=\frac{f(a)}{a}\left(\frac{u}{a}\right)^{\alpha-1}=H_0\left(\frac{u}{a}\right)^b=\frac{H_0}{Z} .
		$$
		This shows that
		\begin{equation}\label{e2.19}
			Zh\geq H_0>0 \,\text{on}\,\,B_{2t}(y)\cap\{Z\geq1\}.
		\end{equation} 
		We next compute the Laplacian of $Z$. Since 
		$w=\log u, X=\nabla w,$ and $q=|X|^2,$ 
		we obtain $$Z=a^bu^{-b}=a^be^{-bw},\quad \nabla Z =-ba^be^{-bw}\nabla w =-bZX.$$ 
		This and  the identity $\Delta_g w=-q-h$  entail that
		$$
		\Delta_g Z=-b \operatorname{div}_g(Z X)=-b\left(\langle-b Z X, X\rangle+Z \Delta_g w\right)=b^2 Z q+b Z(q+h).
		$$
		Therefore,
		\begin{equation}\label{r2.21}
			\Delta_g Z=bZ\bigl[(b+1)q+h\bigr]
			\,\,\text{on}\,\,B_{2t}(y).
		\end{equation}
		Since $b>0$, $Z>0$ and $q\geq0$, \eqref{e2.19} and \eqref{r2.21} together   imply that 
		$$\Delta_g Z\geq bZh\geq bH_0$$
		on $B_{2t}(y)\cap\{Z\geq1\}$. 
		As $Z(y)=1$ and $bH_0>0$, all the hypotheses
		of Lemma \ref{lem:growth} are satisfied.
		Applying \eqref{e2.11} to $Z$
		with lower bound $bH_0$, we deduce that 
		$$\sup_{B_t(y)}(Z-1)_+
		\geq c(n,C_0)bH_0t^2.$$
		Since $Z(y)=1$, $\sup_{B_t(y)}Z\geq1$.
		Thus, \eqref{e2.17} follows from the identity
		$\sup_{B_t(y)}(Z-1)_+
		=\sup_{B_t(y)}Z-1.$
		
		To derive \eqref{e2.18}, set 
		$m_y(t)=\inf_{B_t(y)}u.$
		By completeness of $M$, the closed ball
		$\overline{B_t(y)}$ is compact and contained in
		$B_{2t}(y)$. Since $u$ is continuous and positive
		on $\overline{B_t(y)}$,
		$m_y(t)=\min_{\overline{B_t(y)}}u>0.$
		The function $s\mapsto s^{-b}$ is continuous
		and strictly decreasing on $(0,\infty)$.
		Consequently,
		\begin{align*}
			\sup_{B_t(y)}Z
			&=\left(\frac{u(y)}{m_y(t)}\right)^b.
		\end{align*}
		Substituting this identity into \eqref{e2.17}
		gives 
		$$m_y(t)
		\leq u(y)
		\left[1+c(n,C_0)bH_0t^2\right]^{-\frac{1}{b}}.$$
		Recalling that $b=\alpha-1$ and $H_0=h(y)$
		proves \eqref{e2.18}. 
		Finally, the constant $c(n,C_0)$ is precisely
		the one in Lemma \ref{lem:growth} and is therefore
		independent of $\alpha$, $f$, $u$ and $t$.
	\end{proof}
	
	The preceding argument bounds $\Delta_g Z$ from below
	by a positive constant on $\{Z\geq1\}$.
	Taking the positive part of $Z-1$ yields a nonnegative
	weakly subharmonic function on the whole ball. For $0<\rho\leq t$ we shall apply
	Lemma \ref{lem2.3}\,\textup{(iii)} on $B_{2\rho}(y)$ with $\mathbf{b}=0$ and $c_0=0$.
	
	\begin{corollary}
		\label{c2.10}
		Under the hypotheses of Lemma \ref{lem2.9},
		set 
		$Z=\left(\frac{u(y)}{u}\right)^{\alpha-1}$
		and
		$\widehat Z=(Z-1)_+.$ 
		Then,
		\begin{equation}\label{e2.17-truncation}
			\Delta_g\widehat Z
			\geq(\alpha-1)h(y)\mathbf{1}_{\{Z>1\}}
		\end{equation}
		in the sense of distributions on $B_{2t}(y)$.
		In particular, $\widehat Z$ is nonnegative
		and weakly subharmonic on $B_{2t}(y)$.
		Consequently, for $0<\rho\leq t$,
		$$\sup_{B_{\frac{\rho}{2}}(y)}\widehat Z
		\leq C(n,C_0)\fint_{B_\rho(y)}\widehat Z\,d\mu.$$
	\end{corollary}
	
	\begin{proof}[Proof of Corollary \ref{c2.10}]
		The function $s\mapsto s_+$ is Lipschitz but is not differentiable at zero. To apply the classical chain rule, we approximate it by smooth convex functions. Fix a smooth nondecreasing function $\eta:\mathbb{R}\longrightarrow[0,1]$ such that  
		$$\eta(s)=
		\begin{cases}
			0, & s\leq0,\\
			1, & s\geq1.
		\end{cases}$$
		For each $\varepsilon>0$, define $$\Phi_\varepsilon(s) =\int_0^s \eta\left(\frac{\tau}{\varepsilon}\right)\,d\tau, \quad Z_\varepsilon=\Phi_\varepsilon(Z-1).$$ Then, we get $$\Phi_\varepsilon'(s) =\eta\left(\frac{s}{\varepsilon}\right), \quad \Phi_\varepsilon''(s) =\frac{1}{\varepsilon} \eta'\left(\frac{s}{\varepsilon}\right).$$ Thus, $\Phi_\varepsilon$ is nondecreasing and convex. For $s\leq0$, we have $\Phi_\varepsilon(s)=0$. For $s>0$, one finds that $$0\leq s-\Phi_\varepsilon(s) =\int_0^{\min\{s,\varepsilon\}} \left[1-\eta\left(\frac{\tau}{\varepsilon}\right) \right]\,d\tau\leq\varepsilon.$$ 
		In particular, $0\leq\widehat Z-Z_\varepsilon\leq\varepsilon$ on $B_{2t}(y),$ so $Z_\varepsilon\longrightarrow\widehat Z$ uniformly as $\varepsilon\longrightarrow  0$. Moreover, $$\Phi_\varepsilon'(Z-1) =\eta\left(\frac{Z-1}{\varepsilon}\right) \longrightarrow\mathbf{1}_{\{Z>1\}}$$ pointwise on $B_{2t}(y)$. Since $Z\in\mathcal{C}^2(B_{2t}(y))$, we obtain $$\Delta_g Z_\varepsilon =\Phi_\varepsilon'(Z-1)\Delta_g Z +\Phi_\varepsilon''(Z-1)|\nabla Z|^2\geq\Phi_\varepsilon'(Z-1)\Delta_g Z,$$ where the last inequality follows from the convexity of $\Phi_\varepsilon$. By \eqref{e2.19} and \eqref{r2.21}, $\Delta_g Z\geq(\alpha-1)h(y)$ on $B_{2t}(y)\cap\{Z>1\}.$ 
		On the complementary set $\{Z\leq1\}$, $\Phi_\varepsilon'(Z-1)=0$. Combining the two cases, we deduce that $\Delta_g Z_\varepsilon \geq(\alpha-1)h(y)\Phi_\varepsilon'(Z-1)$ on $B_{2t}(y).$ Let $\varphi\in\mathcal{C}_c^\infty(B_{2t}(y))$ be nonnegative. Multiplying the preceding inequality by $\varphi$ and integrating by parts twice, we see that 
		$$\int_{B_{2t}(y)}
		Z_\varepsilon\Delta_g\varphi\,d\mu
		\geq(\alpha-1)h(y)
		\int_{B_{2t}(y)}
		\Phi_\varepsilon'(Z-1)\varphi\,d\mu.$$
		We now pass to the limit as $\varepsilon\longrightarrow  0$.
		The uniform convergence $Z_\varepsilon\longrightarrow\widehat Z$
		implies that
		$$\left|
		\int_{B_{2t}(y)}
		(Z_\varepsilon-\widehat Z)
		\Delta_g\varphi\,d\mu
		\right|\leq
		\varepsilon\int_{B_{2t}(y)}
		|\Delta_g\varphi|\,d\mu
		\longrightarrow0.$$
		On the right-hand side, $0\leq\Phi_\varepsilon'(Z-1)\varphi
		\leq\varphi$ and $\varphi\in L^1(B_{2t}(y))$, so dominated
		convergence applies. Passing to the limit on both sides,
		we infer that
		$$\int_{B_{2t}(y)}
		\widehat Z\Delta_g\varphi\,d\mu
		\geq(\alpha-1)h(y)
		\int_{B_{2t}(y)\cap\{Z>1\}}
		\varphi\,d\mu,$$
		which proves \eqref{e2.17-truncation}
		in the sense of distributions.
		
		Finally, since $Z$ is of class $\mathcal{C}^2$
		and the positive-part function is Lipschitz,
		$\widehat Z$ is locally Lipschitz. In particular,
		$\widehat Z\in W^{1,2}_{\mathrm{loc}}(B_{2t}(y)).$
		Hence, $\widehat Z$ is weakly subharmonic
		on $B_{2t}(y)$.
		For $0<\rho\leq t$, the minimum of $u$ on $\overline{B_\rho(y)}$ is positive, so $\widehat Z$ is bounded there. The last assertion follows from \eqref{e2.8} and the continuity of $\widehat Z$.
	\end{proof}

	Estimate \eqref{e2.13} controls $h_-$ independently of $u$.
	By \eqref{e2.18}, a bound on $\frac{u(y)}{\inf_{B_t(y)}u}$
	controls $h_+(y)$. For $n\geq3$, we shall combine these
	bounds with a weighted energy estimate in the subcritical
	range.
	
	\medskip
	\noindent\emph{From a gradient bound to a reaction bound.}
	Let $u>0$ solve \eqref{eq:1.4} on $B_{2r}(y)$ with
	$f\in\mathcal{F}_\alpha$. Suppose that $\Ric_g\geq-Kg$
	on $B_{2r}(y)$ and $Kr^2\leq1$. Write
	$$
	D=r\sup_{B_r(y)}|\nabla\log u|,\quad
	b=\alpha-1,\quad z=\frac{u}{u(y)}.
	$$
	Integrating along minimizing geodesics from $y$, we find that
	$e^{-D}\leq z\leq e^D$ on $B_r(y).$
	If $h(y)>0$, we use \eqref{e2.17} together with $z\geq e^{-D}$.
	If $h(y)\leq0$, then $h_+(y)=0$. In either case,
	$$
	c(n)br^2h_+(y)\leq e^{bD}-1.
	$$
	For the negative part, it suffices to consider the case
	$h(y)<0$. By \eqref{e2.10}, we see that
	$$\Delta_g z\geq h_-(y)z^\alpha\geq h_-(y)$$
	on $\{z\geq1\}.$ 
	Since $z(y)=1$, it follows from Lemma \ref{lem:growth}
	and the upper bound for $z$ that
	$$
	c(n)r^2h_-(y)\leq e^D-1.
	$$
	
	For related implications between gradient estimates, Harnack inequalities and bounds for the reaction quotient under additional hypotheses, see \cite[Lemmas 6.2, 6.4 and 6.5]{LuRCD}.
	
	Suppose now that $u$ solves \eqref{eq:1.4} on
	$B_{2R}(x_0)$ under the global Ricci lower bound
	in \cite[Theorem 1.3]{Lu2025}. For $y\in B_R(x_0)$,
	choose
	$
	r=\frac{1}{2}\left(K+\frac{1}{R^2}\right)^{-\frac{1}{2}}.
	$
	Then, $B_{2r}(y)\subset B_{2R}(x_0)$ and $Kr^2\leq1$.
	For $1<\alpha<p_0(n)$, Lu's gradient estimate ensures
	that $D\leq C(n,\alpha)$. Combining the preceding
	bounds for $h_+$ and $h_-$, we conclude that
	$$
	\sup_{B_R(x_0)}\frac{|f(u)|}{u}
	\leq C(n,\alpha)\left(K+\frac{1}{R^2}\right).
	$$
	
	\medskip
	\noindent\emph{Decay of the excess above equilibrium.}
	Let $u$ solve $-\Delta_g u=u^p-u^q$ under the assumptions
	of Remark \ref{re1.3}. Here $q$ denotes the larger exponent
	in $u^p-u^q$. Since the final estimate in that remark concerns
	large values of $k=q-p$, we may assume $k\geq1$. Set $z=(u-1)_+$.
	On $\{u>1\}$, Bernoulli's inequality implies that
	$$
	h_-=u^{p-1}(u^k-1)\geq k(u-1),\quad
	\Delta_g u=uh_-\geq k(u-1).
	$$
	Thus, $kz\leq h_-$ throughout $B_{2R}(x_0)$.
	By the same convex approximation as above,
	$\Delta_g z\geq kz$ weakly on $B_{2R}(x_0).$
	For each $y\in B_{\frac{3R}{2}}(x_0)$, the inclusion
	$B_{\frac{R}{2}}(y)\subset B_{2R}(x_0)$ allows us to
	apply Lemma \ref{lem2.6} with $\alpha=p$,
	inner radius $\frac{R}{4}$ and outer radius $\frac{R}{2}$.
	Consequently,
	$$
	z\leq\frac{C_0}{k}\,\,\text{on }B_{\frac{3R}{2}}(x_0),
	\quad C_0=C(n,p)\left(K+\frac{1}{R^2}\right).
	$$
	To sharpen this bound, fix $x\in B_R(x_0)$ and let
	$$
	t=\frac{R}{2},\quad r=d_g(x,\cdot),\quad
	\lambda=\frac{\sqrt{k}}{4}.
	$$
	Consider the barrier
	$$
	V=\frac{2C_0}{k}
	\exp\left(\frac{\lambda}{t}(r^2-t^2)\right)
	\,\,\text{on}\,\,B_t(x).
	$$
	By \eqref{q2.3} and \eqref{l2.16} applied to the increasing exponential function of $r^2$, for all sufficiently large $k$,
	$$
	\Delta_g V
	\leq\left[4\lambda^2+
	C(n)\left(\frac{1}{t}+\sqrt{K}\right)\lambda\right]V
	\leq kV.
	$$
	Since $z\leq\frac{C_0}{k}$ on $B_t(x)$ and
	$V=\frac{2C_0}{k}$ on $\partial B_t(x)$,
	the function $(z-V)_+$ is compactly supported in $B_t(x)$.
	Testing the weak inequality
	$$
	\Delta_g(z-V)\geq k(z-V)
	$$
	with $\eta=(z-V)_+$ gives
	\[
	-\int_{B_t(x)}|\nabla\eta|^2\,d\mu
	\geq k\int_{B_t(x)}\eta^2\,d\mu.
	\]
	Since $k>0$ and $\eta$ is continuous, $\eta\equiv0$. Thus $z\leq V$ on $B_t(x)$.
	In particular,
	$$
	z(x)\leq V(x)=\frac{2C_0}{k}e^{-\lambda t}.
	$$
	Taking the supremum over $x\in B_R(x_0)$, we deduce that
	$$
	\sup_{B_R(x_0)}(u-1)_+
	\leq\frac{2C_0}{q-p}
	\exp\left(-\frac{R\sqrt{q-p}}{8}\right).
	$$
	
	\subsection{Conformal divergence structure}\label{ss2.3}
	\quad\,\,We derive the two divergence identities used in the subcritical energy estimate \eqref{r3.1}. Throughout this subsection, $n\geq3$ and $u$ is a positive $\mathcal{C}^2$ solution of \eqref{eq:1.4} on an open set $\Omega\subset M$, with $f\in\mathcal{C}^1((0,\infty))$. We retain the notation \eqref{q2.1} and set 
	$$
	p_c=p_S(n)=\frac{n+2}{n-2},\quad
	\beta=\frac{2}{n-2},\quad
	\gamma=2-\beta=\frac{2(n-3)}{n-2}.
	$$
	In particular,
	$
	p_c=1+2\beta, \beta+1=\frac{n\beta}{2},$ and
	$\beta+\gamma=2.$  
	We now define
	\begin{equation}\label{lem2.22}
		\begin{gathered}
			v=u^{-\beta},\quad U=u^\gamma=v^{3-n},\quad
			P=\Delta_g v,\\
			T=\nabla^2v-\frac{P}{n}g,\quad B=\frac{T}{v},\\
			D_f(s)=p_c\frac{f(s)}{s}-f'(s),\quad
			\mathcal{J}=v^{1-n}T\nabla v.
		\end{gathered}
	\end{equation}
	With $v=u^{-\frac{2}{n-2}}$, the vector field $\mathcal{J}$ in \eqref{lem2.22} is the field $V$ of Gidas and Spruck \cite[Section 5, (5.13a)]{GS2}.
	Observe that both $T$ and $B$ are trace-free symmetric two-tensors.
	We let such tensors act on vectors by raising one index
	with $g$.  Thus, $\langle T\nabla v,Y\rangle=T(\nabla v,Y)$
	for every vector field $Y$. 
	If $f\in\mathcal{F}_\alpha$, then \eqref{q1.4} gives
	$$
	D_f(u)=p_ch-f'(u)\geq(p_c-\alpha)h.
	$$
	\begin{lemma}\label{lem2.11}
		With the notation above, we have
		\begin{align}
			P&=\frac{n}{2v}|\nabla v|^2+\beta vh,\label{eq:trace-v}\\
			\nabla P&=\frac{n}{v}T\nabla v+D_f(u)\nabla v.
			\label{e2.34}
		\end{align}
		The vector field $\mathcal{J}=-\beta UBX$ satisfies
		\begin{equation}\label{r2.25}
			\begin{aligned}
				\operatorname{div}_g\mathcal{J}
				=v^{1-n}\biggl[|T|^2+\Ric_g(\nabla v,\nabla v)+\frac{n-1}{n}D_f(u)|\nabla v|^2\biggr].
			\end{aligned}
		\end{equation}
		The second divergence identity is
		\begin{equation}\label{r2.26}
			\operatorname{div}_g(UqX)
			=U\left[q^2-\frac{n+2}{n}hq-\frac{2}{\beta}B(X,X)\right].
		\end{equation}
	\end{lemma}
	In the notation of \cite[Lemma 3.6, (3.9)]{HSWsub}, identity \eqref{r2.25} corresponds to $p=2$ and $\alpha=p_c$. We prove \eqref{r2.25} directly to specify the normalization and show that the local regularity assumed here suffices.
	\begin{proof}[Proof of Lemma \ref{lem2.11}] 
		Since $v=e^{-\beta w}$, we get
		\begin{equation}\label{e2.23}
			\nabla v=-\beta vX,\quad |\nabla v|^2=\beta^2v^2q.
		\end{equation}
		This implies that
		\begin{equation}\label{lem2.8}
			\begin{aligned}
				\nabla^2v
				&=-\beta\bigl(dv\otimes dw+v\nabla^2w\bigr)=-\beta v\nabla^2w+\beta^2v\,dw\otimes dw.
			\end{aligned}
		\end{equation}
		Taking the trace and using \eqref{q2.2}, we obtain $$P=-\beta v\Delta_g w+\beta^2vq=\beta vh+\beta(\beta+1)vq=\beta vh+\frac{n}{2v}|\nabla v|^2,$$ where we used $\beta+1=\frac{n\beta}{2}$ and \eqref{e2.23}. This proves \eqref{eq:trace-v}. The right-hand side of \eqref{eq:trace-v} is of class $\mathcal{C}^1$, so $P\in\mathcal{C}^1(\Omega)$. From \eqref{q2.2} and \eqref{e2.23}, we see that
		\begin{equation}\label{e2.29}
			\beta v\nabla h
			=\beta v[f'(u)-h]X
			=[h-f'(u)]\nabla v.
		\end{equation}
		Differentiating \eqref{eq:trace-v} and using
		$\nabla|\nabla v|^2=2\nabla^2v\,\nabla v$, we deduce that
		\begin{align}
			\nabla P &=\frac{n}{v}\nabla^2v\,\nabla v -\frac{n}{2v^2}|\nabla v|^2\nabla v +\beta h\nabla v+\beta v\nabla h\nonumber\\
			&=\frac{n}{v} T\nabla v +\left[\frac{P}{v}-\frac{n}{2v^2}|\nabla v|^2 +(\beta+1)h-f'(u)\right]\nabla v.\nonumber
		\end{align}
		Here we used $\nabla^2v=T+\frac{P}{n}g$ and \eqref{e2.29}. From \eqref{eq:trace-v}, one finds that 
		$$
		\frac{P}{v}-\frac{n}{2v^2}|\nabla v|^2=\beta h.
		$$
		Consequently,
		$$
		\nabla P=\frac{n}{v} T\nabla v+\left[(2\beta+1)h-f'(u)\right]\nabla v
		=\frac{n}{v} T\nabla v+D_f(u)\nabla v,
		$$
		which proves \eqref{e2.34}. 
		
		By the regularity established in Subsection \ref{ss2.1},
		$u\in W^{3,p}_{\mathrm{loc}}(\Omega)$ for every $1<p<\infty$.
		Since $u$ is positive and of class $\mathcal{C}^2$, the same
		holds for $v=u^{-\beta}$. In particular,
		$$T,B,\mathcal{J}\in W^{1,p}_{\mathrm{loc}}(\Omega)\quad (1<p<\infty).
		$$
		In a local orthonormal frame, metric compatibility and
		Ricci commutation give
		\begin{align*}
			\nabla^iT_{ij}
			&=\nabla^i\nabla_i\nabla_jv-\frac{1}{n}\nabla_jP=\nabla_j\Delta_g v
			+(\Ric_g)_{jk}\nabla^k v-\frac{1}{n}\nabla_jP.
		\end{align*}
		Thus, as an identity of one-forms,
		\begin{equation}\label{e2.30}
			\operatorname{div}_g T
			=\frac{n-1}{n}\,dP+\Ric_g(\nabla v,\cdot).
		\end{equation}
		Since $\operatorname{tr}_g T=0$, we have
		$$
		\langle T,\nabla^2v\rangle
		=\left\langle T,T+\frac{P}{n} g\right\rangle
		=|T|^2.
		$$
		This and \eqref{e2.30} lead to
		$$\operatorname{div}_g(T\nabla v)
		=(\operatorname{div}_g T)(\nabla v)+\langle T,\nabla^2v\rangle=|T|^2+\Ric_g(\nabla v,\nabla v)
		+\frac{n-1}{n}\langle\nabla P,\nabla v\rangle.$$
		Differentiating the weight $v^{1-n}$, we get
		\begin{align}\label{e3.21}
			\operatorname{div}_g\mathcal{J}
			&=v^{1-n}\operatorname{div}_g(T\nabla v)
			+(1-n)v^{-n}T(\nabla v,\nabla v)\nonumber\\
			&=v^{1-n}\bigl[|T|^2+\Ric_g(\nabla v,\nabla v)\bigr]+\frac{n-1}{n}v^{1-n}\langle\nabla P,\nabla v\rangle
			+(1-n)v^{-n}T(\nabla v,\nabla v).
		\end{align}
		Furthermore, in light of \eqref{e2.34},
		$$
		\frac{n-1}{n}v^{1-n}\langle\nabla P,\nabla v\rangle
		=(n-1)v^{-n}T(\nabla v,\nabla v)
		+\frac{n-1}{n}v^{1-n}D_f(u)|\nabla v|^2.
		$$
		Substitution of this identity into \eqref{e3.21} proves \eqref{r2.25}. Finally, from $T=vB$ and
		$\nabla v=-\beta vX$, we deduce that
		$$
		\mathcal{J}=v^{1-n}(vB)(-\beta vX)
		=-\beta v^{3-n}BX=-\beta UBX.
		$$
		We now turn to \eqref{r2.26}. Dividing \eqref{lem2.8} by $v$ and using
		$\frac{P}{v}=\beta[(\beta+1) q+h]$, we find that
		\begin{equation}\label{e2.32}
			B=-\beta\nabla^2w+\beta^2dw\otimes dw
			-\frac{\beta}{n}\bigl[(\beta+1)q+h\bigr]g.
		\end{equation}
		Since $q=|\nabla w|^2$ and $X=\nabla w$,
		$\nabla q=2\nabla^2w\,X$ and $dw(X)=q$.
		By \eqref{e2.32},
		$$
		BX=-\frac{\beta}{2}\nabla q+\beta^2qX
		-\frac{\beta}{n}\bigl[(\beta+1)q+h\bigr]X.
		$$
		Solving for $\nabla q$ and using $\frac{\beta+1}{n}=\frac{\beta}{2}$ yields
		\begin{equation}\label{e2.33}
			\nabla q
			=-\frac{2}{\beta} BX+\beta qX-\frac{2}{n} hX.
		\end{equation}
		Taking the inner product of \eqref{e2.33} with $X$ leads to
		\begin{equation}\label{e2.35}
			\langle\nabla q,X\rangle
			=-\frac{2}{\beta} B(X,X)+\beta q^2-\frac{2}{n} hq.
		\end{equation}
		Since $U=e^{\gamma w}$, $\nabla U=\gamma UX$.
		Also, $\operatorname{div}_g X=\Delta_g w=-q-h$.
		By the product rule and \eqref{e2.35},
		\begin{align*}
			\operatorname{div}_g(UqX)
			&=q\langle\nabla U,X\rangle+U\langle\nabla q,X\rangle
			+Uq\operatorname{div}_g X\\
			&=\gamma Uq^2+U\left[-\frac{2}{\beta} B(X,X)
			+\beta q^2-\frac{2}{n} hq\right]-Uq(q+h)\\
			&=U\left[(\gamma+\beta-1)q^2
			-\frac{n+2}{n}hq-\frac{2}{\beta} B(X,X)\right].
		\end{align*}
		Since $\gamma+\beta=2$, this proves \eqref{r2.26}.
	\end{proof}
	
	\begin{remark}\label{rem:HSW-parameters}
		To avoid confusion with the exponent in \eqref{q1.4},
		we write $\sigma$ for the parameter $\alpha$ in
		\cite[Lemma 3.6, (3.9)]{HSWsub}. For $p=2$, the coefficient of $|\nabla u|^4$
		contains the factor $1-\frac{(n-2)\sigma}{n+2}$. Choosing
		$\sigma=p_c$ eliminates this term and gives
		$$
		a_{\mathrm{HSW}}=\frac{2(n-1)}{n-2}=\beta(n-1),\quad
		b_{\mathrm{HSW}}=-\frac{n}{n-2}=-(\beta+1).
		$$
		Let $\mathbf{X}=u^{b_{\mathrm{HSW}}}\nabla u$ and let
		$\mathcal{A}$ denote the trace-free part of
		$\nabla\mathbf{X}$. Then,
		$$
		u^{a_{\mathrm{HSW}}}=v^{1-n},\quad
		\mathbf{X}=-\frac{1}{\beta}\nabla v,\quad
		\mathcal{A}=-\frac{1}{\beta}T.
		$$
		Consequently,
		$$
		u^{a_{\mathrm{HSW}}}\mathcal{A}(\mathbf{X})
		=\frac{1}{\beta^2}\mathcal{J},\quad
		\operatorname{tr}(\mathcal{A}^2)=\frac{1}{\beta^2}|T|^2.
		$$
		For the reaction term, we use
		$$
		p_cf(u)-uf'(u)=uD_f(u),\quad
		u^{-\beta}|\nabla u|^2
		=\frac{1}{\beta^2}v^{1-n}|\nabla v|^2=Uq.
		$$
		After these substitutions, multiplying the identity of He, Sun and Wang by $\beta^2$ recovers \eqref{r2.25}. Since $v^{1-n}|T|^2=U|B|^2$, both divergence identities now carry the same weight $U=u^{2-\beta}$, independent of $\alpha$. The quartic gradient term reappears in \eqref{r2.26} as $Uq^2=u^{-2-\beta}|\nabla u|^4$.
		
		More generally, in \cite[(3.8)]{HSWsub} take
		$$
		p=2,\quad a=a_{\mathrm{HSW}}-2t,\quad b=b_{\mathrm{HSW}}+t.
		$$
		Then, $a+2b+2=\gamma$, and the vector field under the divergence becomes
		$
		\frac{1}{\beta^2}\mathcal{J}+tUqX,
		$
		where $X=\nabla\log u$ is as in \eqref{q2.1}. The choice $t=0$ gives \eqref{r2.25} after multiplication by $\beta^2$. Subtracting the identity at $t=0$ from the one at $t=1$ gives \eqref{r2.26}. 
		For related identities involving trace-free tensors, see Guo and Zhang \cite[Proposition 2.1]{GZ25} and Dou, Shi, Wu and Zhu \cite[Proposition 3.2]{DSWZ25}.
		{ For related identities with a smooth variable coefficient in the critical equation, see Catino and Monticelli \cite[Corollary 2.4]{CM} and Wei \cite[Proposition 2.3, (2.8)]{Wei26}. For positive entire solutions in Euclidean space, Jleli and Samet \cite[Lemma 2.2, (2.9)-(2.10)]{JS26} use a related vector field involving a weighted primitive of $f$.}
	\end{remark}
	
	For $1<\alpha<p_c$ and $f\in\mathcal{F}_\alpha$,
	the structural condition \eqref{q1.4} shows that
	$$D_f(u)q =\bigl[\alpha h-f'(u)\bigr]q+(p_c-\alpha)hq\geq(p_c-\alpha)h_+q-(p_c-\alpha)h_-q.$$ 
	Lemma \ref{lem2.6} controls $h_-$ locally.
	In Section \ref{S3}, we use the terms $U|B|^2$ and
	$Uh_+q$ in the lower bound derived from \eqref{r2.25} for
	$\operatorname{div}_g\mathcal{J}$ to control the mixed terms
	in \eqref{r2.26} and obtain a local integral estimate for
	$Uq^2=U|\nabla\log u|^4$.
	
	\section{Optimal subcritical gradient estimates}\label{S3}
	
	\quad\,\, In this section, we prove Theorem \ref{tr1.1} for positive $\mathcal{C}^2$ solutions
	of \eqref{eq:1.4} on geodesic balls in a smooth complete Riemannian
	manifold $(M^n,g)$ without boundary. Throughout this section,
	$1<\alpha<p_S(n)$ and $f\in\mathcal{F}_\alpha$. We retain the
	notation of Section \ref{s2}. In particular,
	$$
	w=\log u,\quad X=\nabla w,\quad q=|X|^2,\quad
	h=\frac{f(u)}{u},\quad h_\pm=(\pm h)_+.
	$$
	Lemma \ref{lem2.6} already controls $h_-$ locally.
	A direct pointwise estimate for $q$ involves $h_+$.
	Lemma \ref{lem2.9} bounds $h_+$ in terms of the local oscillation
	of $\log u$. Estimating this oscillation by integration would
	require a bound on $q$ itself. To avoid this circular argument
	in dimensions $n\geq3$, we first derive an integral bound for
	$h_+$ that is independent of the oscillation.
	\subsection{Coercive energy and reverse H\"older estimates}\label{ss3.1}
	\quad\,\,We begin with a weighted energy estimate for the logarithmic gradient and the reaction quotient, valid throughout the subcritical range $1<\alpha<p_c$.
	\begin{proposition}\label{p3.1}
		Let $n\geq3$, $1<\alpha<p_c$ and $f\in\mathcal{F}_\alpha$.
		Let $u$ be a positive $\mathcal{C}^2$ solution of
		\eqref{eq:1.4} on an open set $\Omega\subset M$. Suppose
		that, for some $K,H\geq0$, 
		$$\Ric_g\geq-Kg,\quad h_-\leq H
		\,\,\text{on}\,\,\Omega.$$
		Then, every compactly supported Lipschitz function
		$0\leq\varphi\leq1$ on $\Omega$ satisfies
		\begin{equation}\label{r3.1}
			\begin{aligned}
				&\int_\Omega\varphi^4U
				\bigl(q^2+|B|^2+h_+q+h^2\bigr)\,d\mu\leq C(n,\alpha)\int_\Omega U
				\bigl[|\nabla\varphi|^4+(K+H)^2\varphi^4\bigr]\,d\mu.
			\end{aligned}
		\end{equation}
	\end{proposition}
	
	\begin{proof}[Proof of Proposition \ref{p3.1}]
		All integrals in this proof are over $\Omega$. We write $C=C(n,\alpha)$ and $C_\varepsilon=C(n,\alpha,\varepsilon)$, allowing these constants to change from line to line. On a compact neighborhood of $\operatorname{supp}\varphi$, $u$ is bounded above and bounded away from zero. The vector fields in \eqref{r2.25} and \eqref{r2.26} are therefore bounded there, and their distributional divergences are locally integrable. We may test both identities with $\varphi^4$ by approximating it uniformly and in $W^{1,2}$ by smooth functions supported in that neighborhood. 	Set 
		$\delta=p_c-\alpha>0,
		c_\delta=\frac{(n-1)\beta^2\delta}{n}.$
		By \eqref{q1.4}, we see that
		\[
		D_f(u)=p_ch-f'(u)
		\geq\delta h=\delta(h_+-h_-)
		\geq\delta(h_+-H).
		\]
		Substituting $T=vB$ and $\nabla v=-\beta vX$ into
		\eqref{r2.25} and using $v^{3-n}=U$, we obtain
		\begin{equation}\label{r3.2}
			\begin{aligned}
				\operatorname{div}_g\mathcal{J}
				=U\left[|B|^2+\beta^2\Ric_g(X,X)
				+\frac{n-1}{n}\beta^2D_f(u)q\right]\geq U\bigl[|B|^2+c_\delta h_+q
				-(\beta^2K+c_\delta H)q\bigr].
			\end{aligned}
		\end{equation}
		Introduce the nonnegative quantities
		$$\begin{aligned}
			I&=\int\varphi^4Uq^2\,d\mu,
			&E_B&=\int\varphi^4U|B|^2\,d\mu,\\
			E_h&=\int\varphi^4Uh_+q\,d\mu,
			&E_2&=\int\varphi^4Uh^2\,d\mu,\\
			D_0&=\int U|\nabla\varphi|^4\,d\mu,
			&D_1&=(K+H)^2\int\varphi^4U\,d\mu.
		\end{aligned}$$
		Our first aim is to bound $E_B+E_h$ by
		$\varepsilon I+C_\varepsilon(D_0+D_1)$ for every $\varepsilon>0$.
		We will then estimate $I$ in terms of $E_B+E_h$ and $D_0$,
		choose $\varepsilon$ small enough to absorb the resulting multiple of $I$,
		and use these bounds to control $E_2$.
		Since $\mathcal{J}=-\beta UBX$, integration by parts shows that
		$$\int\varphi^4\operatorname{div}_g\mathcal{J}\,d\mu
		=-4\int\varphi^3
		\langle\mathcal{J},\nabla\varphi\rangle\,d\mu=4\beta\int\varphi^3U
		\langle BX,\nabla\varphi\rangle\,d\mu.$$
		Combining \eqref{r3.2} with this identity and using
		$|BX|\leq |B|\sqrt q$ in the cutoff term, we conclude that
		\begin{equation}\label{r3.3}
			E_B+c_\delta E_h
			\leq C(K+H)\int\varphi^4Uq\,d\mu+4\beta\int\varphi^3U|B|\sqrt q\,
			|\nabla\varphi|\,d\mu.
		\end{equation}
		Here $C$ can be chosen independently of $\alpha$. Indeed, since
		$0<\delta<p_c-1=\frac{4}{n-2}$, we have
		$$\beta^2K+c_\delta H\leq\max\{\beta^2,c_\delta\}(K+H)
		\leq\beta^2\max\left\{1,\frac{4(n-1)}{n(n-2)}\right\}(K+H).$$
		For any $\varepsilon>0$, Young's inequality implies that 
		$$C(K+H)\int\varphi^4Uq\,d\mu
		\leq\varepsilon I+C_\varepsilon D_1.$$
		For the cutoff term, we first apply Young's inequality to
		$\varphi^2|B|$ and $4\beta\varphi\sqrt q\,|\nabla\varphi|$
		with respect to $U\,d\mu$. Applying Young's inequality once more to
		$\varphi^2q$ and $|\nabla\varphi|^2$, we find that
		$$4\beta\int\varphi^3U|B|\sqrt q\,|\nabla\varphi|\,d\mu\leq\frac{1}{2}E_B
		+8\beta^2\int\varphi^2Uq|\nabla\varphi|^2\,d\mu\leq\frac{1}{2}E_B+\varepsilon I+C_\varepsilon D_0,$$
		and as a result,
		$$\frac{1}{2}E_B+c_\delta E_h
		\leq2\varepsilon I+C_\varepsilon(D_0+D_1).$$
		Since $\min\{\frac{1}{2},c_\delta\}>0$, we can divide by
		this minimum and rescale $\varepsilon$ to obtain
		\begin{equation}\label{r3.4}
			E_B+E_h\leq\varepsilon I+C_\varepsilon(D_0+D_1)
			\quad(\varepsilon>0).
		\end{equation}
		This is the only absorption step that requires $c_\delta>0$,
		or equivalently, $\alpha<p_c$.
		
		To estimate $I$, we test \eqref{r2.26} with $\varphi^4$. Integrating the divergence by parts and isolating $I$, we get 
		\begin{equation}\label{r3.5}
			I=-4\int\varphi^3Uq
			\langle X,\nabla\varphi\rangle\,d\mu+\frac{n+2}{n}\int\varphi^4Uhq\,d\mu
			+\frac{2}{\beta}\int\varphi^4UB(X,X)\,d\mu.
		\end{equation}
		For the first term, it follows from $|X|=\sqrt{q}$ and Young's inequality with conjugate exponents $\frac{4}{3}$ and $4$ that $$4\left|\int\varphi^3Uq \langle X,\nabla\varphi\rangle\,d\mu\right|\leq4\int U(\varphi\sqrt q)^3|\nabla\varphi|\,d\mu \leq\frac{1}{4}I+C(n)D_0.$$ Since $h=h_+-h_-$ and $q\geq0$, we have $$\int\varphi^4Uhq\,d\mu =E_h-\int\varphi^4Uh_-q\,d\mu\leq E_h.$$ Finally, $|B(X,X)|\leq |B|q$ yields $$\frac{2}{\beta} \left|\int\varphi^4UB(X,X)\,d\mu\right| \leq\frac{2}{\beta}\int\varphi^4U|B|q\,d\mu \leq\frac{1}{4}I+C(n)E_B.$$ 
		From \eqref{r3.5}, we see that $I\leq C_*(E_B+E_h+D_0),$ where $C_*>0$ depends only on $n$. Applying \eqref{r3.4} with $\varepsilon=\frac{1}{2C_*}$ to the preceding bound leads to $I\leq\frac{1}{2}I+C(D_0+D_1).$ Hence, $I\leq C(D_0+D_1)$, and a second application of \eqref{r3.4} shows that 
		\begin{equation}\label{t3.6}
			I+E_B+E_h\leq C(D_0+D_1).
		\end{equation}
		It remains to control $E_2$. Recall from \eqref{q2.2} and \eqref{lem2.22} that $$-\Delta_g w=q+h,\quad \nabla h=[f'(u)-h]X,\quad \nabla U=\gamma UX.$$ We may test the weak equation for $w$ with $\varphi^4Uh$, even though this function may change sign. Equivalently, one can test the equation for $u$ with $\varphi^4 f(u)\,u^{-\beta}$. Compare the integration by parts in \cite[(5.8)]{HSWsub} with $p=2$, cutoff exponent $4$ and the weight exponent replaced by $\beta=\frac{2}{n-2}$. This implies that $$\int\varphi^4Uh(q+h)\,d\mu =\int\langle X,\nabla(\varphi^4Uh)\rangle\,d\mu.$$ Observe that $$\nabla(\varphi^4Uh) =4\varphi^3Uh\nabla\varphi +\varphi^4h\nabla U+\varphi^4U\nabla h\\ =4\varphi^3Uh\nabla\varphi +\varphi^4U\bigl[f'(u)+(\gamma-1)h\bigr]X.$$ Substituting this expression for $\nabla(\varphi^4Uh)$ into the integral identity above and subtracting
		$\int\varphi^4Uhq\,d\mu$ from both sides, we obtain \begin{equation}\label{t3.7} 
			E_2=\int\varphi^4U \bigl[f'(u)+(\gamma-2)h\bigr]q\,d\mu+4\int\varphi^3Uh \langle X,\nabla\varphi\rangle\,d\mu. \end{equation}
		Since $\gamma-2=-\beta$ and $f'(u)\leq\alpha h$, 
		$$f'(u)+(\gamma-2)h
		\leq(\alpha-\beta)h
		\leq|\alpha-\beta|(h_++H).$$
		The last bound accounts for both signs of $\alpha-\beta$.
		In particular, when $n=3$ we have $\beta=2$ and may have
		$\alpha<\beta$. As $H^2\leq(K+H)^2$,
		$$H\int\varphi^4Uq\,d\mu
		\leq\frac{1}{2}\int\varphi^4U(q^2+H^2)\,d\mu
		\leq\frac{1}{2}(I+D_1).$$
		Thus, the first term in \eqref{t3.7}
		is bounded above by $C(E_h+I+D_1)$. For the second term,
		two applications of Young's inequality give
		\begin{align*}
			4\left|\int\varphi^3Uh
			\langle X,\nabla\varphi\rangle\,d\mu\right|\leq4\int\varphi^3U|h|\sqrt q\,|\nabla\varphi|\,d\mu\leq\frac{1}{2}E_2
			+8\int\varphi^2Uq|\nabla\varphi|^2\,d\mu\leq\frac{1}{2}E_2+4(I+D_0).
		\end{align*}
		These two bounds for the terms on the right-hand side of \eqref{t3.7}   imply that
		$$E_2\leq\frac{1}{2}E_2+C(E_h+I+D_0+D_1).$$
		Absorbing $\frac{1}{2}E_2$ into the left-hand side and using \eqref{t3.6}, we arrive at \eqref{r3.1}.
	\end{proof}
	
	\begin{remark}
		He, Sun and Wang \cite[Section 2 and Lemma 5.3]{HSWsub} assume that $f$ extends continuously to zero. This property need not hold in $\mathcal{F}_\alpha$. For instance, $f(s)=s^{-1}$ belongs to $\mathcal{F}_\alpha$ for every $\alpha>1$. Since $u$ is bounded away from zero on the support of $\varphi$, the proof of \eqref{r3.1} requires no extension of $f$ to zero. For related weighted estimates in Euclidean space with $f\geq0$ and additional structural assumptions, see Serrin and Zou \cite[Lemmas 3.1 and 3.3]{SZ02}. Here we keep the weight $U=u^{2-\beta}$ fixed, recover $Uq^2$ through \eqref{r2.26} and estimate the contributions of $h_-$ and the local Ricci lower bound separately.
	\end{remark}
	
	In dimension three, $\gamma=0$ and $U=1$, so
	\eqref{r3.1} already controls the unweighted integral of
	$h^2$. For $n\geq4$, we use the term $Uq^2$ to derive a Caccioppoli
	inequality for $u^{\frac{\gamma}{2}}$. We combine this inequality
	with the normalized Sobolev and weak Harnack inequalities to
	compare the average of $u^\gamma$ with its infimum on
	the same ball.
	
	\begin{proposition}\label{p3.3}
		Let $n\geq4$, $1<\alpha<p_c$ and $f\in\mathcal{F}_\alpha$.
		Let $o\in M$, $r>0$ and let $u$ be a positive $\mathcal{C}^2$
		solution of \eqref{eq:1.4} on $B_{2r}(o)$. Suppose that 
		$$\Ric_g\geq-Kg,\quad h_-\leq H
		\,\,\text{on}\,\,B_{2r}(o),\quad (K+H)r^2\leq C_0,$$
		where $K,H,C_0\geq0$. Then,
		\begin{equation}\label{t3.9}
			\left(\fint_{B_r(o)}u^\gamma\,d\mu\right)^{\frac{1}{\gamma}}
			\leq C(n,\alpha,C_0)\inf_{B_r(o)}u.
		\end{equation}
		In particular, for every $p>0$,
		\begin{equation}\label{t3.8}
			\left(\fint_{B_r(o)}u^\gamma\,d\mu\right)^{\frac{1}{\gamma}}
			\leq C(n,\alpha,C_0)
			\left(\fint_{B_r(o)}u^p\,d\mu\right)^{\frac{1}{p}}.
		\end{equation}
		The same constant works for all $p>0$.
	\end{proposition}
	
	\begin{proof}[Proof of Proposition \ref{p3.3}]
		\textbf{Step 1.} 
		We first prove an auxiliary estimate under the additional
		assumptions that $\Ric_g\geq-Kg$ on $B_{4r}(o)$ and $u^{\frac{\gamma}{2}}\in L^1(B_{2r}(o),d\mu)$.
		This larger ball is needed only for \eqref{e2.6}.
		The equation and the bound for $h_-$ are used on $B_{2r}(o)$.
		We then apply this estimate on smaller balls so that only
		the stated hypotheses on $B_{2r}(o)$ are needed.
		Write $B_s=B_s(o)$ and $\chi=\frac{n}{n-2}$.
		Throughout the proof, $C$ depends only on $n$, $\alpha$
		and $C_0$ unless otherwise indicated. 
		Fix $r\leq s<t<2r$ and let $s'=\frac{s+t}{2}$.
		Choose a Lipschitz cutoff $0\leq\varphi\leq1$ compactly
		supported in $B_t$, equal to one on $B_{s'}$ and satisfying
		$|\nabla\varphi|\leq\frac{C}{t-s}$. From Proposition \ref{p3.1}, we see that
		$$\int_{B_{s'}}Uq^2\,d\mu
		\leq C\int_{B_t}U
		\bigl[|\nabla\varphi|^4+(K+H)^2\varphi^4\bigr]\,d\mu.$$
		Since $0<t-s<r$ and $(K+H)r^2\leq C_0$, 
		$$(K+H)^2\leq\frac{C_0^2}{r^4}
		\leq\frac{C_0^2}{(t-s)^4}.$$
		It follows that
		\begin{equation}\label{eq3.10}
			\int_{B_{s'}}Uq^2\,d\mu
			\leq\frac{C}{(t-s)^4}\int_{B_t}U\,d\mu.
		\end{equation}
		By the Cauchy-Schwarz inequality,
		$$\int_{B_{s'}}Uq\,d\mu
		\leq\left(\int_{B_{s'}}Uq^2\,d\mu\right)^{\frac{1}{2}}
		\left(\int_{B_{s'}}U\,d\mu\right)^{\frac{1}{2}}\leq\frac{C}{(t-s)^2}\int_{B_t}U\,d\mu.$$
		Now set $z=u^{\frac{\gamma}{2}}$. Then, $z^2=U, 
		\nabla z=\frac{\gamma}{2}zX,$ and
		$|\nabla z|^2=\frac{\gamma^2}{4}Uq.$
		This establishes the Caccioppoli inequality
		\begin{equation}\label{t3.11}
			\int_{B_{s'}}|\nabla z|^2\,d\mu
			\leq\frac{C}{(t-s)^2}\int_{B_t}z^2\,d\mu.
		\end{equation}
		
		Let $V=\operatorname{vol}_g(B_{2r})$. Choose a second Lipschitz cutoff $0\leq\eta\leq1$ compactly supported in $B_{s'}$, equal to one on $B_s$ and satisfying $|\nabla\eta|\leq\frac{C}{t-s}$. Applying \eqref{e2.6} at scale $r$ to $\eta z\in W^{1,2}_0(B_{2r})$ gives 
		$$\left(\frac{1}{V}\int_{B_{2r}}|\eta z|^{2\chi}\,d\mu
		\right)^{\frac{1}{\chi}}
		\leq\frac{Cr^2}{V}\int_{B_{2r}}
		\left[|\nabla(\eta z)|^2+\frac{\eta^2z^2}{r^2}\right]\,d\mu.$$
		The product rule and \eqref{t3.11} yield 
		$$\int_{B_{2r}}|\nabla(\eta z)|^2\,d\mu
		\leq2\int_{B_{s'}}|\nabla z|^2\,d\mu
		+2\int_{B_{s'}}z^2|\nabla\eta|^2\,d\mu\leq\frac{C}{(t-s)^2}\int_{B_t}z^2\,d\mu.$$
		Since $0\leq\eta\leq1$, $\operatorname{supp}\eta\subset B_t$
		and $t-s<r$, the term $r^{-2}\int_{B_{2r}}\eta^2z^2\,d\mu$
		is also bounded by $(t-s)^{-2}\int_{B_t}z^2\,d\mu$.
		Using $\eta=1$ on $B_s$ and $z^2=u^\gamma$, we obtain
		\begin{equation}\label{t3.12}
			\left(\frac{1}{V}\int_{B_s}u^{\gamma\chi}\,d\mu
			\right)^{\frac{1}{\chi}}
			\leq C\left(\frac{r}{t-s}\right)^2
			\frac{1}{V}\int_{B_t}u^\gamma\,d\mu.
		\end{equation}
		For $m>0$ and $0<\rho\leq2r$ such that $u^m\in L^1(B_\rho,d\mu)$, put 
		$$L_m(\rho)=
		\left(\frac{1}{V}\int_{B_\rho}u^m\,d\mu\right)^{\frac{1}{m}}.$$
		We use the same normalization factor $V$ for all radii. Raising both sides of \eqref{t3.12} to the power
		$\frac{1}{\gamma}$, we find that
		\begin{equation}\label{t3.13}
			L_{\gamma\chi}(s)
			\leq C\left(\frac{r}{t-s}\right)^{\frac{2}{\gamma}}
			L_\gamma(t).
		\end{equation}
		
		\medskip\noindent\textbf{Step 2.}
		For the auxiliary estimate, we interpolate between the exponent
		$\gamma\chi$ in \eqref{t3.13} and the fixed exponent
		$p_*=\frac{\gamma}{2}=\frac{n-3}{n-2}\in(0,1).$
		This choice allows us to apply \eqref{e2.7} below.
		Put $N=L_{p_*}(2r)$, which is finite by the additional integrability assumption. The number
		$\theta=\frac{2}{n+2}$ satisfies
		$$\frac{1}{\gamma}=\frac{\theta}{p_*}+\frac{1-\theta}{\gamma\chi},\quad2\theta+\frac{1-\theta}{\chi}=1.$$ 
		Although $p_*<1$, the exponents $\frac{1}{2\theta}$
		and $\frac{\chi}{1-\theta}$ are both greater than one
		and conjugate. H\"older's inequality with respect to
		$\frac{1}{V}\,d\mu$ shows that
		$$\frac{1}{V}\int_{B_s}u^\gamma\,d\mu
		=\frac{1}{V}\int_{B_s}
		(u^{p_*})^{2\theta}
		(u^{\gamma\chi})^{\frac{1-\theta}{\chi}}\,d\mu\leq\left(\frac{1}{V}\int_{B_s}u^{p_*}\,d\mu
		\right)^{2\theta}
		\left(\frac{1}{V}\int_{B_s}u^{\gamma\chi}\,d\mu
		\right)^{\frac{1-\theta}{\chi}}.$$
		Raising both sides to the power $\frac{1}{\gamma}$ and applying \eqref{t3.13}, we deduce that 
		$$L_\gamma(s)
		\leq N^\theta L_{\gamma\chi}(s)^{1-\theta}\leq C\left(\frac{r}{t-s}\right)^{\frac{2(1-\theta)}{\gamma}}
		N^\theta L_\gamma(t)^{1-\theta}.$$
		Young's inequality with exponents $\frac{1}{1-\theta}$
		and $\frac{1}{\theta}$ yields, for every $\varepsilon>0$,
		\begin{equation}\label{t3.14}
			L_\gamma(s)\leq\varepsilon L_\gamma(t)
			+C_\varepsilon\left(\frac{r}{t-s}\right)^\nu N,
			\quad
			\nu=\frac{2(1-\theta)}{\gamma\theta}=\frac{n}{\gamma}.
		\end{equation}
		To iterate, let $r_j=\frac{3r}{2}-\frac{r}{2^{j+1}},\, j=0,1,\ldots.$ Then, $r_0=r$, $r_j\longrightarrow\frac{3r}{2}$ and $r_{j+1}-r_j=\frac{r}{2^{j+2}}$. Taking $s=r_j$ and $t=r_{j+1}$ in \eqref{t3.14}, we obtain $$L_\gamma(r_j)\leq\varepsilon L_\gamma(r_{j+1}) +C_\varepsilon 2^{(j+2)\nu}N.$$ 
		After $k$ iterations,
		$$L_\gamma(r)\leq\varepsilon^kL_\gamma(r_k) +C_\varepsilon 2^{2\nu}N \sum_{j=0}^{k-1}(\varepsilon 2^\nu)^j.$$
		Choose $\varepsilon=2^{-\nu-1}$, so the sum is bounded by
		$2$. The closure of $B_{\frac{3r}{2}}$ is a compact subset
		of $B_{2r}$, and hence
		$L_\gamma(r_k)\leq L_\gamma\left(\frac{3r}{2}\right)<\infty$ uniformly
		in $k$. Letting $k\longrightarrow\infty$ gives $L_\gamma(r)\leq CN$.
		By \eqref{e2.5}, $\frac{V}{\operatorname{vol}_g(B_r)}$
		is bounded in terms of $n$ and $C_0$.  Therefore, 
		\begin{equation*}\tag{3.14a}\label{eq:aux-reverse-holder}
			\left(\fint_{B_r}u^\gamma\,d\mu\right)^{\frac{1}{\gamma}}
			\leq C\left(\fint_{B_{2r}}u^{p_*}\,d\mu
			\right)^{\frac{1}{p_*}}.
		\end{equation*}
		This proves the auxiliary estimate under the curvature
		bound on $B_{4r}$ and the assumption $u^{p_*}\in L^1(B_{2r},d\mu)$. 
		
		\medskip\noindent\textbf{Step 3.}
		We now assume only the stated bounds on $B_{2r}(o)$.
		Set $\rho=\frac{r}{8}$. For every $y\in B_r(o)$, we see that
		$B_{4\rho}(y)\subset B_{8\rho}(y)
		=B_r(y)\subset B_{2r}(o).$
		Since $\overline{B_{2\rho}(y)}$ is a compact subset of $B_{2r}(o)$, we have $u^{p_*}\in L^1(B_{2\rho}(y),d\mu)$.
		We may therefore apply \eqref{eq:aux-reverse-holder} with center $y$
		and radius $\rho$. Moreover, since $h\geq-H$,
		it follows that $\Delta_g u=-hu\leq Hu$ on $B_{8\rho}(y)$.
		Since $0<p_*<1$ and $(K+H)(2\rho)^2\leq C_0$,
		the hypotheses of \eqref{e2.7} are satisfied at scale $2\rho$.
		This step is independent of the Harnack inequality in Corollary \ref{co1.5}.
		Applying the weak Harnack inequality \eqref{e2.7} at scale
		$2\rho$ and using the continuity of $u$, we conclude that
		\begin{equation}\label{t3.15}
			\left(\fint_{B_\rho(y)}u^\gamma\,d\mu \right)^{\frac{1}{\gamma}} \leq C\left(\fint_{B_{2\rho}(y)}u^{p_*}\,d\mu \right)^{\frac{1}{p_*}}\leq C m_y,\quad m_y=\inf_{B_{2\rho}(y)}u. 
		\end{equation}
		All constants are uniform in $y$ since $(K+H)r^2\leq C_0$. 
		
		\medskip\noindent\textbf{Step 4.}
		We first compare the infima at nearby centers and then extend
		the comparison along a minimizing geodesic. Suppose that
		$y,y'\in B_r(o)$ and $d_g(y,y')\leq\frac{\rho}{2}$.
		From the inclusion $B_\rho(y)\subset B_{2\rho}(y')$
		and \eqref{t3.15}, we deduce that 
		$$m_{y'}\leq\inf_{B_\rho(y)}u
		\leq\left(\fint_{B_\rho(y)}u^\gamma\,d\mu
		\right)^{\frac{1}{\gamma}}
		\leq C m_y.$$
		By symmetry, $m_y\leq C m_{y'}$.
		A minimizing geodesic from $o$ to $y\in B_r(o)$ lies
		in $B_r(o)$ and can be divided into at most $16$ segments
		of length at most $\frac{\rho}{2}$. Iteration along these
		segments leads to
		\begin{equation}\label{t3.16}
			C^{-1}m_o\leq m_y\leq C m_o,
		\end{equation}
		where 		$m_o=\inf_{B_{\frac{r}{4}}(o)}u.$ The same chain also allows us to compare volumes uniformly. For any two consecutive centers $y$ and $y'$, $B_{\frac{\rho}{2}}(y)\subset B_\rho(y')$. From \eqref{e2.5}, one finds that $\operatorname{vol}_g(B_{\frac{\rho}{2}}(y')) \geq c\operatorname{vol}_g(B_\rho(y')) \geq c\operatorname{vol}_g(B_{\frac{\rho}{2}}(y)).$ We iterate this estimate along the chain and compare the concentric balls of radii $\frac{\rho}{2}$ and $2r$ centered at $o$. The resulting bound is 
		\begin{equation}\label{t3.17}
			\operatorname{vol}_g(B_{\frac{\rho}{2}}(y))
			\geq c(n,C_0)\operatorname{vol}_g(B_{2r}(o))
		\end{equation}
		for every $y\in B_r(o).$	Choose a maximal $\rho$-separated family $\{y_i\}_{i=1}^L$ in $B_r(o)$. Since the balls $B_{\frac{\rho}{2}}(y_i)$ are pairwise disjoint and contained in $B_{2r}(o)$, it follows from \eqref{t3.17} that $L\leq C(n,C_0)$. By maximality, the balls $B_\rho(y_i)$ cover $B_r(o)$. Combining \eqref{t3.15} with the upper bound in \eqref{t3.16}, we get
		$$\int_{B_r(o)}u^\gamma\,d\mu
		\leq\sum_{i=1}^L\int_{B_\rho(y_i)}u^\gamma\,d\mu
		\leq C m_o^\gamma
		\sum_{i=1}^L\operatorname{vol}_g(B_\rho(y_i))\leq C m_o^\gamma\operatorname{vol}_g(B_{2r}(o)).$$
		Dividing by $\operatorname{vol}_g(B_r(o))$ and applying
		\eqref{e2.5} once more, we arrive at 
		\begin{equation}\label{eq3.18}
			\fint_{B_r(o)}u^\gamma\,d\mu
			\leq C(n,\alpha,C_0)
			\left(\inf_{B_{\frac{r}{4}}(o)}u\right)^\gamma.
		\end{equation}
		The lower bound in \eqref{t3.16} now implies that $u(y)\geq m_y\geq C^{-1}m_o$ for every $y\in B_r(o)$. Thus, $$m_o\leq C\inf_{B_r(o)}u.$$ We substitute this bound into \eqref{eq3.18} and raise both sides to the power $\frac{1}{\gamma}$ to obtain \eqref{t3.9}. Since $\overline{B_r(o)}\subset B_{2r}(o)$ is compact, for every $p>0$ we have
		$$\inf_{B_r(o)}u\leq\left(\fint_{B_r(o)}u^p\,d\mu\right)^{\frac{1}{p}}<\infty.$$
		This proves \eqref{t3.8} with the same constant as in \eqref{t3.9}.
	\end{proof}
	
	\begin{remark}
		Under the assumptions of Proposition \ref{p3.3}, replacing $B_r(o)$
		on the right of \eqref{t3.8} by $B_{2r}(o)$ gives a bound whose constant
		may depend on $p$ through the volume ratio raised to the power $\frac{1}{p}$.
		For $p>0$ with $u^p\in L^1(B_{2r}(o),d\mu)$, volume comparison gives
		$$\left(\inf_{B_r(o)}u\right)^p
		\leq\fint_{B_r(o)}u^p\,d\mu
		\leq C(n,C_0)\fint_{B_{2r}(o)}u^p\,d\mu.$$
		Taking the power $\frac{1}{p}$ and using
		\eqref{t3.9} gives
		$$
		\left(\fint_{B_r(o)}u^\gamma\,d\mu\right)^{\frac{1}{\gamma}}
		\leq C(n,\alpha,p,C_0)
		\left(\fint_{B_{2r}(o)}u^p\,d\mu\right)^{\frac{1}{p}}.
		$$
	\end{remark}
	
	The following corollary converts the weighted $L^2$ estimate
	for $h$ into a scale-invariant $L^p$ estimate for $h_+$
	with $p>\frac{n}{2}$. For earlier integral estimates of the reaction quotient under additional hypotheses, see \cite[(5.11)]{HSWsub} and \cite[Lemma 3.3, (3.8), and the proof of Theorem 4.2(a)]{SZ02}.
	\begin{corollary}\label{c3.4}
		Let $n\geq3$, $1<\alpha<p_c$ and $f\in\mathcal{F}_\alpha$.
		Fix $o\in M$ and $r>0$. Suppose that $u$ is a positive
		$\mathcal{C}^2$ solution of \eqref{eq:1.4} on $B_{2r}(o)$
		and that
		$$
		\Ric_g\geq-Kg,\quad h_-\leq H
		\quad\text{on }B_{2r}(o),\quad
		(K+H)r^2\leq C_0,
		$$
		for some $K,H,C_0\geq0$. Then,
		\begin{equation}\label{o3.7}
			\fint_{B_{\frac{r}{2}}(o)}(r^2h_+)^p\,d\mu
			\leq C(n,\alpha,C_0),\quad
			p=2+\frac{\gamma}{\alpha-1}>\frac{n}{2}.
		\end{equation}
	\end{corollary}
	\begin{proof}[Proof of Corollary \ref{c3.4}]
		Write $B_s=B_s(o)$ and set $m=\inf_{B_r}u$.
		Since $u$ is positive and continuous on the compact
		set $\overline{B_r}\subset B_{2r}$, we see that $m>0$.
		Throughout the proof, $C$ denotes a positive constant
		that may vary from line to line but depends only on
		$n$, $\alpha$ and $C_0$.
		Choose a Lipschitz cutoff function $0\leq\varphi\leq1$
		compactly supported in $B_r$, with $\varphi\equiv1$
		on $B_{\frac{r}{2}}$ and
		$|\nabla\varphi|\leq\frac{C}{r}$.
		By \eqref{r3.1} and the assumption $(K+H)r^2\leq C_0$,
		$$\int_{B_{\frac{r}{2}}}u^\gamma h^2\,d\mu\leq C\int_{B_r}u^\gamma \bigl[|\nabla\varphi|^4 +(K+H)^2\varphi^4\bigr]d\mu\leq\frac{C}{r^4}\int_{B_r}u^\gamma\,d\mu.$$ 
		Since $Kr^2\leq C_0$, it follows from volume
		comparison \eqref{e2.5} that
		$
		\frac{\operatorname{vol}_g(B_r)}{\operatorname{vol}_g(B_{\frac{r}{2}})}
		\leq C(n,C_0).
		$
		Consequently,
		\begin{equation}\label{eq3.20}
			\fint_{B_{\frac{r}{2}}}u^\gamma(r^2h)^2\,d\mu
			\leq C\fint_{B_r}u^\gamma\,d\mu
			\leq Cm^\gamma.
		\end{equation}
		The last inequality follows from \eqref{t3.9}
		for $n\geq4$ and is immediate for $n=3$,
		since $\gamma=0$.
		In dimension three, $p=2>\frac{3}{2}$ and
		\eqref{o3.7} follows directly
		from \eqref{eq3.20} and
		$h_+^2\leq h^2$.
		
		Suppose now that $n\geq4$ and set $b=\alpha-1>0$.
		The key observation is that the weight $u^\gamma$
		in \eqref{eq3.20} controls an
		additional power of $r^2h_+$.
		To see this, fix $y\in B_{\frac{r}{2}}$ such that
		$h(y)>0$. Since
		$
		B_r(y)\subset B_{\frac{3r}{2}}(o)\subset B_{2r}(o),
		$
		we may apply Lemma \ref{lem2.9} at $y$ with
		$t=\frac{r}{2}$. Moreover, the inclusion
		$B_{\frac{r}{2}}(y)\subset B_r(o)$ ensures that
		$
		\inf_{B_{\frac{r}{2}}(y)}u\geq m.
		$
		Therefore,
		$$
		1+\frac{c(n,C_0)}{4}br^2h(y)
		\leq\left(\frac{u(y)}{\inf_{B_{\frac{r}{2}}(y)}u}\right)^b
		\leq\left(\frac{u(y)}{m}\right)^b.
		$$
		In particular,
		$$
		r^2h(y)\leq
		\frac{4}{c(n,C_0)b}
		\left(\frac{u(y)}{m}\right)^b.
		$$
		Raising both sides to the power $\frac{\gamma}{b}$,
		we arrive at
		$
		[r^2h(y)]^{\frac{\gamma}{b}}
		\leq C m^{-\gamma}[u(y)]^\gamma.
		$
		Multiplying both sides by $[r^2h(y)]^2$ and recalling that
		$p=2+\frac{\gamma}{b}$, we infer that
		$(r^2h_+)^p
		\leq Cm^{-\gamma}u^\gamma(r^2h)^2$
		at every point of $B_{\frac{r}{2}}$ where $h>0$.
		At points where $h\leq0$, the left-hand side vanishes,
		so the inequality holds throughout $B_{\frac{r}{2}}$.
		Averaging over $B_{\frac{r}{2}}$ and applying
		\eqref{eq3.20}, we conclude that 
		$$\fint_{B_{\frac{r}{2}}}(r^2h_+)^p\,d\mu
		\leq Cm^{-\gamma}
		\fint_{B_{\frac{r}{2}}}u^\gamma(r^2h)^2\,d\mu\leq C.$$
		Finally, since $\gamma>0$ and $\alpha<p_c$,
		$$p=2+\frac{\gamma}{\alpha-1}
		>2+\frac{\gamma}{p_c-1}
		=\frac{n+1}{2}>\frac{n}{2}.$$
		This completes the proof.
	\end{proof}
	
	\subsection{Reaction control and the interior iteration}\label{s3.2}
	
	\quad\,\,In this subsection, we complete the proof of Theorem \ref{tr1.1} by an interior
	iteration for $q=|\nabla\log u|^2$. In dimensions $n\geq3$,
	Corollary \ref{c3.4} gives a local moment
	bound for $h_+$ with $p>\frac{n}{2}$. We use this bound to
	estimate $h_+$ pointwise in terms of a sublinear power of the
	supremum of $q$ on a larger ball. In dimensions one and two,
	a logarithmic cutoff supplies the small coefficient needed
	for the same iteration.
	
	Let $u$ be a positive $\mathcal{C}^2$ solution of \eqref{eq:1.4}
	on an open set $\Omega\subset M$, with $f\in\mathcal{F}_\alpha$
	and $1<\alpha<p_S(n)$. Suppose that $\Ric_g\geq-Kg$
	on $\Omega$ for some $K\geq0$. Write $b=\alpha-1>0$.
	By the regularity established in Subsection \ref{ss2.1}, the Bochner formula for $w=\log u$ holds almost everywhere and in the sense of distributions. By \eqref{q2.2},
	$$
	\frac{1}{2}\Delta_g q
	=|\nabla^2w|^2-\langle X,\nabla q\rangle
	+\bigl[h-f'(u)\bigr]q+\Ric_g(X,X).
	$$
	Using $|\nabla^2w|^2\geq\frac{(q+h)^2}{n}$ and $h-f'(u)\geq-bh$, we obtain
	\begin{equation}\label{eq:3.21}
		\frac{1}{2}\Delta_g q+\langle X,\nabla q\rangle
		\geq\frac{(q+h)^2}{n}-bhq-Kq.
	\end{equation}
	Inequality \eqref{eq:3.21} holds in every dimension.
	The only consequence of \eqref{q1.4} used here is the upper bound
	$f'(u)\leq\alpha h$.
	
	The next lemma converts a quadratic lower bound of the form
	\eqref{t3.10} into a local estimate for $q$. We will later
	derive such a bound from \eqref{eq:3.21}.
	
	\begin{lemma}\label{le3.5}
		Let $z\in\Omega$ and $r>0$ with
		$\overline{B_{2r}(z)}\subset\Omega$. Suppose that
		$\Ric_g\geq-Kg$ on $B_{2r}(z)$ and $Kr^2\leq1$.
		If, for some constant $A\geq0$,
		\begin{equation}\label{t3.10}
			\frac{1}{2}\Delta_g q+\langle X,\nabla q\rangle
			\geq\frac{q^2}{n}-Aq
			\,\,\text{weakly on}\,\,B_{2r}(z),
		\end{equation}
		then
		\begin{equation}\label{k3.11}
			\sup_{B_r(z)}q\leq C(n)\left(A+\frac{1}{r^2}\right).
		\end{equation}
	\end{lemma}
	
	\begin{proof}[Proof of Lemma \ref{le3.5}]
		Fix the cutoff profile from Lemma \ref{lem2.1} \textup{(ii)} once and for all.
		Let $\zeta$ be the corresponding radial cutoff centered at $z$
		at scale $r$.  Thus, $0\leq\zeta\leq1$, $\zeta=1$ on $B_r(z)$
		and $\zeta=0$ outside $B_{2r}(z)$. Set $F=\zeta q$.
		By completeness, $\overline{B_{2r}(z)}$ is compact, so $F$
		attains its maximum there. If the maximum is zero, the result
		follows. Otherwise it is attained at a point $y_*\in B_{2r}(z)$
		with $\zeta(y_*)>0$ and $q(y_*)>0$.
		
		If $\zeta$ is smooth near $y_*$, take $\xi=\zeta$ there.
		Otherwise, take a smooth lower support $\xi$ for $\zeta$
		as in Lemma \ref{lem2.1} \textup{(ii)}. In either case, $\xi$ is positive
		near $y_*$, $\xi(y_*)=\zeta(y_*)$ and, by \eqref{q2.4},
		$$
		\Delta_g\xi(y_*)\geq-\frac{C(n)}{r^2}, \quad
		\frac{|\nabla\xi(y_*)|^2}{\xi(y_*)}\leq\frac{C(n)}{r^2}.
		$$
		Since $q\geq0$ and $\xi\leq\zeta$ near $y_*$, the function
		$\xi q$ has a local maximum at $y_*$ with value $F(y_*)$. 
		By \eqref{e2.9} and \eqref{t3.10},
		we have, weakly near $y_*$,
		$$\begin{aligned}
			\Delta_g(\xi q)+2\langle X-\nabla\log\xi,\nabla(\xi q)\rangle\geq 2\xi\left(\frac{q^2}{n}-Aq\right)
			+q\left(\Delta_g\xi+2\langle X,\nabla\xi\rangle
			-\frac{2|\nabla\xi|^2}{\xi}\right).
		\end{aligned}$$
		The drift is locally bounded and the right-hand side is
		continuous. Lemma \ref{lem2.4}\,\textup{(i)} therefore
		shows that the right-hand side is nonpositive at $y_*$.
		Thus, we evaluate only the continuous lower bound, without assigning a pointwise value to $\Delta_g q$ at $y_*$.
		Dividing by $q(y_*)>0$ and evaluating all terms at $y_*$,
		we find that
		$$\begin{aligned}
			\frac{2F}{n}
			\leq 2A\xi-\Delta_g\xi-2\langle X,\nabla\xi\rangle
			+\frac{2|\nabla\xi|^2}{\xi}\leq 2A+\frac{C(n)}{r^2}+\frac{C(n)}{r}\sqrt F.
		\end{aligned}$$
		In the last line we used $\xi(y_*)\leq1$ and
		$
		|X|\,|\nabla\xi|\leq\frac{C(n)}{r}\sqrt F.
		$
		Young's inequality bounds the last term in the estimate for
		$\frac{2F}{n}$ by $\frac{F}{n}+\frac{C(n)}{r^2}$.
		Hence, $F(y_*)\leq C(n)\left(A+r^{-2}\right).$ Since $F=q$ on $B_r(z)$,
		this proves \eqref{k3.11}.
	\end{proof}
	
	The key to Theorem \ref{tr1.1} is the interior iteration estimate \eqref{eq:3.24} for $|\nabla\log u|^2$. We prove it separately for $n\geq3$ and $n\leq2$.
	\begin{proof}[Proof of Theorem \ref{tr1.1}]
		\noindent\textbf{Step 1.}
		Fix $o\in B_R(x_0)$. Set $\mathcal{L}=\left(K+\frac{1}{R^2}\right)^{-\frac{1}{2}}, \ell=\frac{\mathcal{L}}{64},$ and $\widetilde g=\ell^{-2}g.$ Then, $B_{64}^{\widetilde g}(o)\subset B_{2R}^g(x_0)$. Since $\Delta_{\widetilde g}=\ell^2\Delta_g$ and
		$\Ric_{\widetilde g}=\Ric_g$, it follows that
		$$
		-\Delta_{\widetilde g}u=\widetilde f(u),\quad
		\Ric_{\widetilde g}\geq-\kappa\widetilde g
		\,\,\text{on}\,\,B_{64}^{\widetilde g}(o),
		$$
		where $\widetilde f=\ell^2f\in\mathcal{F}_\alpha$ and
		$\kappa=\ell^2K\leq\frac{1}{64^2}$.
		Moreover, $\widetilde q=\ell^2q$ and $\widetilde h=\ell^2h$. We suppress the tildes and write $B_s=B_s(o)$ unless another center is specified. By Lemma \ref{lem2.6}, $\sup_{B_{32}}h_-\leq H$ for some $H=H(n,\alpha)$. The constants $c,C>0$ below depend only on $n$ and $\alpha$. For $\frac{1}{2}\leq t\leq1$,
		let 
		$S(t)=\sup_{\overline{B_t}}q.$
		Each $S(t)$ is finite since $q$ is continuous and
		$\overline{B_1}$ is compactly contained in $B_{64}$.
		Fix $\frac{1}{2}\leq s<t\leq1$ and put 
		$d=t-s,  a=\frac{s+t}{2}.$
		Our aim is to prove
		\begin{equation}\label{eq:3.24}
			S(s)\leq\frac{1}{8}S(t)+\frac{C}{(t-s)^2}.
		\end{equation}
		
		Write $b=\alpha-1$. For $n\geq3$, put
		$
		\gamma=\frac{2(n-3)}{n-2}, 
		p=2+\frac{\gamma}{b}\geq\frac{n+1}{2}.
		$
		Since $4(\kappa+H)\leq C(n,\alpha)$ on the normalized scale,
		we may apply Corollary \ref{c3.4} on $B_4$ with $r=2$.
		We point out that the proof of \eqref{eq3.20} uses $U=1$ for $n=3$ and \eqref{t3.9} for $n\geq4$.
		For $n\geq4$, recall that with $m=\inf_{B_2}u$,
		\eqref{e2.17} gives $(4h_+)^{\frac{\gamma}{b}}\leq C\left(\frac{u}{m}\right)^\gamma$ on $B_1$.
		Multiplying by $(4h_+)^2$ and averaging cancels the factor $m^\gamma$
		on the right of \eqref{eq3.20}.
		After division by $4^p$, \eqref{o3.7} implies that
		\begin{equation}\label{o3.13}
			\fint_{B_1}h_+^p\,d\mu\leq C(n,\alpha).
		\end{equation}
		
		\medskip\noindent
		\textbf{Step 2.} Suppose that $n\geq3$. Fix $y\in B_a$ with $H_y=h(y)>0$.
		We seek a lower bound for the proportion of $B_\rho(y)$
		on which $h\geq cH_y$. Choose
		$\rho=\frac{1}{4}\min\left\{d,\frac{1}{\sqrt{1+S(t)}}\right\}.$
		Since $t-a=\frac{d}{2}$, we have $B_{2\rho}(y)\subset B_t$.
		For $x\in B_\rho(y)$, we integrate along a minimizing geodesic
		from $y$ to $x$ to find
		$$
		\left|\log\frac{u(x)}{u(y)}\right|
		\leq d_g(x,y)\sqrt{S(t)}
		\leq\rho\sqrt{S(t)}\leq\frac{1}{4}.
		$$
		In particular,
		$$
		e^{-\frac{1}{4}}\leq\frac{u(x)}{u(y)}
		\leq e^{\frac{1}{4}} \quad(x\in B_\rho(y)).
		$$
		We now set
		$
		Z=\left(\frac{u(y)}{u}\right)^b,$ 
		$	\widehat Z=(Z-1)_+,$ and
		$E=B_\rho(y)\cap\{u<u(y)\}.$ 
		By Corollary \ref{c2.10}, $\widehat Z$ is weakly subharmonic on
		$B_{2\rho}(y)$. On $B_\rho(y)$, the oscillation bound implies that
		$0\leq\widehat Z\leq\bigl(e^{\frac{b}{4}}-1\bigr)\mathbf{1}_E$.
		Since $Z(y)=1$, we can write the estimate in Lemma \ref{lem2.9}
		at radius $\frac{\rho}{2}$ as
		$$
		\sup_{B_{\frac{\rho}{2}}(y)}\widehat Z
		=\sup_{B_{\frac{\rho}{2}}(y)}Z-1
		\geq\frac{c(n)}{4}bH_y\rho^2.
		$$
		Since $\widehat Z$ is continuous and $\kappa\rho^2\leq1$,
		the last assertion of Corollary \ref{c2.10}
		(the mean-value inequality with $\mathbf{b}=0$ and $c_0=0$)
		provides the upper bound
		$$
		\sup_{B_{\frac{\rho}{2}}(y)}\widehat Z
		\leq C(n)\fint_{B_\rho(y)}\widehat Z\,d\mu
		\leq C(n)\bigl(e^{\frac{b}{4}}-1\bigr)
		\frac{\operatorname{vol}_g(E)}{\operatorname{vol}_g(B_\rho(y))}.
		$$
		Comparing the two bounds, we conclude that
		\begin{equation}\label{o3.14}
			\frac{\operatorname{vol}_g(E)}{\operatorname{vol}_g(B_\rho(y))}
			\geq c(n,\alpha)H_y\rho^2.
		\end{equation}
		For $x\in E$, the monotonicity of $s^{-\alpha}f(s)$ and
		$u(x)<u(y)$   imply that
		$
		h(x)\geq H_y\left(\frac{u(x)}{u(y)}\right)^b
		\geq e^{-\frac{b}{4}}H_y.
		$
		To bound the average of $h_+^p$ over $B_\rho(y)$ from below,
		we restrict the integral to $E$ and use \eqref{o3.14}.
		We find that
		$$\begin{aligned}
			\fint_{B_\rho(y)}h_+^p\,d\mu
			&\geq e^{-\frac{bp}{4}}H_y^p
			\frac{\operatorname{vol}_g(E)}{\operatorname{vol}_g(B_\rho(y))}\geq cH_y^{p+1}\rho^2.
		\end{aligned}$$
		The factor $H_y$ in \eqref{o3.14} raises the power of $H_y$
		in this lower bound from $p$ to $p+1$.
		To bound the same average from above, observe that
		$B_\rho(y)\subset B_1\subset B_2(y)\subset B_3$.
		By \eqref{o3.13} and volume comparison at $y$,
		$$\begin{aligned}
			\fint_{B_\rho(y)}h_+^p\,d\mu
			\leq\frac{\operatorname{vol}_g(B_1)}{\operatorname{vol}_g(B_\rho(y))}
			\fint_{B_1}h_+^p\,d\mu\leq C\frac{\operatorname{vol}_g(B_2(y))}{\operatorname{vol}_g(B_\rho(y))}
			\leq C\rho^{-n}.
		\end{aligned}$$
		Consequently, $H_y^{p+1}\leq C\rho^{-(n+2)}.$ Put 
		$\theta=\frac{n+2}{2(p+1)}.$
		Here $\theta<1$ precisely when $p>\frac{n}{2}$. In fact, by the choice of $p$ in Step 1,
		$\theta\leq\frac{n+2}{n+3}$. Recalling the definition of $\rho$, we obtain
		$$
		H_y\leq C\rho^{-2\theta}
		\leq C\bigl[d^{-2\theta}+(1+S(t))^\theta\bigr].
		$$
		Since $0<d\leq\frac{1}{2}$, $d^{-2\theta}\leq d^{-2}$.
		The bound for $h_+(y)$ is trivial if $h(y)\leq0$.
		Taking the supremum over $B_a$ yields
		\begin{equation}\label{eq:3.27}
			\sup_{B_a}h_+\leq C\bigl[d^{-2}+(1+S(t))^\theta\bigr].
		\end{equation}
		
		We now return to \eqref{eq:3.21}. On expanding the square,
		we see that \eqref{t3.10} holds on $B_a$ with
		$$A=\kappa+\left|\frac{2}{n}-b\right|\left(H+\sup_{B_a}h_+\right).$$
		For each $z\in B_s$, the inclusion
		$\overline{B_{\frac{d}{2}}(z)}\subset B_a$ allows us to apply
		Lemma \ref{le3.5} at radius $\frac{d}{4}$. We take the
		supremum over $B_s$ and use \eqref{eq:3.27} to deduce
		$$S(s)\leq C\left(d^{-2}+1+\sup_{B_a}h_+\right)
		\leq C\bigl[d^{-2}+(1+S(t))^\theta\bigr].$$
		Since $0<\theta<1$, Young's inequality bounds $C(1+S(t))^\theta$
		by $\frac{1}{8}S(t)+C'$. As $d\leq\frac{1}{2}$, we can absorb
		$C'$ into $Cd^{-2}$ to obtain \eqref{eq:3.24}.
		
		\medskip\noindent
		\textbf{Step 3.}
		Suppose now that $n\leq2$. For every $y\in B_1$ and
		$0<r<e^{-2}$, we claim that
		\begin{equation}\label{eq:3.29}
			\fint_{B_r(y)}q\,d\mu
			\leq\frac{C}{r^2\log\left(\frac{1}{r}\right)}.
		\end{equation}
		We begin with an estimate valid in every dimension. Let $\eta$
		be a nonnegative Lipschitz function compactly supported in $B_2$.
		We test $-\Delta_g w=q+h$ with $\eta^2$. Note that
		$2\eta\langle X,\nabla\eta\rangle\leq\frac{1}{2}\eta^2q+2|\nabla\eta|^2.$ Together with
		$h_-\leq H$, this inequality gives
		\begin{equation}\label{eq:3.28}
			\int_{B_2}\eta^2q\,d\mu
			\leq4\int_{B_2}|\nabla\eta|^2\,d\mu
			+2H\int_{B_2}\eta^2\,d\mu.
		\end{equation}
		
		Write $D(x)=d_g(y,x)$ and $L=\log\left(\frac{1}{r}\right)>2$.
		Define
		$$
		\eta(x)=
		\begin{cases}
			1,&D(x)\leq r,\\[1mm]
			\displaystyle\frac{2}{L}\log\frac{\sqrt r}{D(x)},
			&r<D(x)<\sqrt r,\\[2mm]
			0,&D(x)\geq\sqrt r.
		\end{cases}
		$$
		The support of $\eta$ is compactly contained in $B_2$. On $r<D<\sqrt r$, we have $|\nabla\eta|^2=\frac{4}{D^2L^2}$ almost everywhere. Let $N$ be the least integer with $2^Nr\geq\sqrt r$. Then, $N\leq CL$ and $2^Nr<2\sqrt r<1$. We sum over the annuli $2^kr\leq D<2^{k+1}r$. Since $n\leq2$, volume comparison \eqref{e2.5} implies that
		$$
		\int_{B_2}|\nabla\eta|^2\,d\mu
		\leq\frac{C}{r^2L^2}\sum_{k=0}^{N-1}2^{-2k}\operatorname{vol}_g(B_{2^{k+1}r}(y))
		\leq\frac{C\operatorname{vol}_g(B_r(y))}{r^2L^2}\sum_{k=0}^{N-1}2^{k(n-2)}
		\leq\frac{C\operatorname{vol}_g(B_r(y))}{r^2L}.
		$$
		Hence, $$\int_{B_2}\eta^2\,d\mu\leq\operatorname{vol}_g(B_{\sqrt r}(y))\leq Cr^{-\frac{n}{2}}\operatorname{vol}_g(B_r(y)).$$ Substituting these bounds into \eqref{eq:3.28}, we deduce \eqref{eq:3.29} since $r^{2-\frac{n}{2}}L\leq rL\leq1$ and $\eta=1$ on $B_r(y)$.
		
		\medskip\noindent
		\textbf{Step 4.}
		For $n\leq2$, we now combine \eqref{eq:3.29} with
		\eqref{eq:3.21} to prove \eqref{eq:3.24}.
		To eliminate $h$ from the lower bound, we complete the square and write
		\begin{equation}\label{eq:3.30}
			\frac{(q+h)^2}{n}-bhq
			=\frac{1}{n}\left[h+\left(1-\frac{nb}{2}\right)q\right]^2
			+\left(b-\frac{nb^2}{4}\right)q^2.
		\end{equation}
		Dropping the square and using $q^2\leq S(t)q$ on $B_t$,
		we obtain
		$\Delta_g q+2\langle X,\nabla q\rangle
		\geq-C_1(1+S(t))q$ weakly on $B_t,
		$
		where we may take $C_1=2+2\left|b-\frac{nb^2}{4}\right|$ since $\kappa\leq1$. In particular, this bound is independent of $h_+$. Let $r_0\in(0,e^{-2})$ be a parameter to be chosen below. For $y\in B_s$, set $r=\min\left\{r_0,\frac{d}{4},\frac{1}{\sqrt{1+S(t)}}\right\}.$ Then, $B_{2r}(y)\subset B_t$, $\kappa r^2\leq1$ and 
		$
		r\|2X\|_{L^\infty(B_{2r}(y))}
		+r^2C_1(1+S(t))\leq2+C_1.
		$
		We may therefore apply Lemma \ref{lem2.3}\,\textup{(iii)}
		to $q$ with drift $\mathbf{b}=2X$ and zeroth-order coefficient
		$c_0=C_1(1+S(t))$. By continuity of $q$
		and \eqref{eq:3.29},
		$$
		q(y)\leq C\fint_{B_r(y)}q\,d\mu
		\leq\frac{C_2}{r^2\log\left(\frac{1}{r}\right)},
		\quad C_2=C_2(n,\alpha).
		$$
		In particular, $C_2$ is independent of $r_0$, $s$, $t$ and $u$.
		We now take the supremum over $B_s$. Since $r\leq r_0$ and
		$$
		r^{-2}=\max\left\{r_0^{-2},\frac{16}{d^2},1+S(t)\right\}
		\leq r_0^{-2}+\frac{16}{d^2}+1+S(t),
		$$
		it follows that
		$$
		S(s)\leq\frac{C_2}{\log\left(\frac{1}{r_0}\right)}
		\left[S(t)+r_0^{-2}+\frac{16}{d^2}+1\right].
		$$
		Choose $r_0=r_0(n,\alpha)$ so small that
		$\log\left(\frac{1}{r_0}\right)\geq8C_2$.
		Since $d\leq\frac{1}{2}$, the remaining terms are bounded
		by $C(n,\alpha)d^{-2}$. This proves
		\eqref{eq:3.24} in dimensions one and two.
		
		\medskip\noindent
		\textbf{Step 5.}
		Estimate \eqref{eq:3.24} now holds in every dimension.
		Set $s_k=1-\frac{1}{2^{k+1}}$ for integers $k\geq0$.
		For any integer $N\geq1$, we apply \eqref{eq:3.24}
		successively to the pairs $(s_k,s_{k+1})$ for $k=0,\ldots,N-1$.
		It follows that
		$$S\left(\frac{1}{2}\right)\leq8^{-N}S(1)+16C\sum_{k=0}^{N-1}2^{-k}.$$
		Since $S(1)<\infty$ for each solution, the first term tends to zero
		as $N\longrightarrow\infty$. The second term is at most $32C$,
		so no uniform bound on $S(1)$ is needed. Hence,
		\begin{equation}\label{eq:3.31}
			\sup_{B_{\frac{1}{2}}}|\nabla\log u|^2\leq C(n,\alpha).
		\end{equation}
		
		We still need to bound $h_+(o)$ in the normalized metric.
		For $x\in B_{\frac{1}{2}}$, we use \eqref{eq:3.31}
		along a minimizing geodesic from $o$ to $x$ to estimate
		$$
		\left|\log\frac{u(x)}{u(o)}\right|
		\leq d_g(o,x)\sqrt{S\left(\frac{1}{2}\right)}\leq C.
		$$
		If $h(o)>0$, we apply Lemma \ref{lem2.9} at radius $\frac{1}{2}$.
		With $b=\alpha-1>0$, we have
		$$
		1+\frac{c(n)b}{4}h(o)
		\leq\sup_{B_{\frac{1}{2}}}\left(\frac{u(o)}{u}\right)^b
		\leq e^{Cb}.
		$$
		Thus, in all cases
		$$
		h_+(o)\leq\frac{4(e^{Cb}-1)}{c(n)b}\leq C(n,\alpha).
		$$
		We combine this estimate with the bound for $h_-$ from Step 1
		and the gradient bound \eqref{eq:3.31}.
		Restoring the tildes, we conclude that
		$$\widetilde q(o)+|\widetilde h(o)|\leq C(n,\alpha).$$
		In the original metric,
		$$\begin{aligned}
			q(o)+|h(o)|
			=\ell^{-2}\bigl[\widetilde q(o)+|\widetilde h(o)|\bigr]\leq C(n,\alpha)\left(K+\frac{1}{R^2}\right).
		\end{aligned}$$
		Since $o\in B_R(x_0)$ was arbitrary, this proves \eqref{e1.7}.
		
		To prove sharpness, fix $\alpha\notin(1,p_S(n))$ and suppose that \eqref{e1.7} holds uniformly over $\mathcal{F}_\alpha$ on Euclidean balls with $K=0$. Letting $R\longrightarrow\infty$, we would then have $q+|h|\equiv0$ for every positive entire solution on $\mathbb{R}^n$. The examples in Subsection \ref{ss1} contradict this conclusion. For $\alpha\leq1$, take $f(s)=-s$ and $u(x)=e^{x_1}$, for which $q+|h|\equiv2$. For $n\geq3$ and $\alpha\geq p_c$, take $f(s)=n(n-2)s^{p_c}$ and $u=U_1$, for which $h(0)=n(n-2)$. In either case $f\in\mathcal{F}_\alpha$.
	\end{proof}
	
	We conclude this section by deriving the local Harnack inequality
	and the Liouville theorem from the universal estimate \eqref{e1.7}.
	\begin{proof}[Proof of Corollary \ref{co1.5}]
		Fix $x,y\in B_R(x_0)$. Join each point to $x_0$ by a
		minimizing geodesic. Both segments lie in $B_R(x_0)$ and
		their combined length is at most $2R$. By \eqref{e1.7},
		$$\begin{aligned}
			|\log u(x)-\log u(y)|
			\leq2R\sup_{B_R(x_0)}|\nabla\log u|\leq C(n,\alpha)(1+\sqrt K\,R).
		\end{aligned}$$
		Exponentiating gives the Harnack inequality. For an entire solution under the global Ricci lower bound, fix $x\in M$ and let $R\longrightarrow\infty$ in \eqref{e1.7} with $x_0=x$.
	\end{proof}
	
	\begin{proof}[Proof of Corollary \ref{co1.6}]
		For $K=0$, the global estimate implies that $\nabla\log u=0$
		and $f(u)=0$ on $M$. Connectedness implies that $u\equiv c$ for
		some $c>0$ with $f(c)=0$. In particular, no positive entire
		solution exists if $f$ has no positive zero.
		This proves $(1,p_S(n))\subseteq\Lambda_n$. The reverse inclusion
		follows from the nonconstant entire solutions at the end of the
		proof of Theorem \ref{tr1.1}. Hence,
		$\Lambda_n=(1,p_S(n))\,(n\geq1).$
	\end{proof}
	\section{Sharp estimates and critical perturbations}\label{S4}
	\subsection{Dependence of the optimal constant on the exponent}\label{s4.1}
	
	\quad\,\,We study how the optimal constant in Theorem \ref{tr1.1}
	depends on $\alpha$. As $\alpha\downarrow1$, the sharp bounds for
	$h_-$ and $q$ each contribute $4$ to the leading coefficient $8$
	in every dimension.
	In dimension three, the weight $U=1$ simplifies the argument as
	$\alpha\uparrow5$. We test the equation for $\log u$ with $\varphi^2$
	to bound $\int\varphi^2q\,d\mu$, then use this bound to control the
	cutoff term in \eqref{r3.3}.
	
	\begin{proof}[Proof of Theorem \ref{th1.7}]
		\textbf{Step 1.} Set $b=\alpha-1$.
		For the lower bound, take $j=\frac{2}{b}$, which need not be an integer.
		On the Euclidean ball $B_2(0)$, consider
		$$
		u_j(x)=(2-x_1)^{-j}, \quad
		f_j(s)=-j(j+1)s^{1+\frac{2}{j}}.
		$$
		Here $sf_j'(s)=(1+b)f_j(s)$ and
		$$
		\Delta u_j=j(j+1)(2-x_1)^{-j-2}=-f_j(u_j).
		$$
		Since $\partial_{x_1}\log u_j=\frac{j}{2-x_1}$,
		$$
		|\nabla\log u_j|^2+\frac{|f_j(u_j)|}{u_j}
		=\frac{j^2+j(j+1)}{(2-x_1)^2}
		=\frac{2j^2+j}{(2-x_1)^2}.
		$$
		As $x_1\uparrow1$ along the first coordinate axis, the two terms
		approach their respective suprema $j^2$ and $j(j+1)$ on $B_1(0)$. Thus, \eqref{e1.7} with $K=0$ and $R=1$ requires
		$$C_{\mathrm{opt}}(n,1+b)
		\geq2j^2+j=\frac{8}{b^2}+\frac{2}{b}.$$
		For the upper bound, fix $x\in B_R(x_0)$. Follow Step 1 of the proof of
		Theorem \ref{tr1.1} with $\ell=\mathcal{L}$ in place of $\frac{\mathcal{L}}{64}$.
		Rescale the metric by $\mathcal{L}^{-2}$, where
		$\mathcal{L}=\left(K+\frac{1}{R^2}\right)^{-\frac{1}{2}}$,
		and replace $f$ by $\mathcal L^2 f$. We omit the tildes.
		In the rescaled metric, $\Ric_g\geq-g$ on $B_1(x)$ and $u$ solves
		the equation in a neighborhood of $\overline{B_1(x)}$.
		
		Assume $0<b\leq\frac{1}{n}$. For $h\geq0$, the mixed term
		$\left(\frac{2}{n}-b\right)hq$ is nonnegative. For $h<0$, use
		$-bhq\geq0$. In either case,
		\begin{equation}\label{r4.1}
			\frac{(q+h)^2}{n}-bhq\geq\frac{(q-h_-)^2}{n}
			\geq\frac{q^2}{n}-\frac{2}{n}h_-q.
		\end{equation}
		Use this bound in \eqref{eq:3.21} with $K=1$.
		Then, \eqref{t3.10} holds on $B_{\frac{1}{4}}(x)$ with
		$$A=1+\frac{2}{n}\sup_{B_{\frac{1}{4}}(x)}h_-\leq C(n)b^{-2},$$
		where the last inequality uses \eqref{t3.3} with $R=\frac{1}{4}$ and
		$K=1$ in the rescaled metric. Lemma \ref{le3.5} at radius $\frac{1}{8}$
		gives $\sup_{B_{\frac{1}{8}}(x)}q\leq C(n)b^{-2}.$
		Integrating the logarithmic gradient along minimizing geodesics
		from $x$, we obtain
		$$\sup_{B_{\frac{1}{8}}(x)}b\left|\log\frac{u}{u(x)}\right|\leq C(n).$$
		If $h(x)>0$, then \eqref{e2.17} at radius $\frac{1}{8}$ implies that
		$1+c(n)bh(x)\leq e^{C(n)}$. Hence, $h_+(x)\leq C(n)b^{-1}.$
		Combining these bounds with \eqref{t3.3} and restoring the original
		metric, we conclude that
		$$C_{\mathrm{opt}}(n,1+b)\leq C(n)b^{-2}$$
		for every $0<b\leq\frac{1}{n}$.
		
		\textbf{Step 2.} We sharpen the estimate for $h_-$ in the rescaled metric.
		The barrier in Lemma \ref{lem2.6} gives the right order in $b$.
		To recover the coefficient $4$, we use a smoothed distance with slope close to $\frac{1}{t}$.
		We need the estimate throughout $B_{2\varepsilon}(x)$ because the maximum point of the cutoff product in Step 3 is not known in advance.
		Fix $0<\varepsilon<\frac{1}{16}$ and $y\in\overline{B_{2\varepsilon}(x)}$.
		Put $t=1-2\varepsilon$, $r=d_g(y,\cdot)$ and
		$d_\varepsilon=\sqrt{1+\varepsilon^2}-\varepsilon$.
		On $B_t(y)$ replace the comparison function in the proof of
		Lemma \ref{lem2.6} by
		$$
		V=(1-\psi)^{-j},\quad
		\psi=\frac{\sqrt{\frac{r^2}{t^2}+\varepsilon^2}-\varepsilon}{d_\varepsilon},
		\quad j=\frac{2}{b}.
		$$
		The function $\psi$ is increasing and concave in $r^2$.
		The second derivative term in \eqref{l2.16} is therefore nonpositive.
		By \eqref{q2.3},
		$|\nabla\psi|\leq\frac{1}{td_\varepsilon}$ almost everywhere and
		$\Delta_g\psi\leq\frac{C(n)}{\varepsilon t^2}$ in the weak sense.
		Apply \eqref{l2.16} again, now to $(1-\psi)^{-j}$.
		Using $j(1+b)=j+2$, we obtain
		$$\Delta_g V\leq
		\left[\frac{C(n)j}{\varepsilon t^2}+\frac{j(j+1)}{t^2d_\varepsilon^2}\right]V^{1+b}.$$
		Here $V(y)=1$ and $V\longrightarrow\infty$ as $r\uparrow t$.
		If $h(y)\geq0$, then \eqref{r4.2} holds because $h_-(y)=0$. Otherwise, set
		$z=\frac{u}{u(y)}$ and let $A$ denote the coefficient of $V^{1+b}$
		in the upper bound for $\Delta_g V$. Since
		$\overline{B_t(y)}\subseteq\overline{B_1(x)}$, $z$ stays bounded on $B_t(y)$.
		As $z(y)=V(y)=1$ and $V$ diverges as $r\uparrow t$, $z-V$ attains a
		nonnegative maximum at an interior point $y_*$,
		where $z(y_*)\geq V(y_*)\geq1$.
		
		The first inequality below uses the fact that $s^{-\alpha}f(s)$
		is nonincreasing and $u(y_*)\geq u(y)$. For the second, note that
		$\Delta_g(z-V)\geq\Delta_g z-A V^{1+b}$ in the weak sense.
		Apply Lemma \ref{lem2.4}\,\textup{(i)} at $y_*$.
		$$
		h_-(y)z(y_*)^{1+b}\leq\Delta_g z(y_*)\leq A V(y_*)^{1+b}.
		$$
		Divide by $z(y_*)^{1+b}$ to see that $h_-(y)\leq A$.
		Substituting $t=1-2\varepsilon$ and using $d_\varepsilon\geq1-\varepsilon$,
		we find that
		\begin{equation}\label{r4.2}
			b^2h_-(y)\leq4+C(n)\left(\varepsilon+\frac{b}{\varepsilon}\right).
		\end{equation}
		\textbf{Step 3.} Choose the cutoff $\zeta$ from Lemma \ref{lem2.1}
		\textup{(ii)} with center $x$ and scale $\varepsilon$. Set $F=\zeta q$.
		If $\max F>0$, let $y_*\in B_{2\varepsilon}(x)$ maximize $F$.
		As in the proof of Lemma \ref{le3.5}, take a smooth lower support
		$\xi$ of $\zeta$ at $y_*$. Since $\xi\leq\zeta$ locally and
		$\xi(y_*)=\zeta(y_*)$, $\xi q$ has a local maximum at $y_*$.
		Retain the square in the first inequality of \eqref{r4.1}.
		This lets us estimate the difference $q-h_-$ at $y_*$ while using
		the rough bound from Step 1 only in the error terms.
		At $y_*$, \eqref{e2.9} and Lemma \ref{lem2.4}\,\textup{(i)} imply that
		$$\frac{2\xi}{n}(q-h_-)^2\leq
		q\left(2\xi-\Delta_g\xi-2\langle X,\nabla\xi\rangle+\frac{2|\nabla\xi|^2}{\xi}\right).$$
		Multiply by $\xi$ and apply \eqref{q2.4} at the maximum point to get
		$$
		(F-\zeta h_-)^2\leq C(n)\left[\left(1+\frac{1}{\varepsilon^2}\right)F+
		\frac{1}{\varepsilon}F^{\frac{3}{2}}\right].
		$$
		Since $2\varepsilon<\frac{1}{8}$, $F\leq C(n)b^{-2}$ by the bound for $q$ in Step 1. Taking square roots
		and multiplying by $b^2$, we deduce that
		$$b^2|F-\zeta h_-|\leq C(n)\left(\frac{b}{\varepsilon}+\sqrt{\frac{b}{\varepsilon}}\right).$$
		Now $\zeta(x)=1$ and $\zeta(y_*)\leq1$. By \eqref{r4.2} at $y_*$,
		$$
		b^2q(x)\leq b^2F(y_*)\leq4+C(n)\left(\varepsilon+\frac{b}{\varepsilon}
		+\sqrt{\frac{b}{\varepsilon}}\right).
		$$
		For small $b$, choose $\varepsilon=b^{\frac{1}{3}}$ to balance the first
		and last error terms. Then, $b^2q(x)\leq4+C(n)b^{\frac{1}{3}}$, even if
		$\max F=0$. Combining \eqref{r4.2} with the bound for $h_+(x)$, we also have
		$b^2|h(x)|\leq4+C(n)b^{\frac{1}{3}}$. Add the two bounds and return to
		the original metric. Together with Step 1, this yields
		$$8+2b\leq b^2 C_{\mathrm{opt}}(n,1+b)\leq8+C(n)b^{\frac{1}{3}}.$$
		Letting $b\downarrow0$ proves \eqref{eq1.7}. The example in Step 1
		matches both upper bounds to leading order. The optimal constants
		for $|\nabla\log u|^2$ and $\frac{|f(u)|}{u}$ are both asymptotic to
		$\frac{4}{b^2}$.\\
		\textbf{Step 4.} For $n\geq3$, a shifted Aubin-Talenti profile
		bounds $C_{\mathrm{opt}}(n,\alpha)$ from below as $\alpha\uparrow p_c$.
		The lower bound has order $(p_c-\alpha)^{-\frac{2}{n-2}}$,
		which reduces to $(5-\alpha)^{-2}$ in dimension three.
		Fix $1<\alpha<p_c$ and put $m=\frac{n-2}{2}$,
		$$a=\frac{p_c-\alpha}{p_c},\quad A_a=1-a=\frac{\alpha}{p_c},\quad r_a^2=a^{-\frac{1}{m}}-1.$$
		On $B_{r_a}(0)$ the function $u_a=U_1-a$ takes precisely the values
		in $(0,A_a]$. By \eqref{q1.0}, it solves $-\Delta u_a=f_a(u_a)$
		with $f_a(s)=n(n-2)(s+a)^{p_c}$. Throughout this range,
		$$\frac{sf_a'(s)}{f_a(s)}=p_c\frac{s}{s+a}\leq p_c A_a=\alpha.$$
		Remark \ref{re1.2} allows us to apply \eqref{e1.7} at the origin with
		$K=0$ and $R=\frac{r_a}{2}$. Since $\nabla u_a(0)=0$ and
		$\frac{f_a(A_a)}{A_a}=\frac{n(n-2)p_c}{\alpha}$, the estimate reads
		\begin{equation}\label{r4.3}
			C_{\mathrm{opt}}(n,\alpha)\geq\frac{n(n-2)p_c}{4\alpha}
			\left[\left(\frac{p_c}{p_c-\alpha}\right)^{\frac{2}{n-2}}-1\right].
		\end{equation}
		\textbf{Step 5.} Suppose $n=3$. By Step 1,
		$C_{\mathrm{opt}}(3,1+b)\leq Cb^{-2}$ for $0<b\leq\frac{1}{3}$.
		For $\frac{4}{3}\leq\alpha<5$, put $\delta=5-\alpha$ and $\tau=\min\{1,\delta\}$.
		Fix $o\in B_R(x_0)$ and normalize as in Step 1 of the proof of Theorem \ref{tr1.1}.
		Write $B_s=B_s(o)$ unless we specify another center.
		By \eqref{t3.3}, we can choose $H$ independently of $\alpha$.
		All constants in Steps 5 and 6 are absolute.
		The constant in \eqref{r3.1} depends on $\alpha$. To track the loss as $\delta\downarrow0$,
		we return to \eqref{r3.3} and \eqref{r3.5}, keeping the coefficient $c_\delta$ of $E_h$ explicit.
		For a related cutoff test in dimension three, see \cite[(5.1) and the estimate that follows, p. 385]{CM}.
		Choose a Lipschitz cutoff $0\leq\varphi\leq1$ with compact support in $B_2$,
		equal to one on $B_1$, with $|\nabla\varphi|\leq C$.
		Applying \eqref{eq:3.28} with $\eta=\varphi$, we obtain
		$$
		\int_{B_2}\varphi^2q\,d\mu
		\leq4\int_{B_2}|\nabla\varphi|^2\,d\mu+2H\int_{B_2}\varphi^2\,d\mu
		\leq C\operatorname{vol}_g(B_2).
		$$
		Here $U=1$. Apply Young's inequality to the cutoff term in \eqref{r3.3}
		and use the preceding integral bound to find
		$$
		E_B+\frac{8}{3}\delta E_h
		\leq\frac{1}{2}E_B+C\int_{B_2}\varphi^2q\,d\mu
		\leq\frac{1}{2}E_B+C\operatorname{vol}_g(B_2).
		$$
		Since $\beta=2$ and $c_\delta=\frac{8}{3}\delta$, we have
		$E_B+E_h\leq C\tau^{-1}\operatorname{vol}_g(B_2)$.
		In \eqref{r3.5}, bound the first and third terms by
		$\frac{1}{4}I+C D_0$ and $\frac{1}{4}I+C E_B$, respectively,
		and the middle term by $\frac{5}{3}E_h$, as in the proof of
		Proposition \ref{p3.1}. Moving $\frac{1}{2}I$ to the left gives
		$$I\leq C_*(E_B+E_h+D_0),$$
		where $C_*$ is independent of $\alpha$. As $U=1$ and $|\nabla\varphi|\leq C$,
		$$D_0=\int_{B_2}|\nabla\varphi|^4\,d\mu\leq C\operatorname{vol}_g(B_2).$$
		Now $\varphi\equiv1$ on $B_1$ and $0<\tau\leq1$. Combining the estimates
		for $E_B+E_h$ and $D_0$, we infer that
		$$\int_{B_1}q^2\,d\mu\leq I\leq C\tau^{-1}\operatorname{vol}_g(B_2).$$
		Divide by $\operatorname{vol}_g(B_1)$ and use volume comparison
		\eqref{e2.5} to get
		\begin{equation}\label{r4.4}
			\fint_{B_1}q^2\,d\mu\leq\frac{C}{\tau}.
		\end{equation}
		\textbf{Step 6.} We pass from the integral estimate to a pointwise bound.
		Let $\frac{1}{2}\leq s<t\leq1$, $d=t-s$ and $S(t)=\sup_{\overline{B_t}}q$.
		Identity \eqref{eq:3.30} holds for $n=3$. Dropping its nonnegative square
		and using $q^2\leq S(t)q$ in \eqref{eq:3.21} yields the weak inequality
		$$\Delta_g q+2\langle X,\nabla q\rangle\geq-C(1+S(t))q\,\,\text{on }\,\,B_t.$$
		Fix $y\in B_s$ and take $\rho=\frac{1}{4}\min\left\{d,\frac{1}{\sqrt{1+S(t)}}\right\}$.
		Then, $B_{2\rho}(y)\subset B_t$ and $|X|^2=q\leq S(t)$ there.
		For $\mathbf b=2X$ and $c_0=C(1+S(t))$, this choice of $\rho$ ensures
		$$
		\rho\|\mathbf b\|_{L^\infty(B_{2\rho}(y))}+\rho^2c_0
		\leq2\rho\sqrt{S(t)}+C\rho^2(1+S(t))\leq C.
		$$
		Apply Lemma \ref{lem2.3}\,\textup{(iii)} for the first inequality below.
		To bound the average, use $B_\rho(y)\subset B_1\subset B_2(y)$,
		Cauchy-Schwarz, volume comparison \eqref{e2.5} and \eqref{r4.4}.
		$$q(y)\leq C\fint_{B_\rho(y)}q\,d\mu
		\leq\frac{C}{\sqrt{\tau}\,\rho^{\frac{3}{2}}}
		\leq\frac{C}{\sqrt{\tau}}\bigl[d^{-\frac{3}{2}}+(1+S(t))^{\frac{3}{4}}\bigr].$$
		Taking the supremum over $B_s$ and applying Young's inequality with
		exponents $\frac{4}{3}$ and $4$ to both products on the right, we deduce that
		$$S(s)\leq\frac{1}{8}S(t)+C\left(\frac{1}{d^2}+\frac{1}{\tau^2}\right).$$
		The iteration in Step 5 of the proof of Theorem \ref{tr1.1} gives
		$S\left(\frac{1}{2}\right)\leq C\tau^{-2}$. Set $r=\frac{\tau}{4}$.
		Along minimizing geodesics from $o$, the gradient bound implies that
		$$|\log\frac{u}{u(o)}|\leq r\sqrt{S\left(\frac{1}{2}\right)}\leq C$$
		on $B_r$. If $h(o)>0$, then by \eqref{e2.17},
		$$1+cbr^2h(o)\leq\sup_{B_r}\left(\frac{u(o)}{u}\right)^b\leq e^{Cb},\quad b=\alpha-1.$$
		Since $\frac{1}{3}\leq b<4$, we conclude that $h_+(o)\leq C\tau^{-2}$.
		Restoring the original metric proves the upper bound for $\frac{4}{3}\leq\alpha<5$.
		For the lower bound, Step 1 establishes $C_{\mathrm{opt}}(3,\alpha)\geq\frac{8}{(\alpha-1)^2}$,
		while \eqref{r4.3} with $n=3$ reads
		$$
		C_{\mathrm{opt}}(3,\alpha)\geq\frac{15(10-\alpha)}{4(5-\alpha)^2}.
		$$
		The larger of these bounds is at least half their sum, as required in \eqref{eq1.8}.\\
		\textbf{Step 7.} Fix $0<\delta<4$. Let $C_{\mathrm{pow}}(\delta)$
		denote the optimal constant in \eqref{e1.7} for $f(s)=s^{5-\delta}$ on
		Euclidean balls in dimension three, with $K=0$. By definition,
		$C_{\mathrm{pow}}(\delta)\leq C_{\mathrm{opt}}(3,5-\delta)$.
		To bound $C_{\mathrm{pow}}(\delta)$ from below, take the positive radial solution
		$u_\delta$ of $-\Delta u_\delta=u_\delta^{5-\delta}$ on
		$B_1(0)\subset\mathbb R^3$ with zero boundary values.
		We use the radial asymptotic formula of Atkinson and Peletier \cite{AP}
		in the normalization in which Han records it \cite[problem (1) on p. 159 and the first limit on p. 160]{Han}.
		Specifically, set $v_\delta=3^{-\frac{1}{4-\delta}}u_\delta$. Then,
		$$-\Delta v_\delta=3v_\delta^{5-\delta},\quad
		\delta\,[v_\delta(0)]^2\longrightarrow\frac{32}{\pi}.$$
		Rescaling via $\delta [u_\delta(0)]^2=3^{\frac{2}{4-\delta}}\delta [v_\delta(0)]^2$,
		we find that $\delta [u_\delta(0)]^2\longrightarrow\frac{32\sqrt{3}}{\pi}$
		as $\delta\downarrow0$. Taking logarithms, we deduce that
		$$\delta\log u_\delta(0)=-\frac{\delta}{2}\log\delta+O(\delta)\longrightarrow0,$$
		so $[u_\delta(0)]^{-\delta}\longrightarrow1$.
		Apply \eqref{e1.7} at the origin with $R=\frac{1}{2}$ to obtain
		$$\liminf_{\delta\downarrow0}\delta^2 C_{\mathrm{pow}}(\delta)
		\geq\lim_{\delta\downarrow0}\frac{\delta^2}{4}[u_\delta(0)]^{4-\delta}=\frac{768}{\pi^2}.$$
		This lower bound and \eqref{eq1.8} show that the rate $(5-\alpha)^{-2}$
		as $\alpha\uparrow5$ is sharp even for $f(s)=s^\alpha$ on Euclidean balls.
	\end{proof}
	
	For $n\geq4$, our method bounds $C_{\mathrm{opt}}(n,\alpha)$
	by a power of $\frac{1}{p_c-\alpha}$. It does not determine
	the optimal exponent.
	\begin{proposition}\label{re4.1}
		Let $n\geq4$, $\delta=p_c-\alpha$ and $A_n=2+\frac{n}{2}(\gamma-1)$. Then,
		$$C_{\mathrm{opt}}(n,\alpha)\leq C(n)\delta^{-2A_n}
		\,\,\text{for }\,\,0<\delta<\min\left\{1,\frac{p_c-1}{2}\right\}.$$
	\end{proposition}
	\begin{proof}[Proof of Proposition \ref{re4.1}]
		Fix $o\in B_R(x_0)$ and normalize as in Step 1 of the proof of Theorem
		\ref{tr1.1}. Write $B_s=B_s(o)$ unless we specify another center.
		By \eqref{t3.3}, we can choose $H\leq C(n)$ so that $h_-\leq H$ on $B_{32}$.
		Let $\varphi$ be a nonnegative Lipschitz cutoff with compact support in $B_4$.
		Use the notation from the proof of Proposition \ref{p3.1} with $\kappa$
		in place of $K$, and set
		$$D=D_0+D_1=\int U\bigl[|\nabla\varphi|^4+(\kappa+H)^2\varphi^4\bigr]\,d\mu.$$
		Recall that $c_\delta=\frac{n-1}{n}\beta^2\delta$.
		Absorb $\frac{1}{2}E_B$ in \eqref{r3.3} and apply Cauchy-Schwarz to get
		$$\frac{1}{2}E_B+c_\delta E_h
		\leq C(n)\left(\sqrt{ID_1}+\sqrt{ID_0}\right)\leq C(n)\sqrt{ID}.$$
		Bound the three terms in \eqref{r3.5} as in the proof of
		Proposition \ref{p3.1}. Then, $I\leq C(n)(E_B+E_h+D_0)$.
		As $0<\delta<1$, the preceding estimate reduces this to
		$$I\leq C(n)(D+\delta^{-1}\sqrt{ID}).$$
		Young's inequality bounds $C(n)\delta^{-1}\sqrt{ID}$ by
		$\frac{1}{2}I+C(n)\delta^{-2}D$, so $I\leq C(n)\delta^{-2}D$.
		Inserting this estimate into the bound for
		$\frac{1}{2}E_B+c_\delta E_h$ yields
		$E_B\leq C(n)\delta^{-1}D$ and $E_h\leq C(n)\delta^{-2}D$.
		To estimate $E_2$, use
		$$f'(u)-\beta h\leq(\alpha-\beta)h\leq C(n)(h_++H).$$
		Combine this with $Hq\leq\frac{1}{2}(H^2+q^2)$ to bound
		the first integral in \eqref{t3.7} by $C(n)(E_h+I+D_1)$.
		Applying Young's inequality twice bounds the cutoff term by
		$\frac{1}{2}E_2+4(I+D_0)$. Hence,
		$$E_2\leq\frac{1}{2}E_2+C(n)(E_h+I+D).$$
		Absorb $\frac{1}{2}E_2$ into the left-hand side and use
		the estimates for $I$, $E_B$ and $E_h$ to conclude that
		$$I+E_B+E_h+E_2\leq C(n)\delta^{-2}D.$$
		
		On $B_4$ we use the normalized measure $d\nu=\frac{d\mu}{\operatorname{vol}_g(B_4)}$ and write
		$$\|\xi\|_s=\left(\int_{B_4}|\xi|^s\,d\nu\right)^{\frac{1}{s}},\quad
		\chi=\frac{n}{n-2}.$$
		Choose a Lipschitz cutoff $0\leq\eta\leq1$ with compact support in $B_4$,
		equal to one on $B_2$, with $|\nabla\eta|\leq C$. Set
		$z=u^{\frac{\gamma}{2}}$, $Z=\|\eta^nz\|_2$ and $m=\inf_{B_2}u$.
		Take $\varphi=\eta^{\frac{n+2}{2}}$. Since $\varphi^4=\eta^{2n+4}$
		and $|\nabla\varphi|^4\leq C(n)\eta^{2n}$,
		$$D\leq C(n)\operatorname{vol}_g(B_4)Z^2.$$
		By Cauchy-Schwarz and the bound for $I$,
		$$\int_{B_4}\eta^{2n+4}Uq\,d\nu
		\leq\left(\frac{I}{\operatorname{vol}_g(B_4)}\right)^{\frac{1}{2}}Z
		\leq C(n)\delta^{-1}Z^2.$$
		The product rule and $|\nabla z|^2=\frac{\gamma^2}{4}Uq$ imply that
		$$\|\nabla(\eta^{n+2}z)\|_2^2
		\leq C(n)\int_{B_4}\left(\eta^{2n+4}Uq+\eta^{2n+2}U|\nabla\eta|^2\right)d\nu
		\leq C(n)\delta^{-1}Z^2.$$
		Apply the Sobolev inequality \eqref{e2.6} at scale $2$ and use
		$\|\eta^{n+2}z\|_2\leq Z$ to obtain
		$$\|\eta^{n+2}z\|_{2\chi}\leq C(n)\delta^{-\frac{1}{2}}Z.$$
		Since $\Delta_g u\leq Hu$ on $B_{16}$, the weak Harnack inequality
		\eqref{e2.7} applies at scale $4$ with $p=1$. In particular,
		$$\|z\|_{\frac{2}{\gamma}}=\left(\fint_{B_4}u\,d\mu\right)^{\frac{\gamma}{2}}\leq C(n)m^{\frac{\gamma}{2}},$$
		because $\inf_{B_4}u\leq m$.
		
		If $n=4$, then $\gamma=1$ and
		$$Z^2\leq\|z\|_2^2=\fint_{B_4}u\,d\mu\leq C(n)m$$
		by \eqref{e2.7} at scale $4$. For $n>4$, put $\lambda=\frac{n(\gamma-1)}{n(\gamma-1)+2}$.
		Then, $(n+2)\lambda\leq n$ and $\frac{\lambda}{\chi}+(1-\lambda)\gamma=1$.
		By H\"older's inequality and \eqref{e2.7},
		$$Z\leq\|\eta^{n+2}z\|_{2\chi}^\lambda\|z\|_{\frac{2}{\gamma}}^{1-\lambda}
		\leq\left[C(n)\delta^{-\frac{1}{2}}Z\right]^\lambda
		\left[C(n)m^{\frac{\gamma}{2}}\right]^{1-\lambda}.$$
		When $n>4$, divide by $Z^\lambda$ and raise both sides to the power $\frac{2}{1-\lambda}$.
		Since $\frac{\lambda}{1-\lambda}=A_n-2$, this simplifies to
		$Z^2\leq C(n)\delta^{2-A_n}m^\gamma$.
		This also holds for $n=4$ because $A_4=2$.
		As $\eta=1$ on $B_2$, volume comparison \eqref{e2.5} shows that
		$$\fint_{B_2}U\,d\mu\leq C(n)Z^2\leq C(n)\delta^{2-A_n}m^\gamma.$$
		Choose a second Lipschitz cutoff $0\leq\varphi\leq1$ with compact support
		in $B_2$, equal to one on $B_1$, with $|\nabla\varphi|\leq C$.
		Apply the estimate for $E_2$ with this cutoff and use \eqref{e2.5} to deduce
		$$\fint_{B_1}Uh^2\,d\mu
		\leq C(n)\delta^{-2}\fint_{B_2}U\,d\mu
		\leq C(n)\delta^{-A_n}m^\gamma.$$
		For $y\in B_1$ with $h(y)>0$, apply \eqref{e2.17} at radius $1$.
		Since $B_1(y)\subset B_2$ and $b=\alpha-1\geq\frac{p_c-1}{2}$,
		$$h(y)\leq C(n)\left(\frac{u(y)}{m}\right)^b.$$
		Put $p_\circ=\frac{n+1}{2}$. Raise the last inequality to the power
		$p_\circ-2$ and multiply by $h(y)^2$.
		Since $(p_\circ-2)b\leq\gamma$ and $u\geq m$ on $B_1$,
		$$h_+^{p_\circ}\leq C(n)m^{-\gamma}Uh^2$$ throughout $B_1$.
		Averaging over this ball yields
		$$\fint_{B_1}h_+^{p_\circ}\,d\mu\leq C(n)\delta^{-A_n}.$$
		
		The constant in \eqref{o3.14} depends only on $n$ here, since
		$\frac{b}{e^{\frac{b}{4}}-1}$ stays bounded away from zero for
		$$\frac{p_c-1}{2}\leq b=\alpha-1\leq p_c-1.$$
		Fix $\frac{1}{2}\leq s<t\leq1$ and set $d=t-s, a=\frac{s+t}{2},$
		and $S(t)=\sup_{\overline{B_t}}q.$
		Take $y\in B_a$ with $H_y=h(y)>0$. Choose
		$\rho=\frac{1}{4}\min\left\{d,\frac{1}{\sqrt{1+S(t)}}\right\}$
		as in Step 2 of the proof of Theorem \ref{tr1.1}.
		Set $E=B_\rho(y)\cap\{u<u(y)\}$. On $E$, the monotonicity of
		$s^{-\alpha}f(s)$ and the bound $\rho\sqrt{S(t)}\leq\frac{1}{4}$   imply that
		$$h\geq H_y\left(\frac{u}{u(y)}\right)^b\geq e^{-\frac{b}{4}}H_y.$$
		By \eqref{o3.14},
		$$\frac{\operatorname{vol}_g(E)}{\operatorname{vol}_g(B_\rho(y))}\geq c(n)H_y\rho^2.$$
		To bound the average below, restrict the integral to $E$.
		For the upper bound, use the estimate on $B_1$ and compare volumes
		via $B_\rho(y)\subset B_1\subset B_2(y)$.
		$$
		c(n)H_y^{p_\circ+1}\rho^2
		\leq\fint_{B_\rho(y)}h_+^{p_\circ}\,d\mu
		\leq C(n)\rho^{-n}\delta^{-A_n}.
		$$
		Dividing by $c(n)\rho^2$, we find that
		$$H_y^{p_\circ+1}\leq C(n)\delta^{-A_n}\rho^{-(n+2)}.$$
		For each $x\in B_s$, take $r=\frac{d}{4}$ so that
		$\overline{B_{2r}(x)}\subset B_a$.
		Expand $(q+h)^2$ in \eqref{eq:3.21} and discard $h^2$.
		Then, \eqref{t3.10} holds with
		$A=\kappa+\left|\frac{2}{n}-b\right|(H+\sup_{B_a}h_+)$.
		By Lemma \ref{le3.5}, $$S(s)\leq C(n)(d^{-2}+\sup_{B_a}h_+).$$
		To control the last supremum, raise the estimate for $H_y^{p_\circ+1}$
		to the power $\frac{1}{p_\circ+1}=\frac{2}{n+3}$ and substitute the value of $\rho$.
		Put $\theta=\frac{n+2}{n+3}$. For the second inequality below,
		apply Young's inequality with exponents $\frac{n+3}{n+2}$ and $n+3$.
		$$S(s)\leq C(n)\Bigl\{d^{-2}+\delta^{-\frac{2A_n}{n+3}}\bigl[d^{-2\theta}+(1+S(t))^\theta\bigr]\Bigr\}
		\leq\frac{1}{8}S(t)+C(n)(d^{-2}+\delta^{-2A_n}).$$
		Iterate with $s=s_j$, $t=s_{j+1}$ and $s_j=1-2^{-j-1}$ for
		$j\geq0$ to obtain
		$S\left(\frac{1}{2}\right)\leq C(n)\delta^{-2A_n}.$
		On $B_r$ with $r=\frac{\delta^{A_n}}{4}$, integrate along minimizing
		geodesics from $o$ to get
		$$\left|\log\frac{u}{u(o)}\right|\leq r\sqrt{S\left(\frac{1}{2}\right)}\leq C(n).$$
		If $h(o)>0$, then \eqref{e2.17} gives
		$$1+c(n)br^2h(o)\leq e^{C(n)b}.$$
		Hence, $h_+(o)\leq C(n)\delta^{-2A_n}$. Combine this with
		$h_-(o)\leq H\leq C(n)$ and the bound for $S\left(\frac{1}{2}\right)$.
		Rescaling to the original metric proves the claim.
	\end{proof}
	
	\subsection{A variable gap below the critical exponent}\label{s4.2}
	\quad\,\,In dimension three, suppose $sf'(s)\leq\alpha f(s)$
	for some fixed $\alpha<5$. Wherever $f(s)>0$, the gap below
	the critical exponent satisfies $5-\frac{sf'(s)}{f(s)}\geq5-\alpha>0$.
	Theorem \ref{th1.10} allows this gap to shrink as $\frac{f(s)}{s}$ grows.
	For $f(s)>0$, condition \eqref{r1.12} reads
	$5-\frac{sf'(s)}{f(s)}\geq\omega\left(\frac{f(s)}{s}\right)$.
	The form in \eqref{r1.12} also covers the zeros of $f$.
	Here and in Subsection \ref{s4.3}, we write
	$$
	\mathcal W=|\nabla\log u|^2+\frac{|f(u)|}{u},\quad
	\Lambda=K+\frac{1}{R^2},\quad
	f_+(s)=\max\{f(s),0\}.
	$$
	
	The upper bound in Theorem \ref{th1.10} allows $f$ to change sign.
	We choose a smaller geodesic ball on which a single exponent
	$\alpha<5$ works in \eqref{e1.7}. Estimate \eqref{eq1.8} controls
	the optimal constant as $\alpha$ approaches $5$.
	For the matching lower bound, assume that $f>0$ and that \eqref{r1.14} holds.
	On $\mathbb X_K$, we seek a radial solution that stays positive
	up to radius $2R$ and satisfies $\mathcal W(o)\geq c(\nu,L)\Phi^{-1}(\Lambda)$
	at its center $o$. Comparing it with the critical radial solution
	on $\mathbb R^3$ guides our choice of the central value.
	\begin{proof}[Proof of Theorem \ref{th1.10}]
		\noindent\textbf{Step 1.}
		Recall that $\Phi(t)=t\omega(t)^2$. Since $\omega(t)$ is
		nonincreasing and $t^\nu\omega(t)$ is nondecreasing, for $b\geq1$
		and $t>0$ we have
		$$
		b^{-\nu}\omega(t)\leq\omega(bt)\leq\omega(t),\quad
		b^{1-2\nu}\Phi(t)\leq\Phi(bt)\leq b\Phi(t).
		$$
		Since $1-2\nu>0$, the lower bound for $\Phi(bt)$ makes $\Phi$
		strictly increasing and unbounded. As $\Phi$ is continuous and
		$\Phi(0)=0$, it maps $[0,\infty)$ bijectively onto itself.
		Apply the same lower bound at $t=\Phi^{-1}(\Lambda)$ with
		dilation factor $b^{\frac{1}{1-2\nu}}$. Inverting the inequality yields
		\begin{equation*}\tag{4.4a}\label{eq:inverse-scaling}
			\Phi^{-1}(b\Lambda)\leq b^{\frac{1}{1-2\nu}}\Phi^{-1}(\Lambda)
			\quad(b\geq1).
		\end{equation*}
		
		Fix $o\in B_R(x_0)$. If $\mathcal W(o)=0$, the upper bound holds at $o$.
		Assume $\mathcal W(o)>0$ and set
		$$
		\ell=\Lambda^{-\frac{1}{2}},\quad m=\frac{2}{1-2\nu},\quad
		d(x)=\ell-d_g(o,x).
		$$
		We choose $m$ so that $m(1-2\nu)=2$.
		Indeed, $\Phi(\lambda t)\leq\lambda^{1-2\nu}\Phi(t)$ for $0<\lambda\leq1$.
		At a maximum point $y$ of $d^m\mathcal W$, the local estimate
		for $\Phi(\mathcal W(y))$ below contributes a factor $d(y)^{-2}$.
		The choice $\lambda=\left(\frac{d(y)}{\ell}\right)^m$ cancels this dependence on $d(y)$.
		We seek a ball on which the value of $\mathcal W$ at the center
		controls its supremum. See \cite[proof of Lemma 5.1]{LZ03}
		and \cite[Lemma 5.1]{PQS} for related point selection arguments.
		For weighted versions on geodesic balls, see
		\cite[proof of Proposition 6.1, after (6.2)]{HSWcrit} and
		\cite[proof of Theorem 1.5, (3.14)]{Wei26}.
		When $f>0$, compare \cite[pp. 718-719, (2.3)-(2.11)]{CL01}
		for localization at the scale
		$\left(\frac{f(u)}{u}\right)^{-\frac{1}{2}}$.
		
		By completeness, $\overline{B_\ell(o)}$ is compact.
		Since $\ell\leq R$ and $d_g(o,x_0)<R$, this closed ball lies in
		$B_{2R}(x_0)$. Choose $y$ where $d^m\mathcal W$ attains its maximum.
		At $o$ the product equals $\ell^m\mathcal W(o)>0$, so
		$D=d(y)$ and $M_0=\mathcal W(y)$ are both positive.
		For $x\in B_{\frac{D}{2}}(y)$, we have
		$d(x)\geq D-d_g(x,y)>\frac{D}{2}$ by the triangle inequality. Comparing the product at
		$o$ and at $x$ with its maximum at $y$, we find
		$$
		\mathcal W(o)\leq\left(\frac{D}{\ell}\right)^mM_0,\quad
		\mathcal W\leq2^mM_0\,\,\text{on }\,\,B_{\frac{D}{2}}(y).
		$$
		
		Set $\delta=\omega(2^mM_0)$. We claim that
		$sf'(s)\leq(5-\delta)f(s)$ for every $s\in u(B_{\frac{D}{2}}(y))$.
		For a related hypothesis on the range of $u$ when $f>0$, see
		\cite[Theorem 7.1 and Remark 7.2]{SWZ2026}.
		If $f(s)>0$, then
		$\frac{f(s)}{s}\leq2^mM_0$ by the bound on $\mathcal W$. Since $\omega$ is nonincreasing,
		$\omega\left(\frac{f(s)}{s}\right)\geq\delta$. By \eqref{r1.12},
		$$
		5f(s)-sf'(s)\geq f(s)\omega\left(\frac{f(s)}{s}\right)
		\geq\delta f(s).
		$$
		If $f(s)\leq0$, the right-hand side of \eqref{r1.12} vanishes,
		so $sf'(s)\leq5f(s)\leq(5-\delta)f(s)$.
		
		As $0<\delta\leq2$, the exponent $\alpha=5-\delta$ lies in $[3,5)$.
		Remark \ref{re1.2} allows us to apply \eqref{e1.7} with this
		exponent and inner radius $\frac{D}{4}$. Evaluating at $y$ and using \eqref{eq1.8}, we deduce that
		$$
		M_0\leq C\left[\frac{1}{(4-\delta)^2}+\frac{1}{\delta^2}\right]
		\left(K+\frac{16}{D^2}\right)
		\leq\frac{C}{D^2\delta^2}.
		$$
		Here $4-\delta\geq\delta$ and $KD^2\leq K\ell^2\leq1$.
		Since $t^\nu\omega(t)$ is nondecreasing,
		$\delta\geq2^{-m\nu}\omega(M_0)$. It follows that
		$$
		\Phi(M_0)=M_0\omega(M_0)^2\leq 2^{2m\nu}M_0\delta^2
		\leq\frac{C(\nu)}{D^2}.
		$$
		
		To estimate $\mathcal W(o)$, apply the lower bound for $\Phi(bt)$ with
		$b=\left(\frac{\ell}{D}\right)^m$ and
		$t=\left(\frac{D}{\ell}\right)^mM_0$. Since $m(1-2\nu)=2$,
		the factor $D^2$ cancels $D^{-2}$ in the last step below.
		$$
		\Phi(\mathcal W(o))
		\leq\Phi\left(\left(\frac{D}{\ell}\right)^mM_0\right)
		\leq\left(\frac{D}{\ell}\right)^2\Phi(M_0)
		\leq C(\nu)\Lambda.
		$$
		Take $C(\nu)\geq1$ and apply \eqref{eq:inverse-scaling}. Then,
		$$
		\mathcal W(o)\leq\Phi^{-1}(C(\nu)\Lambda)
		\leq C(\nu)^{\frac{1}{1-2\nu}}\Phi^{-1}(\Lambda).
		$$
		Taking the supremum over $o\in B_R(x_0)$ proves \eqref{r1.13}.
		
		\medskip\noindent
		\textbf{Step 2.}
		Assume now that $f>0$ and that \eqref{r1.14} holds. Write
		$
		\mathfrak h(s)=\frac{f(s)}{s}$ and $\mathcal D(s)=5-\frac{sf'(s)}{f(s)}.
		$
		Thus $h(x)=\mathfrak h(u(x))$ in the notation of \eqref{q2.1}.
		Since $0<\mathcal D(s)\leq2$,
		$$
		2\leq\frac{s\mathfrak h'(s)}{\mathfrak h(s)}=4-\mathcal D(s)\leq4.
		$$
		In particular, $\mathfrak h$ increases strictly. Integrating
		$\frac{\mathfrak h'(s)}{\mathfrak h(s)}\geq\frac{2}{s}$ on either side of $1$ gives
		$\mathfrak h(s)\geq \mathfrak h(1)s^2$ for $s\geq1$ and $\mathfrak h(s)\leq \mathfrak h(1)s^2$ for
		$0<s\leq1$. Thus, $\mathfrak h$ maps $(0,\infty)$ onto itself.
		For each $H>0$, choose the unique $B>0$ with $\mathfrak h(B)=H$ and set
		$$
		F(w)=\frac{f(Bw)}{f(B)}=\frac{w \mathfrak h(Bw)}{H},\quad
		\varepsilon=\omega(H).
		$$
		For $0<w\leq1$, integrate the bounds on $\frac{\mathfrak h'}{\mathfrak h}$ from
		$Bw$ to $B$ and exponentiate. This yields
		$$
		Hw^4\leq \mathfrak h(Bw)\leq Hw^2,\quad w^5\leq F(w)\leq w^3.
		$$
		To compare radial solutions, we need the sharper estimate
		\begin{equation*}\tag{4.4b}\label{eq:radial-error}
			0\leq F(w)-w^5\leq C(L)\varepsilon w^3\quad(0<w\leq1).
		\end{equation*}
		If $\varepsilon\geq1$, use $F(w)\leq w^3$.
		Otherwise set $w_0=\sqrt{\varepsilon}$. For $0<w\leq1$,
		apply \eqref{r1.14}, then use $\mathfrak h(Bw)\geq Hw^4$ and the two
		monotonicity assumptions on $\omega$. Since $4\nu<2$,
		$$
		\mathcal D(Bw)\leq L\omega(\mathfrak h(Bw))\leq L\omega(Hw^4)
		\leq L\varepsilon w^{-4\nu}\leq L\varepsilon w^{-2}.
		$$
		On $[w_0,1]$, integrate
		$w\frac{d}{dw}\log\frac{F(w)}{w^5}=-\mathcal D(Bw)$.
		As $F(1)=1$ and $\frac{\varepsilon}{w^2}\leq1$ on this interval,
		$$
		0\leq\log\frac{F(w)}{w^5}=\int_w^1\mathcal D(Bs)\frac{ds}{s}
		\leq\frac{L\varepsilon}{2w^2}\leq\frac{L}{2}.
		$$
		Apply $e^x-1\leq xe^{\frac{L}{2}}$ for $0\leq x\leq\frac{L}{2}$
		and multiply by $w^5$ to establish the estimate on $[w_0,1]$.
		For $0<w<w_0$, observe that
		$$
		w\frac{d}{dw}\log\frac{F(w)}{w^3}
		=2-\mathcal D(Bw)\geq0.
		$$
		The quotient $\frac{F(w)}{w^3}$ is therefore nondecreasing.
		Using the logarithmic bound at $w_0$, we obtain
		$$
		F(w)\leq F(w_0)\left(\frac{w}{w_0}\right)^3
		\leq e^{\frac{L}{2}}w_0^2w^3=e^{\frac{L}{2}}\varepsilon w^3,
		$$
		which covers $0<w<w_0$.
		
		\medskip\noindent
		\textbf{Step 3.}
		Consider the radial initial value problem on $\mathbb X_K$
		with $u(o)=B$ and $\nabla u(o)=0$. Then, $\mathcal W(o)=\mathfrak h(B)=H$.
		We must choose $H$ so that $u$ stays positive for $0\leq r\leq2R$,
		where $r=d_g(o,x)$.
		
		For a single subcritical power in hyperbolic space,
		Bonforte, Gazzola, Grillo and V\'azquez \cite{BGGV13} studied how
		the first zero depends on the central value.
		For a radial initial value problem under different assumptions on $f$,
		see \cite[Section 3.1, (3.1)-(3.4) and Lemma 3.1]{Sun2026}.
		In dimension three, the exponent $\mu$ in the admissibility condition
		of that paper satisfies $\mu>\frac{1}{4}$. By \cite[Lemma 3.7]{Sun2026},
		the admissible nonlinearities satisfy
		$$\frac{sf'(s)}{f(s)}\leq\frac{2}{\mu}-3<5$$
		whereas for the nonlinearities in Theorem \ref{th1.9} and
		Corollary \ref{c1.11} the quotient tends to $5$ as
		$s\longrightarrow\infty$.
		
		Set
		$$
		k=\sqrt{\frac{K}{2}},\quad t=\sqrt H\,r,\quad
		\kappa=\frac{k}{\sqrt H},\quad T=2R\sqrt H,\quad u(r)=Bv(t).
		$$
		Write $a_\kappa(t)=\frac{\sinh(\kappa t)}{\kappa}$ for $\kappa>0$
		and $a_0(t)=t$. In geodesic polar coordinates on $\mathbb X_K$,
		the volume element is $a_k(r)^2\,dr\,d\xi$, where $d\xi$ denotes
		the area element on the unit sphere. The radial equation is
		$-(a_k^2u')'=a_k^2f(u)$. Since
		$a_k(r)=H^{-\frac{1}{2}}a_\kappa(t)$ and $f(B)=BH$, the
		rescaled initial value problem reads
		$$
		-(a_\kappa^2v')'=a_\kappa^2 F(v),\quad v(0)=1,\quad v'(0)=0.
		$$
		Integrating once for $v'$ and again for $v$, we find
		$$v'(t)=-\int_0^t
		\left(\frac{a_\kappa(\tau)}{a_\kappa(t)}\right)^2
		F(v(\tau))\,d\tau,\quad
		v(t)=1-\int_0^t\int_0^s
		\left(\frac{a_\kappa(\tau)}{a_\kappa(s)}\right)^2
		F(v(\tau))\,d\tau\,ds.$$
		
		We use the second integral equation to solve the problem near $t=0$.
		Since $\frac{a_\kappa(t)}{t}$ is nondecreasing, for $0<\tau\leq s$,
		$$
		\frac{a_\kappa(\tau)}{a_\kappa(s)}\leq\frac{\tau}{s},\quad
		\int_0^t\int_0^s\left(\frac{\tau}{s}\right)^2\,d\tau\,ds
		=\frac{t^2}{6}.
		$$
		Consider the closed ball $\|v-1\|_\infty\leq\frac{1}{2}$ in
		$\mathcal C([0,t_0])$. On this ball the double integral has absolute
		value at most $\frac{t_0^2}{6}\max_{[\frac{1}{2},\frac{3}{2}]}|F|$
		and Lipschitz constant at most
		$\frac{t_0^2}{6}\max_{[\frac{1}{2},\frac{3}{2}]}|F'|$.
		Choose $t_0$ so that the first bound is at most $\frac{1}{2}$
		and the second is less than one. The right-hand side of the
		integral equation then defines a contraction of the ball into itself.
		For its unique fixed point, the first bound with $t$ in place
		of $t_0$ gives $v(t)=1+O(t^2)$ as $t\downarrow0$, so $v'(0)=0$.
		Differentiating for $t>0$ recovers the formula for $v'$.
		
		To check regularity at the center, substitute $\tau=ts$ in
		the formula for $v'$ and divide by $-t$. Since
		$\lim_{t\downarrow0}\frac{a_\kappa(t)}{t}=1$ and $F(1)=1$,
		the integrand converges to $s^2$. For small $t$, the integrand
		is bounded by $Cs^2$ since $\frac{a_\kappa(ts)}{a_\kappa(t)}\leq s$. By dominated convergence,
		$$
		\lim_{t\downarrow0}\frac{v'(t)}{t}=-\int_0^1s^2\,ds=-\frac{1}{3}.
		$$
		As $\frac{ta_\kappa'(t)}{a_\kappa(t)}\longrightarrow1$ when
		$t\downarrow0$, the differential equation yields
		$$
		v''(t)=-2\frac{ta_\kappa'(t)}{a_\kappa(t)}\frac{v'(t)}{t}
		-F(v(t))\longrightarrow-\frac{1}{3}.
		$$
		The two limits agree, so the radial function $u$ is
		$\mathcal C^2$ at $o$.
		
		While $v>0$, the formula for $v'$ shows that $v$ decreases from $1$.
		By Step 2, $F(v)\leq v^3\leq1$, so
		$$|v'(t)|\leq\int_0^t\frac{\tau^2}{t^2}\,d\tau=\frac{t}{3}.$$
		If $v$ stays bounded away from zero at a finite positive endpoint,
		both $v$ and $v'$ remain bounded there. The equation is regular at
		that endpoint, so the solution extends past it.
		
		Set $z=a_\kappa v$ to remove the first derivative.
		Since $a_\kappa''=\kappa^2a_\kappa$,
		$$
		z(0)=0,\quad z'(0)=1,\quad
		z''=\kappa^2z-a_\kappa F(v)
		=\left[\kappa^2-\frac{F(v)}{v}\right]z.
		$$
		First take $H=\max\{R^{-2},k^2\}$ and $B=\mathfrak h^{-1}(H)$.
		If $H=R^{-2}$, then $T=2$. Integrate the estimate for $|v'|$ to get
		$v(t)\geq1-\frac{t^2}{6}\geq\frac{1}{3}$ for $0\leq t\leq T$
		as long as $v>0$.
		If $H=k^2$, then $\kappa=1$ and $\frac{F(v)}{v}\leq v^2\leq1$.
		Hence, $z''\geq0$ while $v>0$. Since $z'(0)=1$, we have
		$z(t)\geq t$ and $v(t)\geq\frac{t}{\sinh t}$.
		The last quotient extends continuously to $1$ at zero and
		has a positive minimum on $[0,T]$.
		In either case the solution stays positive up to $T$ by the
		continuation criterion above. Recalling $\Lambda=2k^2+R^{-2}$,
		we obtain
		$$
		\mathcal M_f(K,R)\geq\mathcal W(o)=H\geq\frac{\Lambda}{3}.
		$$
		
		\medskip\noindent
		\textbf{Step 4.}
For each $H>0$, let $B$, $F$, $\varepsilon$, $\kappa$, and $T$
be as in Steps~2 and~3.
There exist constants $N\geq 1$ and $b>0$, depending only on $L$,
such that
\begin{align}\label{k4.5}
	v\,\,\text{exists and is positive on}\,\,[0,T]
\,\,\text{whenever}\,\,
H\geq N\Lambda,\,\,\, \varepsilon\sqrt{\frac{H}{\Lambda}}\leq b.
\end{align}
		Throughout this step $C$ may depend on $L$.
		
		We compare $v$ with the critical Euclidean radial solution $V$
		normalized by $V(0)=1$. For related comparisons, see
		\cite[Lemma C and Lemmas 2.1-2.2]{AP89} and
		\cite[(2.10)-(2.12) and Lemma 2.1]{PS20}. With $Z=tV$,
		$$ V(t)=\left(1+\frac{t^2}{3}\right)^{-\frac{1}{2}},\quad Z''=-tV^5,\quad Z(0)=0,\quad Z'(0)=1. $$
		Fix $0<\ell_0<1$. Set $S=\min\left\{T,\frac{\ell_0}{\kappa}\right\}$
		if $\kappa>0$ and $S=T$ if $\kappa=0$. On $[0,S]$ we can compare
		$a_\kappa(t)$ with $t$ because $\kappa t\leq\ell_0$.
		If $S<T$, we will prove that $z'(S)>0$ and that $z$ is convex
		on the remaining interval.
		
		Set $E=|z-Z|$. Since $z$ and $Z$ vanish at zero and have derivative
		$1$ there, $\lim_{t\downarrow0}\frac{z(t)}{Z(t)}=1$.
		Thus, $E\leq\frac{Z}{2}$ on a short initial interval.
		Let $\tau_*$ be the supremum of the times
		$\tau\in(0,S]$ such that $v$ exists and is positive on $[0,\tau]$
		and $E\leq \frac{Z}{2}$ throughout that interval.
		Then, $\tau_*>0$. Fix any $0<\tau<\tau_*$.
		For $0<t\leq\tau$,
		$$ \frac{Z}{2}\leq z\leq\frac{3Z}{2},\quad 0<v\leq\frac{3}{2}V,\quad 1\leq\frac{a_\kappa(t)}{t}\leq1+C\kappa^2t^2. $$
		Here $a_\kappa(t)\geq t$ accounts for the bound on $v$.
		The last inequality follows from the Taylor expansion of $\sinh$
		at zero, with a uniform remainder since $\kappa t\leq\ell_0<1$. The bounds $v\leq1$ and
		$z\leq\frac{3}{2}Z\leq\frac{3\sqrt3}{2}$ will also be useful.
		
		On $0<t\leq\tau$, we estimate the errors in the nonlinearity,
		the solution and the radial coefficient separately.
		$$|a_\kappa F(v)-tV^5|
		\leq a_\kappa|F(v)-v^5|+\frac{|z^5-Z^5|}{a_\kappa^4}
		+Z^5\left|\frac{1}{a_\kappa^4}-\frac{1}{t^4}\right|\leq C\left(\varepsilon tV^3+V^4 E+\kappa^2t^3V^5\right).$$
		Estimate \eqref{eq:radial-error} bounds $F(v)-v^5$ by $C\varepsilon v^3$.
		For the second term, the mean value theorem gives
		$|z^5-Z^5|\leq CZ^4E$. In the third term, use
		$\left|1-\left(\frac{t}{a_\kappa(t)}\right)^4\right|\leq C\kappa^2t^2$
		and $Z=tV$.
		Subtract the equations for $z$ and $Z$ and integrate twice.
		Since $z-Z$ has zero initial data,
		$$
		z(t)-Z(t)=\int_0^t(t-s)
		\left[\kappa^2z(s)-a_\kappa(s)F(v(s))+sV(s)^5\right]ds.
		$$
		Divide by $t$ and use $\frac{t-s}{t}\leq1$.
		The bound on $z$ limits the contribution of $\kappa^2z$ to
		$C\kappa^2t$. Both $sV^3$ and $s^3V^5$ are integrable on
		$(0,\infty)$, so
		$$
		\frac{E(t)}{t}\leq C\left[\kappa^2(1+t)+\varepsilon
		+\int_0^t sV(s)^4\frac{E(s)}{s}\,ds\right].
		$$
		The quotient $\frac{E(s)}{s}$ tends to zero as $s\downarrow0$.
		Extend it by zero and apply Gronwall's inequality.
		The term $\kappa^2(1+t)+\varepsilon$ is nondecreasing, and the
		exponential factor never exceeds
		$\exp\left(C\int_0^\infty sV(s)^4\,ds\right)=e^{\frac{3C}{2}}$.
		Thus, for $0<t\leq\tau$,
		$$
		E(t)\leq Ct\left[\kappa^2(1+t)+\varepsilon\right].
		$$
		
		Divide by $Z(t)$ and use $\frac{t}{Z(t)}\leq1+t$ and
		$\kappa S\leq\ell_0$. Then,
		$$
		\frac{E(t)}{Z(t)}
		\leq C\left[\kappa^2+\ell_0^2+\varepsilon(1+S)\right]
		$$
		for every $0<t\leq\tau$.
		We can eliminate $S$ from this bound.
		Since $S\leq T$ and $\kappa S\leq\ell_0$,
		$$
		\frac{\Lambda}{H}=2\kappa^2+\frac{4}{T^2},\quad
		S\sqrt{\frac{\Lambda}{H}}\leq\sqrt{2\ell_0^2+4}\leq\sqrt6.
		$$
		The assumptions on $H$ and $\varepsilon$ now imply that
		$$
		\kappa^2\leq\frac{1}{2N},\quad
		\varepsilon(1+S)\leq b\left(N^{-\frac{1}{2}}+\sqrt6\right).
		$$
		First choose $\ell_0$ small, then $N$ large and $b$ small,
		all depending only on $L$, so that
		\[
		C\left[\frac{1}{2N}+\ell_0^2+b\left(N^{-\frac{1}{2}}+\sqrt6\right)\right]\leq\frac{1}{4}.
		\]
		As $\tau<\tau_*$ was arbitrary, $\frac{E}{Z}\leq\frac{1}{4}$ on $(0,\tau_*)$.
		We now rule out both possible obstructions at $\tau_*$.

		The quotient $\frac{Z}{a_\kappa}$ extends continuously to $1$ at zero
		and is positive on $[0,S]$. Hence,
		$v\geq\frac{3}{4}\min_{[0,S]}\left(\frac{Z}{a_\kappa}\right)>0$ on $[0,\tau_*)$.
		By Step 3, $v$ extends as a positive solution past $\tau_*$.
		
		By continuity, $\frac{E(\tau_*)}{Z(\tau_*)}\leq\frac{1}{4}<\frac{1}{2}$.
		If $\tau_*<S$, the comparison $E\leq \frac{Z}{2}$ would persist
		on a longer interval, contradicting the definition of $\tau_*$.
		Thus $\tau_*=S$ and $v$ is positive on $[0,S]$.
		This proves the claim if $S=T$.
		
		Suppose $S<T$. Then, $\kappa>0$, $S=\frac{\ell_0}{\kappa}$ and
		$$
		\varepsilon\leq b\sqrt{\frac{\Lambda}{H}}
		\leq b\kappa\sqrt{2+\frac{4}{\ell_0^2}}.
		$$
		Take $N\geq\frac{2}{\ell_0^2}$ so that
		$S=\frac{\ell_0}{\kappa}\geq\ell_0\sqrt{2N}\geq2$.
		Substitute $E(t)\leq Ct[\kappa^2(1+t)+\varepsilon]$ into
		the estimate for $|a_\kappa F(v)-tV^5|$. Integrating over $[0,S]$,
		we find
		$$\int_0^S|a_\kappa F(v)-tV^5|\,dt
		\leq C(\kappa^2+\varepsilon)\int_0^\infty
		\left[tV^3+(t+t^2)V^4+t^3V^5\right]dt\mathrel{\leq} C(\kappa^2+\varepsilon).$$
		As $Z'=V^3>0$ and $z\geq\frac{Z}{2}$ on $[0,S]$,
		$$
		\int_0^S z\,dt\geq\frac{1}{2}\int_1^S Z\,dt
		\geq\frac{S-1}{2}Z(1)\geq cS
		$$
		for an absolute constant $c>0$. Integrate the equation for $z-Z$
		once. Since $Z'(S)>0$,
		$$
		z'(S)\geq Z'(S)+\kappa^2\int_0^S z\,dt-C(\kappa^2+\varepsilon)
		\geq c\ell_0\kappa-C(\kappa^2+\varepsilon)>0.
		$$
		For the strict inequality, increase $N$ and decrease $b$ if necessary
		so that
		$C\left(\frac{1}{\sqrt{2N}}+b\sqrt{2+\frac{4}{\ell_0^2}}\right)
		<c\ell_0$.
		
		We next show that $z'$ stays positive. At $S$,
		$v(S)\leq\frac{3}{2}V(S)\leq\frac{C\kappa}{\ell_0}$.
		For $t\geq S$, the solution decreases as long as it stays positive.
		Estimate \eqref{eq:radial-error} then gives
		$$
		\frac{F(v)}{v}\leq v^4+C\varepsilon v^2
		\leq C\kappa^2\left(\frac{\kappa^2}{\ell_0^4}
		+\frac{\varepsilon}{\ell_0^2}\right)\leq\kappa^2.
		$$
		For the last inequality, increase $N$ once more, using
		$\kappa^2\leq\frac{1}{2N}$ and $\varepsilon\leq\frac{b}{\sqrt N}$.
		While $v>0$, the equation for $z$ reduces to
		$z''=\left[\kappa^2-\frac{F(v)}{v}\right]z\geq0$.
		Since $z'(S)>0$ and $a_\kappa$ is increasing,
		$$
		z(t)\geq z(S)>0,\quad v(t)\geq\frac{z(S)}{a_\kappa(T)}>0
		\quad(S\leq t\leq T)
		$$
		as long as the solution exists and stays positive.
		The lower bound on $v$ and the continuation criterion in Step 3
		extend the solution to $T$, as claimed.
		Once $\ell_0$ is fixed, increasing $N$ or decreasing $b$
		only improves the preceding error bounds. We can therefore meet all
		the restrictions on $N$ and $b$ simultaneously, with both constants
		depending only on $L$. This proves \eqref{k4.5}.
		
		\medskip\noindent
		\textbf{Step 5.}
		Set $Q=\Phi^{-1}(\Lambda)$ and $H=c_0Q$ with $0<c_0<1$.
		Since $\varepsilon=\omega(c_0Q)$ and $\Phi(Q)=\Lambda$,
		the estimate in Step 1 with dilation factor $\frac{1}{c_0}$ yields
		$$
		\varepsilon\sqrt{\frac{H}{\Lambda}}
		=\left(\frac{\Phi(c_0Q)}{\Phi(Q)}\right)^{\frac{1}{2}}
		\leq c_0^{\frac{1}{2}-\nu}.
		$$
		Choose $c_0=c_0(\nu,L)$ so that $c_0^{\frac{1}{2}-\nu}\leq b$,
		where $b$ is the constant in Step 4.
		If $c_0Q\geq N\Lambda$, apply \eqref{k4.5} with
		$H=c_0Q$. Otherwise take $H=\max\{R^{-2},k^2\}$ as in Step 3.
		The resulting positive radial solution satisfies
		\[
		\mathcal W(o)=
		\begin{cases}
			c_0Q, & c_0Q\geq N\Lambda,\\[2pt]
			\max\{R^{-2},k^2\}, & c_0Q<N\Lambda.
		\end{cases}
		\]
		In the second case $\max\{R^{-2},k^2\}\geq\frac{\Lambda}{3}>\frac{c_0Q}{3N}$.
		In both cases $\mathcal W(o)\geq\frac{c_0}{3N}\Phi^{-1}(\Lambda)$.
		Combining this lower bound with Step 1 proves \eqref{r1.15}.
		
		Finally, fix any admissible $\omega$. To construct a positive
		$f$ satisfying \eqref{r1.14} with $L=1$, define $\mathfrak h$ implicitly by
		$$
		\log s=\int_1^{\mathfrak h(s)}\frac{dt}{t[4-\omega(t)]}.
		$$
		Since $2\leq4-\omega(t)\leq4$, the integrand lies between
		$\frac{1}{4t}$ and $\frac{1}{2t}$. As the upper limit ranges
		over $(0,\infty)$, the integral increases from $-\infty$ to
		$+\infty$ and has a continuous positive derivative. The inverse
		function theorem ensures that $\mathfrak h\in\mathcal C^1((0,\infty))$.
		Differentiating gives $\frac{s\mathfrak h'(s)}{\mathfrak h(s)}=4-\omega(\mathfrak h(s))$.
		For $f(s)=s\mathfrak h(s)$,
		$$
		5-\frac{sf'(s)}{f(s)}=4-\frac{s\mathfrak h'(s)}{\mathfrak h(s)}
		=\omega\left(\frac{f(s)}{s}\right).
		$$
		This $f$ satisfies \eqref{r1.14} with $L=1$ independently of $K$ and $R$.
	\end{proof}
	
	\subsection{Power and logarithmic perturbations}\label{s4.3}
	
	\quad\,\,Choosing $\omega(t)=\frac{\sigma}{1+\left(\frac{t}{A}\right)^\theta}$ in Theorem \ref{th1.10}
	makes the dependence on $A$, $\sigma$, $K$ and $R$ explicit.
	We use this estimate in Theorem \ref{th1.8} and in the
	two-sided bound of Theorem \ref{th1.9}.
	\begin{theorem}\label{thm:gap}
		Let $(M^3,g)$ be a complete Riemannian manifold without boundary.
		Fix $x_0\in M$, $R>0$ and $K\geq0$. Assume that $\Ric_g\geq-Kg$
		on the geodesic ball $B_{2R}(x_0)$ and set $\Lambda=K+\frac{1}{R^2}$.
		Let $f\in\mathcal{C}^1((0,\infty))$ and suppose that, for some
		$A>0$, $0<\sigma\leq2$ and $0<\theta\leq\nu<\frac{1}{2}$,
		\begin{equation}\label{eq:4.5}
			5f(s)-sf'(s)\geq
			\frac{\sigma f_+(s)}{1+\left(\frac{f_+(s)}{As}\right)^\theta}
			\quad(s>0).
		\end{equation}
		Then, every positive $\mathcal{C}^2$ solution of \eqref{eq:1.4}
		on $B_{2R}(x_0)$ satisfies
		\begin{equation}\label{eq:4.6}
			\sup_{B_R(x_0)}\mathcal{W}\leq
			C(\nu)Y\left[1+\left(\frac{Y}{A}\right)^{\frac{2\theta}{1-2\theta}}\right],
			\quad Y=\frac{\Lambda}{\sigma^2}.
		\end{equation}
		If $M$ is connected and $\Ric_g\geq0$ on $M$, every positive entire
		solution is constant and its value is a zero of $f$.
		
		Over this class of nonlinearities, the bound in \eqref{eq:4.6} is sharp
		in $A,\sigma,K$ and $R$ up to factors depending only on $\nu$.
		For each admissible choice of parameters, the function
		$
		f(s)=s^5\left[1+\left(\frac{A}{s^4}\right)^\theta\right]^{\frac{\sigma}{4\theta}}
		$
		satisfies \eqref{eq:4.5} and
		$$
		\mathcal M_f(K,R)\asymp_\nu
		Y\left[1+\left(\frac{Y}{A}\right)^{\frac{2\theta}{1-2\theta}}\right].
		$$
	\end{theorem}
	\begin{proof}[Proof of Theorem \ref{thm:gap}]
		To apply Theorem \ref{th1.10}, take $\omega(t)=\frac{\sigma}{1+\left(\frac{t}{A}\right)^\theta}$.
		This continuous, nonincreasing function takes values in $(0,2]$.
		Since $\nu\geq\theta$, both factors in
		$$
		t^\nu\omega(t)=\sigma t^{\nu-\theta}
		\frac{t^\theta}{1+\left(\frac{t}{A}\right)^\theta}
		$$
		are nondecreasing. With this choice of $\omega$, \eqref{r1.12}
		reduces to \eqref{eq:4.5}.
		
		To estimate $\Phi^{-1}(\Lambda)$, recall that $Y=\frac{\Lambda}{\sigma^2}$
		and set
		$$
		P=\max\left\{Y,Y\left(\frac{Y}{A}\right)^{\frac{2\theta}{1-2\theta}}\right\},
		\quad
		\Phi(P)=\frac{\sigma^2P}{\left[1+\left(\frac{P}{A}\right)^\theta\right]^2}.
		$$
		For $Y\leq A$, we have $P=Y$ and the denominator in $\Phi(P)$ lies
		between $1$ and $4$. For $Y\geq A$, the second term in the maximum
		equals $P\geq A$, so
		$$
		P\left(\frac{P}{A}\right)^{-2\theta}=Y,\quad
		\left(\frac{P}{A}\right)^\theta
		\leq1+\left(\frac{P}{A}\right)^\theta
		\leq2\left(\frac{P}{A}\right)^\theta.
		$$
		In either case $\frac{\Lambda}{4}\leq\Phi(P)\leq\Lambda$.
		The inverse estimate \eqref{eq:inverse-scaling} gives
		$$
		P\leq\Phi^{-1}(\Lambda)
		\leq\Phi^{-1}(4\Phi(P))\leq4^{\frac{1}{1-2\nu}}P.
		$$
		By the definition of $P$,
		$$
		P\leq Y\left[1+\left(\frac{Y}{A}\right)^{\frac{2\theta}{1-2\theta}}\right]
		\leq2P.
		$$
		The estimate \eqref{eq:4.6} now follows from \eqref{r1.13}.
		
		Suppose $u$ is a positive entire solution and $\Ric_g\geq0$ on $M$.
		Fix any $x_0$ and take $K=0$. As $R\longrightarrow\infty$, $Y$ tends to
		zero, so $\mathcal W(x_0)=0$. Both terms in $\mathcal W$ are nonnegative.
		Hence, $\nabla\log u=0$ and $f(u)=0$ on $M$. If $M$ is connected, $u$ is constant.
		
		For the matching lower bound, take
		$f(s)=s^5\left[1+\left(\frac{A}{s^4}\right)^\theta\right]^{\frac{\sigma}{4\theta}}$
		and set $x=\left(\frac{s^4}{A}\right)^\theta$.
		Using the facts that $\log f(s)=5\log s+\frac{\sigma}{4\theta}\log\left(1+\frac{1}{x}\right)$
		and $sx'=4\theta x$, we obtain
		$$
		5-\frac{sf'(s)}{f(s)}
		=\frac{\sigma}{4\theta}\frac{sx'}{x(1+x)}
		=\frac{\sigma}{1+x}.
		$$
		In terms of $x$,
		$\left(\frac{f(s)}{As}\right)^\theta=x\left(1+\frac{1}{x}\right)^{\frac{\sigma}{4}}$.
		Since $0<\frac{\sigma}{4}\leq\frac{1}{2}$, we get
		$1\leq\left(1+\frac{1}{x}\right)^{\frac{\sigma}{4}}\leq1+\frac{1}{x}$.
		Multiplying by $x$, we find that
		$$
		x\leq\left(\frac{f(s)}{As}\right)^\theta\leq x+1.
		$$
		Add one, take reciprocals and multiply by $\sigma$. By definition,
		$\frac{\sigma}{2+x}\leq\omega\left(\frac{f(s)}{s}\right)
		\leq\frac{\sigma}{1+x}$. Since $2+x\leq2(1+x)$ and $\sigma\leq2$,
		$$
		\omega\left(\frac{f(s)}{s}\right)\leq\frac{\sigma}{1+x}
		\leq\min\left\{2,2\omega\left(\frac{f(s)}{s}\right)\right\}.
		$$
		This verifies \eqref{r1.14} with $L=2$. Since $\Phi^{-1}(\Lambda)\asymp_\nu P$,
		the two-sided estimate \eqref{r1.15} on $\mathbb X_K$ proves sharpness.
	\end{proof}
	
	For \eqref{eq1.9}, the key point is that the term $-s^5G(s)$
	can only increase $5f(s)-sf'(s)$. This lets us apply
	Theorem \ref{thm:gap} uniformly in $G$.
	\begin{proof}[Proof of Theorem \ref{th1.8}]
		For $f(s)=s^5+as^p-s^5G(s)$, the terms in $s^5$ and $s^5G(s)$
		cancel in $5f(s)-sf'(s)$. Since $G$ is nondecreasing,
		\begin{align*}
			5f(s)-sf'(s)=(5-p)as^p+s^6G'(s)\geq(5-p)as^p.
		\end{align*}
		Set $\theta=\frac{5-p}{4}\in\left(0,\frac{1}{2}\right)$.
		At any $s$ with $f(s)>0$, put $t=\frac{f(s)}{s}$.
		Since $G\geq0$, $t\leq s^4+as^{p-1}$.
		If $as^{p-1}\geq\frac{t}{2}$, then $\frac{as^{p-1}}{t}\geq\frac{1}{2}$.
		Otherwise $s^4\geq\frac{t}{2}$, so
		$s^{p-1}\geq\left(\frac{t}{2}\right)^{\frac{p-1}{4}}$ and
		$$
		\frac{as^{p-1}}{t}\geq2^{-\frac{p-1}{4}}at^{\frac{p-1}{4}-1}
		=2^{-\frac{p-1}{4}}at^{-\theta}\geq\frac{1}{2}at^{-\theta}.
		$$
		Combining the two cases and using $\min\{1,z\}\geq\frac{z}{1+z}$
		for $z>0$, we deduce that
		$$
		\frac{5f(s)-sf'(s)}{f(s)}
		\geq(5-p)\frac{as^{p-1}}{t}
		\geq\frac{5-p}{2}\min\{1,at^{-\theta}\}
		\geq\frac{5-p}{2}\frac{1}{1+\frac{t^\theta}{a}}.
		$$
		For $f(s)>0$ this is \eqref{eq:4.5} with
		$\sigma=\sigma_1=\frac{5-p}{2}$ and $A=a^{\frac{1}{\theta}}$.
		Where $f(s)\leq0$, the right-hand side of \eqref{eq:4.5} vanishes
		and $5f(s)-sf'(s)\geq(5-p)as^p>0$.
		So the same parameters work in \eqref{eq:4.5} for all $s>0$ and every admissible $G$.
		
		Since $1-2\theta=\frac{p-3}{2}$ and $A^\theta=a$,
		$$
		Y\left(\frac{Y}{A}\right)^{\frac{2\theta}{1-2\theta}}
		=\left(\frac{Y}{A^{2\theta}}\right)^{\frac{1}{1-2\theta}}
		=\left(\frac{Y}{a^2}\right)^{\frac{2}{p-3}}.
		$$
		For fixed $p$, take $\nu=\theta$ in \eqref{eq:4.6} and substitute
		$Y=\frac{\Lambda}{\sigma_1^2}=\frac{4\Lambda}{(5-p)^2}$. This gives \eqref{eq1.9} with
		a constant independent of $a$ and $G$.
		
		To track the dependence on $p$, fix $3<p_*<5$ and choose $\nu=\frac{5-p_*}{4}$.
		For $p_*\leq p<5$, we have $\theta\leq\nu<\frac{1}{2}$ and $Y=4Y_p$.
		By \eqref{eq:4.6},
		$$
		\sup_{B_R(x_0)}\mathcal W
		\leq C(\nu)\left[4Y_p+
		4^{\frac{2}{p-3}}\left(\frac{Y_p}{a^2}\right)^{\frac{2}{p-3}}\right]
		\leq C(p_*)\left[Y_p+\left(\frac{Y_p}{a^2}\right)^{\frac{2}{p-3}}\right],
		$$
		where $4^{\frac{2}{p-3}}\leq4^{\frac{2}{p_*-3}}$.
		
		The optimal constant $C_{\mathrm{mix}}(p)$ must work for every
		admissible $G$. For a lower bound, take $G\equiv0$.
		Keep $\theta$ and $A$ as above and use $\sigma=\sigma_2=5-p$ for this particular example.
		Then, $\frac{\sigma_2}{4\theta}=1$ and $5-4\theta=p$, so
		$$
		s^5\left[1+\left(\frac{A}{s^4}\right)^\theta\right]^{\frac{\sigma_2}{4\theta}}
		=s^5+A^\theta s^{5-4\theta}=s^5+as^p.
		$$
		This is the example in Theorem \ref{thm:gap} with $Y=\frac{\Lambda}{\sigma_2^2}=Y_p$.
		Set $K=0$ and $R=1$ in \eqref{eq1.9}. Taking the supremum over
		positive solutions on $B_2(0)\subset\mathbb R^3$, we find that
		$$
		\mathcal M_p(a,1)\leq C_{\mathrm{mix}}(p)\left(1+a^{-\frac{4}{p-3}}\right).
		$$
		By the lower bound in Theorem \ref{thm:gap},
		$$
		C_{\mathrm{mix}}(p)\left(1+a^{-\frac{4}{p-3}}\right)
		\geq c(p_*)\left[(5-p)^{-2}
		+a^{-\frac{4}{p-3}}(5-p)^{-\frac{4}{p-3}}\right].
		$$
		Divide by $1+a^{-\frac{4}{p-3}}$. With $p$ fixed, let $a\longrightarrow\infty$
		to isolate the first coefficient and $a\downarrow0$ to isolate the second.
		
		For the upper bound, put $D=a^{-\frac{4}{p-3}}\Lambda^{\frac{2}{p-3}}$.
		After division by $\Lambda+D$, the uniform estimate reads
		$$
		\frac{\sup_{B_R(x_0)}\mathcal W}{\Lambda+D}
		\leq C(p_*)\left[
		\frac{\Lambda}{\Lambda+D}(5-p)^{-2}
		+\frac{D}{\Lambda+D}(5-p)^{-\frac{4}{p-3}}\right].
		$$
		The weighted average in brackets cannot exceed the larger coefficient.
		Together with the two lower bounds, this proves that
		$$
		C_{\mathrm{mix}}(p)\asymp_{p_*}
		\max\left\{(5-p)^{-2},(5-p)^{-\frac{4}{p-3}}\right\}.
		$$
		The ratio of the second term to the first is $(5-p)^{-\frac{2(5-p)}{p-3}}$.
		Its logarithm tends to zero because $(5-p)\log(5-p)\longrightarrow0$
		as $p\uparrow5$. Thus, the two terms are asymptotic to each other and
		$C_{\mathrm{mix}}(p)\asymp\frac{1}{(5-p)^2}$ as $p\uparrow5$.
	\end{proof}
	
	Even for $G\equiv0$ on $\mathbb R^3$, the restriction $p>3$
	in Theorem \ref{th1.8} is sharp if the estimate must hold at every scale.
	\begin{proof}[Proof of Theorem \ref{th1.9}]
		\textbf{Step 1.} Fix $3<p_*\leq p<5$ and set
		$$
		\sigma=5-p,\quad \theta=\frac{5-p}{4},\quad
		\nu=\frac{5-p_*}{4},\quad A=a^{\frac{1}{\theta}}.
		$$
		As in the proof of Theorem \ref{th1.8}, the example in
		Theorem \ref{thm:gap} reduces to $f(s)=s^5+as^p$.
		Its two-sided bound agrees with \eqref{eq1.11} because $Y=Y_p$ and
		$$
		Y_p\left[1+\left(\frac{Y_p}{A}\right)^{\frac{2\theta}{1-2\theta}}\right]
		=Y_p+\left(\frac{Y_p}{a^2}\right)^{\frac{2}{p-3}}.
		$$
		In Step 5 of the proof of Theorem \ref{th1.10}, we constructed a radial
		solution on $\mathbb X_K$ for the lower bound in \eqref{r1.15}.
		At its center $o$, $\nabla u(o)=0$ and
		$$
		u(o)^4+au(o)^{p-1}=\mathcal W(o)\geq c(\nu,2)\Phi^{-1}(\Lambda).
		$$
		Comparing $\Phi^{-1}(\Lambda)$ with $P$ as in Theorem \ref{thm:gap},
		we recover the lower bound in \eqref{eq1.11} at $o$.
		Setting $K=0$, we obtain the uniform Euclidean estimate
		$$
		\mathcal M_p(a,R)\asymp_{p_*}\frac{1}{(5-p)^2R^2}
		+\bigl[(5-p)aR\bigr]^{-\frac{4}{p-3}},
		$$
		which reduces to \eqref{eq1.10} for fixed $p$.
		
		\textbf{Step 2.} 
		Step 1 already proves \eqref{eq1.10} for $3<p<5$.
		We give a second proof of its lower bound because the same comparison
		also yields the unboundedness assertions for $1<p\leq3$ in Step 3.
		The upper bound for $3<p<5$ follows from \eqref{eq1.9} with $G=0$ and $K=0$.
		
		For each central value $B>0$, the contraction argument and the regularity
		calculation in Step 3 of the proof of Theorem \ref{th1.10} apply with $k=0$.
		Indeed, $s^5+as^p$ is locally Lipschitz near $B$, and the radial equation gives
		$u''(0)=-\frac{B^5+aB^p}{3}$. Thus the local radial solution is $\mathcal C^2$ at the origin.
		
		For the first term in \eqref{eq1.10}, choose $B>0$ so that
		$B^4+aB^{p-1}=R^{-2}$. The left-hand side increases strictly from
		zero to infinity, so $B$ is unique. Let $u$ be the radial solution
		with $u(0)=B$ and $u'(0)=0$. As long as $u$ stays positive,
		$(r^2u')'=-r^2(u^5+au^p)<0$ for $r>0$, so $u$ decreases.
		Since $u\leq B$,
		$$
		0\leq-u'(r)=\frac{1}{r^2}\int_0^r s^2\bigl[u(s)^5+au(s)^p\bigr]\,ds
		\leq\frac{r}{3}(B^5+aB^p)=\frac{Br}{3R^2}.
		$$
		Integrating once more, we find
		$u(r)\geq B\left(1-\frac{r^2}{6R^2}\right)\geq\frac{B}{3}$
		for $0\leq r\leq2R$ as long as $u$ stays positive. These bounds
		on $u$ and $u'$ let us extend the positive solution up to $2R$.
		Since $\nabla u(0)=0$, $$\mathcal W(0)=B^4+aB^{p-1}=R^{-2}.$$
		
		Now let $B>0$ vary. We seek a condition on $B$ that keeps the radial
		solution with $u(0)=B$ and $u'(0)=0$ positive up to $2R$.
		We compare $u$ with the critical radial solution of the same central value.
		For a related comparison, see \cite[Lemma C and (2.1)-(2.4)]{AP89}. Set
		$
		u(r)=Bv(B^2r), t=B^2r,
		\varepsilon=aB^{p-5},$ and $T=2RB^2.$ 
		Divide the radial equation by $B^5$ to get
		$$
		-v''-\frac{2}{t}v'=v^5+\varepsilon v^p,\quad
		v(0)=1,\quad v'(0)=0.
		$$
		For $\varepsilon=0$, the solution is
		$V(t)=\left(1+\frac{t^2}{3}\right)^{-\frac{1}{2}}$.
		To compare $v$ with $V$, integrate first for $t^2v'$ and then for $v$.
		Reverse the order of integration and use
		$s^2\int_s^t\frac{d\tau}{\tau^2}=s\left(1-\frac{s}{t}\right)$ for $0<s\leq t$.
		The integral equation for $v$ becomes
		$$
		v(t)=1-\int_0^t s\left(1-\frac{s}{t}\right)
		\bigl[v(s)^5+\varepsilon v(s)^p\bigr]\,ds.
		$$
		The kernel is nonnegative and integrates to $\frac{t^2}{6}$.
		In these variables the calculation at the origin gives $v''(0)=-\frac{1+\varepsilon}{3}$.
		While $v>0$, it decreases and $|v'(t)|\leq\frac{1+\varepsilon}{3}t$.
		As in Theorem \ref{th1.10}, the solution extends past any
		finite endpoint at which it stays bounded away from zero.
		
		Write $e(t)=|v(t)-V(t)|$. Since $e(0)=0$ and $V(0)=1$,
		the inequality $e\leq\frac{V}{2}$ holds near zero.
		Fix $0<t\leq T$ such that $v$ exists on $[0,t]$ and
		$e(s)\leq\frac{V(s)}{2}$ for all $s\in[0,t]$.
		On this interval $\frac{V}{2}\leq v\leq\frac{3V}{2}$, so
		$v^p\leq\left(\frac{3}{2}\right)^pV^p$.
		The mean value theorem bounds
		$|v^5-V^5|$ by $5\left(\frac{3}{2}\right)^4V^4e$.
		Subtracting the two integral equations and using
		$0\leq1-\frac{s}{t}\leq1$ for $0\leq s\leq t$, we deduce that
		$$
		e(t)\leq C\int_0^t sV(s)^4e(s)\,ds+C(p)\varepsilon J_p(t),
		\quad J_p(t)=\int_0^t sV(s)^p\,ds.
		$$
		The function $J_p$ is nondecreasing and
		$\int_0^\infty sV(s)^4\,ds=\frac{3}{2}$.
		Gronwall's inequality therefore bounds $e(t)$ by $C(p)\varepsilon J_p(t)$.
		Since $\frac{1}{V(t)}=\sqrt{1+\frac{t^2}{3}}\leq1+t$, the relative error satisfies
		$$
		\frac{e(t)}{V(t)}
		\leq C(p)\varepsilon(1+T)J_p(T).
		$$
		We now assume that
		\begin{equation}\label{r4.7}
			\varepsilon(1+T)J_p(T)\leq c(p)
		\end{equation}
		with $c(p)>0$ small enough that $C(p)c(p)\leq\frac{1}{4}$.
		If $e(t)=\frac{V(t)}{2}$ for the first time at some $t\leq T$,
		the relative error there would be $\frac{1}{2}$, contrary to the bound
		$\frac{1}{4}$. Nor can the maximal interval of positivity end at
		$t_*\leq T$. The bounds $v(t)\geq\frac{V(T)}{2}>0$ and
		$|v'(t)|\leq\frac{(1+\varepsilon)T}{3}$ for $0\leq t<t_*$
		would let us extend $v$ past $t_*$. Thus, $v$ stays positive on $[0,T]$.
		
		\textbf{Step 3.} To check \eqref{r4.7}, evaluate $J_p(T)$ by setting $x=1+\frac{s^2}{3}$. This gives
		$$
		J_p(T)=
		\begin{cases}
			\displaystyle\frac{3}{2-p}
			\left[\left(1+\frac{T^2}{3}\right)^{\frac{2-p}{2}}-1\right],
			& p\neq2,\\[6pt]
			\displaystyle\frac{3}{2}\log\left(1+\frac{T^2}{3}\right),
			& p=2.
		\end{cases}
		$$
		For $p>2$, the formula bounds $J_p(T)$ by $\frac{3}{p-2}$.
		We also have $J_p(T)\leq\frac{T^2}{2}$ because $V\leq1$.
		Since $(1+T)\min\{T^2,1\}\leq2T$ for every $T>0$,
		we obtain $(1+T)J_p(T)\leq C(p)T$ for $p>2$.
		In this range, \eqref{r4.7} holds whenever $\varepsilon T=2aRB^{p-3}$ is sufficiently
		small in terms of $p$. The sign of $p-3$ determines how this product
		varies with the central value $B$.
		
		If $3<p<5$, take $B=c_1(p)(aR)^{-\frac{1}{p-3}}$.
		Since $\varepsilon T=2c_1(p)^{p-3}$, the solution stays positive
		up to $2R$ if $c_1(p)>0$ is sufficiently small. At the center,
		$$
		\mathcal W(0)\geq B^4=c_1(p)^4(aR)^{-\frac{4}{p-3}}.
		$$
		This accounts for the second term in \eqref{eq1.10}. The two choices
		of $B$ may differ, but $\mathcal M_p(a,R)$ dominates both lower bounds.
		Their maximum is at least half their sum, which proves \eqref{eq1.10}.
		
		If $2<p<3$, then $2aRB^{p-3}$ tends to zero as $B\longrightarrow\infty$
		for every fixed $a,R>0$. At $p=3$, the product $\varepsilon T=2aR$
		is independent of $B$. If $aR$ is sufficiently small, \eqref{r4.7} holds
		for every $B>0$.
		In both cases, positive solutions on $B_{2R}(0)$
		can have arbitrarily large central values. Since $\mathcal W(0)\geq B^4$,
		$\mathcal M_p(a,R)=\infty$.
		
		For $1<p\leq2$, fix $a,R>0$. We use \eqref{r4.7} directly since $J_p(T)$ is unbounded. As $T\longrightarrow\infty$,
		$$J_2(T)=O(\log T),\quad J_p(T)=O(T^{2-p})$$ for $1<p<2$.
		To check \eqref{r4.7}, substitute $T=2RB^2$ and $\varepsilon=aB^{p-5}$.
		As $B\longrightarrow\infty$,
		$$
		\varepsilon(1+T)J_p(T)=
		\begin{cases}
			O(B^{-1}\log B),&p=2,\\
			O(B^{1-p}),&1<p<2.
		\end{cases}
		$$
		Both bounds vanish in the limit. We may again choose
		arbitrarily large central values, so
		$\mathcal M_p(a,R)=\infty$ throughout this range.
	\end{proof}
	
	Scaling explains why $aR$ enters the cubic case. If $u$ is a positive
	solution of $-\Delta u=u^5+au^p$ on $B_{2R}(0)$,
	then $v(x)=R^{\frac{1}{2}}u(Rx)$ solves 
	$-\Delta v=v^5+aR^{\frac{5-p}{2}}v^p$ on $B_2(0).$
	For $x\in B_1(0)$, the chain rule yields
	$$
	|\nabla\log v(x)|^2+v(x)^4+aR^{\frac{5-p}{2}}v(x)^{p-1}
	=R^2\left[|\nabla\log u|^2+u^4+au^{p-1}\right](Rx).
	$$
	Since the scaling is invertible, the suprema satisfy
	$$
	\mathcal M_p(a,R)=\frac{1}{R^2}
	\mathcal M_p\left(aR^{\frac{5-p}{2}},1\right).
	$$
	For $p=3$, the coefficient on the rescaled ball is $aR$.
	
	The cubic example shows why we require $\theta<\frac{1}{2}$.
	For $f(s)=s^5+as^3$, use
	$\sqrt{\frac{f(s)}{s}}=\sqrt{s^4+as^2}\geq s^2$ to estimate
	$$
	\frac{5f(s)-sf'(s)}{f(s)}=\frac{2a}{s^2+a}
	\geq\frac{1}{1+\frac{1}{a}\sqrt{\frac{f(s)}{s}}}.
	$$
	Hence, $f$ satisfies \eqref{eq:4.5} with $\sigma=1$, $A=a^2$
	and $\theta=\frac{1}{2}$. Theorem \ref{thm:gap} excludes this endpoint.
	By Theorem \ref{th1.9}, $\mathcal M_3(a,R)=\infty$ whenever
	$aR$ is sufficiently small. Thus, the endpoint hypothesis alone
	cannot guarantee a finite bound at every scale. The construction
	produces solutions with arbitrarily large central values on a fixed
	ball. Such a sequence by itself does not establish the existence
	of a nonconstant positive entire solution.
	
	For $f(s)=\frac{s^5}{\log(1+s^2)}$, the gap
	$5-\frac{sf'(s)}{f(s)}$ decays like $\frac{1}{\log s}$ as $s\longrightarrow\infty$.
	Inverting $\Phi$ explains the factor $\log^2(e+\Lambda)$
	in Corollary \ref{c1.11}.
	\begin{proof}[Proof of Corollary \ref{c1.11}]
		Take $\omega(t)=\frac{1}{\log(e+t)}$ and $\nu=\frac{1}{3}$.
		This function is continuous and decreasing, with values in $(0,1]$.
		For $t>0$, we see that
		$$
		\frac{d}{dt}\left[t^{\frac{1}{3}}\omega(t)\right]
		=\frac{(e+t)\log(e+t)-3t}{3t^{\frac{2}{3}}(e+t)\log^2(e+t)}.
		$$
		Write $N(t)=(e+t)\log(e+t)-3t$ for the numerator.
		The derivative $N'(t)=\log(e+t)-2$ changes sign from negative to
		positive at $t=e^2-e$. The minimum is $N(e^2-e)=e(3-e)>0$,
		so $t^{\frac{1}{3}}\omega(t)$ is increasing.
		For $f(s)=\frac{s^5}{\log(1+s^2)}$, set $x=s^2$ and $\mathfrak h(s)=\frac{f(s)}{s}$.
		Differentiate $\log f(s)=5\log s-\log\log(1+x)$ and use $sx'=2x$ to obtain
		$$
		\mathfrak h(s)=\frac{x^2}{\log(1+x)},\quad
		5-\frac{sf'(s)}{f(s)}=\frac{2x}{(1+x)\log(1+x)}.
		$$
		The basic inequality $\frac{x}{1+x}\leq\log(1+x)\leq x$ implies that
		$$
		x\leq \mathfrak h(s)\leq x(1+x),\quad
		\frac{2}{1+x}\leq5-\frac{sf'(s)}{f(s)}\leq2.
		$$
		To compare the gap with $\omega(\mathfrak h(s))$, consider two ranges of $x$.
		If $0<x\leq1$, the gap lies between $1$ and $2$ and
		$1\leq\log(e+\mathfrak h(s))\leq\log(e+2)$. If $x\geq1$, then
		$1+x\leq e+\mathfrak h(s)\leq e+x(1+x)\leq(1+x)^3$, which shows that
		$$
		1\leq\frac{\log(e+\mathfrak h(s))}{\log(1+x)}\leq3,\quad
		1\leq\frac{2x}{1+x}\leq2.
		$$
		Multiplying the two quotients recovers the gap times $\log(e+\mathfrak h(s))$.
		In both ranges,
		$$
		1\leq\left[5-\frac{sf'(s)}{f(s)}\right]\log(e+\mathfrak h(s))\leq6.
		$$
		Since the gap is at most $2$, these bounds verify \eqref{r1.14} with $L=6$. 
		To estimate $\Phi^{-1}(\Lambda)$, set $P=\Lambda\log^2(e+\Lambda)$.
		The inequalities $1\leq\log(e+\Lambda)\leq e+\Lambda$ yield
		$$
		e+\Lambda\leq e+P\leq(e+\Lambda)^3,\quad
		\frac{\Lambda}{9}\leq\Phi(P)=\frac{P}{\log^2(e+P)}\leq\Lambda.
		$$
		Here $\frac{1}{1-2\nu}=3$, so the inverse estimate \eqref{eq:inverse-scaling} reads
		$$
		P\leq\Phi^{-1}(\Lambda)\leq\Phi^{-1}(9\Phi(P))\leq9^3P.
		$$
		Substituting $\Phi^{-1}(\Lambda)\asymp\Lambda\log^2(e+\Lambda)$
		into \eqref{r1.13} and \eqref{r1.15} proves the upper bound on $M$
		and the matching lower bound on $\mathbb X_K$.
	\end{proof}
	
	\appendix
	\section{A reduction for positive entire solutions}\label{A1}
	
	\quad\,\,Changing $f$ outside $u(M)$ preserves a given solution $u$
	of \eqref{eq:1.4}. We use the preliminary estimates in
	Subsections \ref{ss2.1} and \ref{ss2.2} to show that, for
	a nonconstant positive entire solution, we can make this change
	so that the nonlinearity is positive on $(0,\infty)$ and
	continuous at zero while preserving \eqref{q1.4}.
	
	\begin{proposition}\label{pA.1}
		Let $(M^n,g)$ be a complete, connected, noncompact Riemannian manifold without boundary, with $n\geq3$ and $\Ric_g\geq0$. Let $\alpha>1$ and $f\in\mathcal{F}_\alpha$. Suppose that $u$ is a nonconstant positive entire $\mathcal{C}^2$ solution of \eqref{eq:1.4}. Then,
		$$
		\inf_M u=0,\quad
		\lim_{s\downarrow0}\frac{f(s)}{s}=0,\quad
		f(s)>0\,\,\text{for every }\,\,s\in\overline{u(M)}\cap(0,\infty).
		$$
		Moreover, there exists
		$\widetilde f\in\mathcal{C}^0([0,\infty))$ such that
		$\widetilde f|_{(0,\infty)}\in\mathcal{F}_\alpha$ and
		$$
		\widetilde f(0)=0,\quad
		\widetilde f(s)>0\quad(s>0),\quad
		\widetilde f(s)=f(s)\quad(s\in u(M)).
		$$
	\end{proposition}
	
	\begin{proof}[Proof of Proposition \ref{pA.1}]
		By Lemma \ref{lem2.6} with $K=0$, for every $y\in M$
		and $R>0$,
		$$
		0\leq\left(-\frac{f(u(y))}{u(y)}\right)_+
		\leq\frac{C(n,\alpha)}{R^2}.
		$$
		Letting $R\longrightarrow \infty$ gives $f(u)\geq0$ on $M$, so
		$\Delta_g u\leq0$. If $f(u)\equiv0$, then $u$ is a positive
		harmonic function and is constant by the Cheng-Yau estimate
		\cite{CY}. We may therefore fix $o\in M$ with $f(u(o))>0$.
		
		Set $b=\alpha-1>0$. If $f(u(y))>0$, Lemma \ref{lem2.9} with $K=C_0=0$ implies that
		\begin{equation}\label{A.1}
			\inf_{B_R(y)}u
			\leq u(y)\left[1+c(n)bR^2\frac{f(u(y))}{u(y)}
			\right]^{-\frac{1}{b}}.
		\end{equation}
		This also holds when $f(u(y))=0$, since $y\in B_R(y)$.
		Taking $y=o$ and letting $R\longrightarrow \infty$ yields $\inf_M u=0$.
		
		Let $m(R)=\min_{\overline{B_R(o)}}u=\inf_{B_R(o)}u$. By completeness, $\overline{B_R(o)}$ is compact, so the positive continuous function $u$ has a positive minimum there. Since $\inf_M u=0$, $m(R)$ decreases to zero as $R\longrightarrow\infty$. We next verify that $m$ is continuous. For $0<R<S\leq L$, we follow a minimizing geodesic from $o$ to a minimizer of $u$ on $\overline{B_S(o)}$ to deduce that $$0\leq m(R)-m(S)\leq\omega_L(S-R),$$ where $\omega_L$ is a modulus of continuity of $u$ on $\overline{B_L(o)}$. 
		Since $u$ is superharmonic, \eqref{e2.7} and \eqref{e2.5} entail that
		$$m(2R)\geq c(n)\fint_{B_{2R}(o)}u\,d\mu\geq c(n)2^{-n}m(R).$$
		Choose $y_R\in\overline{B_R(o)}$ with $u(y_R)=m(R)$. Applying \eqref{A.1} at $y_R$ and using $B_R(y_R)\subset B_{2R}(o)$, we find that
		$$0\leq\frac{f(m(R))}{m(R)}\leq
		\frac{1}{c(n)bR^2}\left[\left(\frac{m(R)}{m(2R)}\right)^b-1\right]\leq\frac{C(n,\alpha)}{R^2}.$$
		By the continuity of $m$ and the fact that $m(R)\longrightarrow0$ as $R\longrightarrow\infty$, for each $R_0>0$, every $s\in(0,m(R_0)]$ equals $m(R)$ for some $R\geq R_0$. Thus,
		$$0\leq\sup_{0<s\leq m(R_0)}\frac{f(s)}{s}\leq\frac{C(n,\alpha)}{R_0^2}.$$
		Letting $R_0\longrightarrow\infty$ proves the asserted limit. In particular, we may set $f(0)=0$.
		
		Write $A=\sup_M u\in(0,\infty]$. Since $M$ is connected and
		$\inf_M u=0$, we have $(0,A)\subset u(M)$. Thus, $f\geq0$ on
		$(0,A)$ and, by continuity, at $A$ if $A<\infty$.
		
		Suppose that $f(d)=0$ for some finite $0<d\leq A$.
		The monotonicity of $s^{-\alpha}f(s)$ implies that $f(s)\leq0$
		for $s\geq d$. Since $f(u)\geq0$, we obtain
		$\Delta_g u=0$ on $\{u\geq d\}$. It follows that $(u-d)_+$
		is weakly subharmonic. In fact, for any smooth convex
		approximation $\Phi_\varepsilon$ of the positive part with
		$\Phi_\varepsilon'=0$ on $(-\infty,0]$, we get
		$$
		\Delta_g\Phi_\varepsilon(u-d)
		=\Phi_\varepsilon''(u-d)|\nabla u|^2\geq0.
		$$
		The claim follows by letting $\varepsilon\longrightarrow0$. From
		Lemma \ref{lem2.3}\,\textup{(ii)} and \textup{(iii)} with $p=1$, $\mathbf{b}=0$ and $c_0=0$, we see that
		$$
		\sup_{B_R(o)}(u-d)_+
		\leq C(n)\fint_{B_{2R}(o)}u\,d\mu
		\leq C(n)m(2R)\longrightarrow0.
		$$
		Thus, $u\leq d$ on $M$, so $A=d<\infty$ and $f(A)=0$.
		
		It remains to rule out the case $A<\infty$ and $f(A)=0$, even if $u$ does
		not attain $A$. Set $w=A-u$. Since $f$ is continuous on $[0,A]$ and of class $\mathcal{C}^1$
		near $A$, the condition $f(A)=0$ implies that
		$$
		L:=\sup_{0\leq s<A}\frac{f(s)}{A-s}<\infty,\quad
		0\leq\Delta_g w=f(u)\leq Lw.
		$$
		Choose $x_j\in M$ with $u(x_j)\longrightarrow  A$. For each fixed $r>0$, it follows from Lemma \ref{lem2.3}\,\textup{(ii)}
		and \textup{(iii)} with $p=1$, $\mathbf{b}=0$ and $c_0=0$ that
		$$
		\sup_{B_r(x_j)} w
		\leq C(n)\fint_{B_{2r}(x_j)}w\,d\mu
		\leq C(n,Lr^2)w(x_j)\longrightarrow0.
		$$
		Put $a=u(o)$. Then, $0<a<A$ since $f(a)>0=f(A)$.
		The closed set $E=\{u\leq a\}$ contains $o$.
		For every fixed $r>0$, the last estimate gives $u>a$
		on $B_r(x_j)$ for all sufficiently large $j$. Consequently,
		$R_j=d_g(x_j,E)\longrightarrow \infty$.
		
		By completeness, for all large $j$ there exists $y_j\in E$
		with $d_g(x_j,y_j)=R_j$. By continuity along a minimizing
		geodesic from $x_j$ to $y_j$, $u(y_j)=a$.
		The estimate for $w=A-u$ was used only for fixed $r$.
		At the scales $2R_j\longrightarrow\infty$ we apply \eqref{e2.7} to $u$ itself.
		Since $\Delta_g u\leq0$ and $\Ric_g\geq0$, we may take $H=K=0$,
		so the constant is independent of $j$.
		Since $u>a$ on $B_{R_j}(x_j)$, the weak Harnack inequality
		\eqref{e2.7} and volume comparison \eqref{e2.5}  imply that
		$$
		\inf_{B_{2R_j}(x_j)}u
		\geq c(n)\fint_{B_{2R_j}(x_j)}u\,d\mu
		\geq c(n)2^{-n}a.
		$$
		On the other hand, $B_{R_j}(y_j)\subset B_{2R_j}(x_j)$.
		At $y_j$, estimate \eqref{A.1} implies that
		$$
		\inf_{B_{2R_j}(x_j)}u
		\leq\inf_{B_{R_j}(y_j)}u
		\leq a\left[1+c(n)bR_j^2\frac{f(a)}{a}\right]^{-\frac{1}{b}}
		\longrightarrow0.
		$$
		This contradiction proves strict positivity at every finite
		$s\in(0,A]$.
		
		If $A=\infty$, take $\widetilde f=f$ with the extension at zero
		obtained above. If $A<\infty$, set $G(s)=s^{-\alpha}f(s)$.
		Since $G(A)>0$ and $G'(A)\leq0$, the function
		$$
		\widetilde G(s)=
		\begin{cases}
			G(s),&0<s\leq A,\\[3pt]
			G(A)\exp\!\left({\displaystyle\frac{G'(A)}{G(A)}}(s-A)\right),&s>A
		\end{cases}
		$$
		is positive and nonincreasing. The two branches have the same
		value $G(A)$ and derivative $G'(A)$ at $A$.
		Therefore, $$\widetilde f(s)=s^\alpha\widetilde G(s)$$ for $s>0$,
		with $\widetilde f(0)=0$, has all the required properties.
	\end{proof}
	
	We now apply Proposition \ref{pA.1} to the Liouville problem under
	the same geometric hypotheses. Suppose first that $n=3$ and
	$1<\alpha<5$. If $u$ were a nonconstant positive entire solution
	of \eqref{eq:1.4}, then it would also satisfy
	$-\Delta_g u=\widetilde f(u)$ on $M$. Since $u$ is a positive
	classical solution, it is also a positive weak solution.
	Theorem 2.9\,\textup{(II)} of He, Sun and Wang
	\cite{HSWsub}, applied with $p=2$ and $3\leq n<2p=4$, would force $u$ to be
	constant. This proves the global Liouville conclusion on such
	three-dimensional manifolds independently of Theorem \ref{tr1.1}.
	
	More generally, for $n\geq3$ and $1<\alpha<p_S(n)$, the same conclusion would also follow from the statement of \cite[Theorem 7.1]{SWZ2026} applied to $\widetilde f$ with $p=2$ and $q_0=\alpha$. Indeed, $\widetilde f$ is positive on $(0,\infty)$. Fix $o\in M$. For each $R>0$, the range of $u$ on $\overline{B_{17R}(o)}$ lies in a compact subinterval of $(0,\infty)$. Since $\Ric_g\geq0$ on $M$, the stated estimate would yield $$\sup_{B_R(o)}|\nabla\log u|\leq\frac{C(n,\alpha)}{R}$$ for every $R>0$. The proof of Theorem \ref{tr1.1} does not use this statement.

	\section*{Acknowledgments} This work was supported by the Shanghai Institute for Mathematics and Interdisciplinary Sciences (SIMIS) under the Startup Research Fund (Grant No. 2302-SRFP-2026-0109).
	
	\section*{AI Disclosure}
	The author used ChatGPT to edit the English, search the literature, check citations and identify potential gaps and inconsistencies in the proofs. The author takes full responsibility for all mathematical arguments, claims, and any errors that remain.
	\section*{Declarations}
	\noindent
	{\bf Conflict of interest:} The author declares that there is no conflict of interest.
	
	\noindent
	{\bf Ethics approval and consent to participate:} not applicable.
	

\address{{\it Ha Tuan Dung}\\
Shanghai Institute for Mathematics  \\
and Interdisciplinary Sciences (SIMIS),\\
 Shanghai, China \\
and Research Institute of Intelligent\\ Complex
Systems, Fudan University,\\ Shanghai,
China
}
{hatuandung@simis.cn or\\ hatuandung@hpu2.edu.vn}

\end{document}